%% file: main.tex
\RequirePackage{fix-cm}
\documentclass[a4paper,fleqn]{cas-sc}
\input{shared}
\begin{document}
\shorttitle{An Exchange Law and the Cost of Unknown Angles for Douglas--Rachford Projection Oracles}
\shortauthors{Y. Han et al.}
\title[mode=title]{An Exchange Law and the Cost of Unknown Angles for Douglas--Rachford Projection Oracles}

\author[1]{Yuchen Han}
\ead{hanyuchen521@gmail.com}
\author[1]{Fei Guan}
\ead{guanfei15730491595@163.com}
\author[1,2]{Kenan Lv}
\ead{lvkenan1122@163.com}
\author[3,4]{Yiguang Bai}
\ead{ygbai@xidian.edu.cn}
\author[2]{Jing Yuan}
\cormark[1]
\ead{jyuan@zjnu.edu.cn}

\affiliation[1]{organization={School of Mathematical Sciences, Zhejiang Normal University},
            city={Jinhua},
            postcode={321004},
            country={China}}
\affiliation[2]{organization={College of Mathematical Medicine, Zhejiang Normal University},
            city={Jinhua},
            postcode={321004},
            country={China}}
\affiliation[3]{organization={School of Mathematics and Statistics, Xidian University},
            city={Xi'an},
            postcode={710126},
            country={China}}
\affiliation[4]{organization={Faculty of Data Science, City University of Macau},
            city={Macau SAR},
            country={China}}
\cortext[1]{Corresponding author}

\begin{abstract}
A Douglas--Rachford (DR) step computes two projections, but its update reveals
only their difference. For two intersecting closed affine subspaces, the
worst-case residual of a fixed-point iterate depends on the principal angles
between them, which the method does not know. We ask whether one method can
attain, without the angles, the exact worst-case residual that is attainable
when they are known. For known angles we determine this residual, relative to
the initial distance to the DR fixed-point set, for three kinds of method:
those that see only the DR updates, those that also see the two projections
computed in each update, and those that may request a projection onto either
subspace at any point they choose. All three are governed by one polynomial
problem and differ only in its degree; we call this an exchange law. Without
the angles, the oracle replies determine the residual of each output we
construct up to one unknown quantity, a weighted moment of the squared angle
cosines. For angle intervals the known-angle guarantee costs nothing, whereas
classical residual minimization needs one more oracle call. For finite angle
sets no fixed factor of that guarantee is attainable. One more oracle call
restores the guarantee for every closed set of angles.
\end{abstract}


\maketitle
\hypersetup{pdfauthor={Yuchen Han, Fei Guan, Kenan Lv, Yiguang Bai, and Jing Yuan},
pdfsubject={Deterministic oracle complexity of Douglas--Rachford splitting for affine-subspace projections}}

\input{sections/introduction}
\input{sections/model}
\input{sections/principal_angles}
\input{sections/moments}

\input{sections/lower}
\input{sections/consequences}
\input{sections/earlier}
\input{sections/criterion}
\input{sections/adaptation}
\input{sections/numerics}
\input{sections/hidden}
\input{sections/first_input}
\input{sections/systems}
\input{sections/twoends}
\input{sections/conclusion}
\FloatBarrier
\appendix
\input{sections/appendix_proofs}
\input{sections/exchange_lemmas}
\input{sections/recurrence}
\input{sections/first_pair}
\input{sections/systems_lower}

\section*{Funding}
This work was supported by the National Natural Science Foundation of China (Grant No.~61877047 and Grant No.~12301655), the Distinguished Professorship Start-up Funding of Zhejiang Normal University (Grant No.~YS304022908), and the Macao Young Scholars Program (Grant No.~AM2024018).

\raggedbottom
\phantomsection
\interlinepenalty=10000
\bibliographystyle{model1b-num-names}
\bibliography{references}
\end{document}

%% file: shared.tex
\usepackage{amsmath,amssymb,amsthm,mathtools,booktabs,array,microtype,tikz,graphicx,placeins,xurl}
\usepackage[numbers,sort&compress]{natbib}
\hypersetup{hidelinks,
pdftitle={An Exchange Law and the Cost of Unknown Angles for Douglas--Rachford Projection Oracles},
pdfauthor={Yuchen Han, Fei Guan, Kenan Lv, Yiguang Bai, and Jing Yuan},
pdfsubject={Deterministic oracle complexity of Douglas--Rachford splitting for affine-subspace projections},
pdfkeywords={Douglas--Rachford splitting, oracle complexity, alternating projections, principal angles, polynomial approximation, moment problems}}
\AtBeginEnvironment{table}{\setlength{\belowcaptionskip}{5pt}}
\ExplSyntaxOn
\cs_set:Npn \__first_footerline: { }
\ExplSyntaxOff

\numberwithin{equation}{section}
\theoremstyle{plain}
\newtheorem{theorem}{Theorem}[section]
\newtheorem{lemma}[theorem]{Lemma}
\newtheorem{proposition}[theorem]{Proposition}
\newtheorem{corollary}[theorem]{Corollary}
\theoremstyle{definition}
\newtheorem{definition}[theorem]{Definition}
\theoremstyle{remark}
\newtheorem{remark}[theorem]{Remark}
\newtheorem{example}[theorem]{Example}

\ExplSyntaxOn
\RenewDocumentCommand \printorcid { }
 {
   \seq_if_empty:NF \g_stm_orcid_seq
    {
      \group_begin:
        \tex_let:D \thefootnote \relax \footnotetext
          {
            \raggedright
            \textsc{orcid}(s):\c_space_token
            \seq_use:Nn \g_stm_orcid_seq { ;~ }
          }
      \group_end:
    }
 }
\ExplSyntaxOff

\makeatletter
\g@addto@macro\appendix{%
  \gdef\thesection{\@Alph\c@section}%
  \gdef\thetheorem{\@Alph\c@section.\arabic{theorem}}%
  \def\@seccntformat#1{\csname appendix@#1\endcsname\csname the#1\endcsname\@seccntDot\hskip 0.5em}%
  \def\appendix@section{\appendixname~}%
}
\makeatother

\newcommand{\HH}{\mathcal H}
\newcommand{\Fix}{\operatorname{Fix}}
\newcommand{\dist}{\operatorname{dist}}

\newcommand{\norm}[1]{\lVert #1\rVert}
\newcommand{\ip}[2]{\langle #1,#2\rangle}
\newcommand{\DR}{\mathrm{DR}}
\newcommand{\SDR}{\mathcal S}
\newcommand{\bell}{\ell_{\mathcal K}}
\newcommand{\Vsep}{V^{\mathrm{sep}}}
\newcommand{\Vcomp}{V^{\mathrm{comp}}}
\newcommand{\Vtr}{V^{\mathrm{tr}}}
\newcommand{\err}{\mathcal R}
\newcommand{\Ptheta}{\mathcal P(\Theta)}
\newcommand{\En}[1]{E_{#1}(\Theta)}
\AtBeginDocument{\appto\bibfont{\raggedright}}

%% file: sections/introduction.tex
\section{Introduction}

Alternating projections and Douglas--Rachford (DR)
splitting~\cite{DR1956,LM1979} find a point in the intersection of two
closed affine subspaces $U_A$ and $U_B$ from projections onto each of them.
One DR step computes
\[
 b=P_{U_B}z,\qquad a=P_{U_A}(2b-z),\qquad T_{\DR}z=z+a-b .
\]
A fixed-point acceleration that queries $T_{\DR}$ sees the difference
$a-b$, although an implementation has already computed both $a$ and $b$. We
compare three oracle models, or interfaces. With \emph{composition} access a
call returns only $T_{\DR}z$, with \emph{transparent} access it returns the
pair $(b,a)$, and with \emph{separate} access it returns one projection at a
freely chosen point. A composition or transparent call thus costs two projections, and
a separate call costs one. A method starts from a given point $z_0$. Its output
$\widehat z$ is measured by the DR residual
$r_{\DR}(\widehat z)=\norm{\widehat z-T_{\DR}\widehat z}$ divided by the
initial distance $R=\dist(z_0,\Fix T_{\DR})$ to the set of fixed points, in the worst case over a class
of instances. All methods are deterministic, may choose their queries
adaptively, and may process the replies in any way. We ask two questions.
\begin{enumerate}
\item What is the exact worst-case residual of each interface at equal projection
cost when the possible angles between the subspaces are known?
\item Can a single method attain these values when the angles are not known?
\end{enumerate}
The answer to the first question is the benchmark for the second, which is the
main question of this paper.
The second question arises because the coefficients that attain the values for known
angles depend on the angle set. Accelerations tuned to the Friedrichs angle need that
angle, which a method given only projections must first estimate (Section~\ref{sec:related}).

Exact values were known for composition access when all pairs of subspaces are
allowed: the upper bound is due to Lieder~\cite{Lieder2021}, and the matching lower
bound follows by adapting the worst-case operator of Park and Ryu~\cite{ParkRyu2022}. For matrix--vector products,
exact values were known for self-adjoint systems with prescribed spectrum~\cite{Nem1991}. We first determine them for all three
interfaces and every closed set of angles. The interface and the budget, that is, the
permitted number of calls, enter only through one integer, the degree of a polynomial
problem that we state in Section~\ref{sec:angle-classes}.

For the main question, the optimal constructions for known angles need the angle
set only in the final coefficients, not in the queries. Whether one choice of
coefficients serves several angle sets depends on the family: intervals with a known
upper endpoint cost nothing, finite sets admit no fixed factor, and one additional
call restores the known-angle guarantee for every closed set
(Sections~\ref{sec:criterion}--\ref{sec:hidden}, Table~\ref{tab:adapt}).

The lower bounds for both questions must keep every intermediate projection consistent with one
pair of subspaces. Bounds for a single nonexpansive map or for matrix--vector products do
not provide this.

\subsection{Main results}

Let $\Theta\subseteq[0,\pi/2]$ be a closed set containing the principal angles
between the direction spaces of $U_A$ and $U_B$ (see
Section~\ref{sec:angle-classes} for the definition in Hilbert spaces). On a plane with principal
angle $\theta$ the map $2T_{\DR}-I$ rotates by $2\theta$, so an error of unit length
has residual $|1-e^{2i\theta}|/2=\sin\theta$. Define
\[
 E_n(\Theta)=\min_{\deg P\le n,\ P(1)=1}\ \max_{\theta\in\Theta}\
 \sin\theta\,|P(e^{2i\theta})| ,
\]
where $P$ ranges over real polynomials. The \emph{full class} consists of all pairs of
intersecting subspaces and corresponds to $\Theta=[0,\pi/2]$. Lower bounds below are stated in sufficiently large dimension, and the upper bounds
hold in every dimension.

\paragraph{The benchmark: known angles}
For known $\Theta$ the minimax residual is $E_n(\Theta)R$ for all three
interfaces, and only the degree $n$ depends on the interface and the budget
(Theorem~\ref{thm:exchange}). We call this an exchange law. In particular,
$q$ separate calls achieve exactly the same worst-case guarantee as $q-1$
composition calls, which cost $2q-2$ projections. Table~\ref{tab:main} gives
the values. On the full class, six projections give $1/4$, $1/5$, and
$1/6$. Six is the smallest even number of projections at which the three
values differ; at four projections the first two coincide. Thus the
intermediate projections already computed by DR can improve the optimal
guarantee, but only once the budget is large enough, and separate query points
improve it further. For $2k$ projections on the full class, the transparent value is within
the factor $2k/(2k-1)$ of the separate value, but no finite factor of this kind holds
uniformly over closed angle sets (Section~\ref{sec:exchange-consequences}).
When the numbers of projections onto the two subspaces are limited
separately, the value is determined by the longest sequence of alternating projections that
the limits allow, even when the method can choose the next subspace from all preceding replies (Theorem~\ref{thm:exchange}).

\begin{table}[pos=b]
\centering
\caption{Exact minimax residual divided by the initial distance $R$, in
a space of dimension at least $4k$, for $2k$ projections with $k\ge2$. At $k=1$ all three values are
$E_1(\Theta)$. The last column gives the number of projections at which the degree is
four.}\label{tab:main}
\renewcommand{\arraystretch}{1.35}
\begin{tabular}{lcccc}
\toprule
 & Any nonempty closed $\Theta$ & \multicolumn{2}{c}{Full class} & Projections\\
\cmidrule(lr){3-4}
Access & $2k$ projections & $2k$ projections & six projections & for degree four\\ \midrule
Composition, $k$ calls & $E_k(\Theta)$ & $1/(k+1)$ & $1/4$ & $8$\\
Transparent, $k$ calls & $E_{2k-2}(\Theta)$ & $1/(2k-1)$ & $1/5$ & $6$\\
Separate, $2k$ calls & $E_{2k-1}(\Theta)$ & $1/(2k)$ & $1/6$ & $5$\\
\bottomrule
\end{tabular}
\end{table}

For the composition entry on the full class, and more generally on every
angle set that contains the angles $(2j-1)\pi/(2k+2)$ with $j=1,2,\ldots$
that lie in $[0,\pi/2]$, the upper bound is due to Lieder~\cite{Lieder2021}, and the matching lower
bound uses the worst-case operator of Park and Ryu~\cite{ParkRyu2022}
(Section~\ref{sec:related}). The remaining entries are new.

\paragraph{Unknown angles: what has to be decided}
In all three optimal constructions the method can make its queries before it
knows $\Theta$. Only the final linear combination of the computed points
depends on the angle set. The main question therefore concerns the choice of
the coefficients from the replies. Suppose that a method is given neither
$\Theta$ nor $R$, and let $n$ be the degree of its budget. We compare it with the \emph{informed value}
$E_n(\Theta)R$, the guarantee attainable at the same budget when $\Theta$ is
known. We call $L$ a \emph{uniform factor} for a family of angle sets if one
method guarantees $r_{\DR}(\widehat z)\le LE_n(\Theta)R$ for every member
$\Theta$ of the family.

If $R$ is unknown, the answer depends on the interface and the budget only through the degree. Two budgets of
the same degree $n\ge2$ admit exactly the same simultaneous guarantees over any
family of angle sets, whichever interfaces they use. This follows from
Theorem~\ref{thm:criterion}, which reduces attainability for a whole family to a
test on pairs of instances with the same replies, each encoded by a measure on its angles. The last column of
Table~\ref{tab:main} gives such budgets for degree four.

\paragraph{Intervals: no loss}
Here $\theta_F$ denotes a lower bound on the Friedrichs angle, the least
nonzero principal angle in finite dimensions, and $\theta_{\max}$ an upper bound on all
principal angles. For intervals $[\theta_F,\theta_{\max}]$ with known upper endpoint, a single method attains
every informed value with the same budget and without knowing $\theta_F$
(Theorem~\ref{thm:nested}). The choice $\theta_{\max}=\pi/2$ is always allowed. Thus one
method without any information about the angles attains
$E_n([\theta_F,\pi/2])R$ for every $\theta_F$. In odd degree a single method attains the informed
value for every upper endpoint as well. In degree two the rule for $\theta_{\max}=\pi/2$ is explicit
(Example~\ref{ex:adapt-two}).

\paragraph{Finite sets: no fixed factor}
For arbitrary finite angle sets and degrees at least two, no uniform factor
exists without additional calls. Even if the method is given $R$ and a list of
just two possible angle sets with positive informed values, the best
uniform factor can be arbitrarily large (Corollary~\ref{thm:hidden}), and the
two sets may be nested (Corollary~\ref{cor:nested-sets}). The absolute loss is large as well. Suppose that the method is given one candidate angle set and must stay within a
fixed factor of the informed value whenever the candidate is correct. In the
worst case over the candidates, the best guarantee over the full class then
rises from $1/(n+1)$ to values arbitrarily close to $1/2$, whatever the
fixed factor, and $1/2$ can always be guaranteed
(Theorem~\ref{thm:reliance}). The candidates in the proof contain nearly coincident angles. With three transparent calls,
for example, there is a set of three angles for which allowing even ten times
the informed value forces a residual above $0.492R$ on an instance with three other angles (Section~\ref{sec:hidden}). Without this requirement, $R/5$ can be guaranteed.

\paragraph{One additional call}
One more call to the same interface gives factor one for all closed sets
simultaneously, relative to the informed value of the \emph{original} budget, before the call is added
(Theorem~\ref{thm:extra}). This part rests on classical residual minimization.
Table~\ref{tab:adapt} collects the uniform factors.

\begin{table}[pos=b]
\centering
\caption{Uniform factors relative to the informed value
$E_n(\Theta)R$ when the method is not told which member of the family
contains the angles. Here $n\ge2$ is the degree of the budget
in~\eqref{eq:adapt-budgets}; for $n\le1$ the original budget already attains
factor one. In the last three rows neither endpoint is disclosed. The initial distance $R$ is not disclosed; for finite sets
disclosing it does not help. Entries without $\le$ are
optimal in sufficient dimension, and an entry $\le c$ is only an upper
bound.}\label{tab:adapt}
\renewcommand{\arraystretch}{1.35}
\setlength{\tabcolsep}{4pt}
\begin{tabular}{lll}
\toprule
Family of angle sets & Original budget & One more call (Thm.~\ref{thm:extra})\\ \midrule
Intervals, $\theta_{\max}$ known & $1$ (Thm.~\ref{thm:nested}) & $\le1$\\
Finite sets & unbounded (Cor.~\ref{thm:hidden}) & $\le1$\\
\midrule
Intervals, odd $n$ & $1$ (Thm.~\ref{thm:nested}) & $\le1$\\
Intervals, $n=2$ & $3/2$ (Prop.~\ref{prop:twoends}) & $\le1$\\
Intervals, even $n\ge4$ & $\le(n+1)/2$ (Prop.~\ref{prop:twoends}) & $\le1$\\
\bottomrule
\end{tabular}
\end{table}

\paragraph{Further consequences}
Section~\ref{sec:further} contains three extensions. For transparent access, changing the
input of one projection in the first call gives the informed value of standard transparent access for every
$\Theta$ at the original cost (Corollary~\ref{cor:firstpair}). The interval rule also applies to consistent
linear systems $\mathsf Ax=g$ with $\norm{\mathsf A}\le1$ and no known lower spectral
bound (Corollary~\ref{cor:systems}). The interval rule uses the upper endpoint in even
degree. When both endpoints are hidden and $R$ is unknown, the cost is exactly $3/2$ in
degree two and at most $(n+1)/2$ in even degrees (Proposition~\ref{prop:twoends}).

\paragraph{Use and scope}
Retaining both projections of a DR step costs no further projections, and it improves the
optimal full-class guarantee from six projections on. On the full class the optimal guarantees are
attained by explicit recurrences with constant storage
(Section~\ref{sec:exchange-consequences}). The results concern exact arithmetic
and projections onto affine subspaces, not general convex sets or other proximal maps.

\subsection{Related work}\label{sec:related}

\paragraph{Projection methods for two subspaces}
The convergence of a fixed iteration is governed by the principal angles.
If the Friedrichs angle is positive, its cosine is the worst-case factor per
projection for alternating projections~\cite{KW1988} and per step for
DR~\cite{BBCNPW2014}. If the sum of the direction spaces is not closed,
alternating projections can converge arbitrarily slowly~\cite{BGM2012}.
Faster methods tune relaxation parameters to
this angle~\cite{B2016,FG2017}, search along a
line~\cite{GK1989,BDHP2003}, or use Chebyshev polynomials and Krylov
spaces~\cite{BE1979,KJA2010,ZC2026,HCE2026}; see also~\cite{Thao2026} for a
subspace formulation. These methods also differ in the replies that they use. Anderson
acceleration~\cite{FZB2020} and the quasi-Newton scheme
of~\cite{TP2019} are applied to DR through its fixed-point map. The
circumcentered DR method combines $z$ with both successive
reflections~\cite{BBS2018}. Alternating schemes project the point $b$ itself
onto $U_A$, not the reflected point $2b-z$. Existing comparisons concern the
rates of individual iterations, or finite convergence within a parametrized
family~\cite{DDLR2024}. They do not separate the benefit of the replies that
a method retains from the benefit of the way it combines them.

\paragraph{Exact complexity of fixed-point and splitting methods}
The exact worst-case residual of plain DR
after $k$ steps is $\sqrt{k^k/(k+1)^{k+1}}\approx(ek)^{-1/2}$, attained by two
lines~\cite{AZ2025}; see~\cite{GY2020} for the proximal point method.
Halpern iteration~\cite{Halpern1967} improves it to
$1/(k+1)$~\cite{Lieder2021}, and Park and Ryu~\cite{ParkRyu2022} show that no
deterministic method does better over all nonexpansive maps. Related work
treats accelerated fixed-point and splitting
methods~\cite{Kim2021,TDL2021,YRG2026} and normed spaces~\cite{CC2023}. The
rate $o(1/k)$ of~\cite{BN2023} holds along the iterates for each
fixed operator and does not conflict with a lower bound at a fixed budget. Exact
values are also known for convex quadratic~\cite{Nem1992}, smooth
convex~\cite{Drori2017}, and, for the distance to the solution, smooth
strongly convex minimization~\cite{DT2022}.

When a problem consists of several operators, its complexity also depends on
how they can be accessed. For nonsmooth finite sums, proximal maps of the
components permit fewer calls than subgradients~\cite{WS2016}. Chari et
al.~\cite[Section~3.3 and Theorem~3]{CJRA2026} determine the leading constant
for methods that query two proximal maps separately, with arbitrary
deterministic queries and adaptive step sizes, when one summand is strongly
convex; their criterion is the squared solution distance with primal--dual
initialization. 

\paragraph{The closest fixed-point results}
Park and Ryu~\cite[Theorems~4.1 and~4.6, Appendix~D.2]{ParkRyu2022} prove
matching lower bounds for a single nonexpansive map, including deterministic
methods with terminal post-processing at a fixed budget; with
$\SDR=2T_{\DR}-I$, the fixed-point residual of $\SDR$ is twice ours.
At $\gamma=1$ their worst-case
operator~\cite[Lemma~4.4]{ParkRyu2022} is itself the reflected DR map of
two affine subspaces whose principal angles are those
in~\eqref{eq:full-nodes}, so their lower bound for iterates in the
span of observed residuals~\cite[Theorem~4.1]{ParkRyu2022} holds within the
projection class. Their bound for general deterministic
methods~\cite[Theorem~4.6]{ParkRyu2022}, obtained with the resisting-oracle
technique of~\cite{NY1983}, extends this operator by zero outside an
embedded copy and evaluates the first query at $z_0$; for $k\ge2$ that
instance is not a DR map of two affine subspaces. For the composition entry
on the full class, Theorem~\ref{thm:exchange} uses the same operator with
an identity extension (Lemma~\ref{lem:completion}), which keeps the
instance in the projection class and admits a first query away from $z_0$.
For transparent and separate access the replies reveal the two reflections
individually, and the lower bounds require a factorization into two
reflections that is preserved throughout the query history.

For methods that query a single resolvent and stay in the affine hull of the
computed points, Jia, Shehu,
and Yao~\cite[Theorems~4.4, 4.7, and~5.2, and Remark~4.8]{JSY2026} give an
extremal measure on the full unit circle and show that the full-class value persists for
small spectral gaps. Our finite-budget values include the corresponding critical budget $(n+1)\theta_F\le\pi/2$ up to which the full-class value persists (Corollary~\ref{cor:critical-budget}). They
complement the known asymptotic factor per projection~\cite{FG2017,BE1979}
and the degree-$k$ polynomial-minimization error bound for
conjugate-gradient alternating projectors~\cite[(6.3)]{KJA2010}.
Section~\ref{sec:earlier} relates the scalar problem to earlier extremal
problems.

\paragraph{Information for linear equations}
The distinction between information and algorithm is central to
information-based complexity~\cite{TWW1988}. For linear equations with
matrix--vector products, Krylov information is almost optimal among all
adaptive choices of products for orthogonally invariant classes of
matrices~\cite{Chou1987}, and it is optimal for the
classes of~\cite{Nem1991}, where a weighted polynomial problem gives the
exact error. The kind of product matters as well. Allowing products on both
sides of a matrix can reduce the number of queries
substantially~\cite{SWYZ2021}, and without products with the transpose some
perfectly conditioned $n\times n$ systems require a number of products
proportional to $n$~\cite{DEM2026}. We ask the corresponding question
for the two factors of the DR map. Matrix--vector bounds do not
answer it, because the product of two projections discards the intermediate
point that a projection oracle returns (Section~\ref{sec:earlier}).

\paragraph{Unknown spectral information}
For a real symmetric iteration matrix, Chebyshev iteration uses an
interval that contains the spectrum~\cite{GV1961}, and its endpoints can be
estimated during the iteration from moments~\cite{GolubKent1989}. For
nonsymmetric systems, adaptive methods use spectral estimates to choose the
parameters of an ellipse~\cite{Manteuffel1978,CGR1994}. For two subspaces, F{\"a}lt and
Giselsson estimate the Friedrichs angle online~\cite{FG2017}, and the nonlinear map of
Bauschke et al.\ satisfies the same linear-rate bound as the optimally tuned
fixed relaxation without knowing the principal
angles~\cite[Theorem~4.5 and Remark~4.6]{B2016}. For a broad family of
first-order methods with step sizes fixed in advance, an unknown strong
convexity constant precludes the accelerated dependence on the condition
number~\cite{AS2016}. For convex quadratics whose optimal value is known, a
heavy-ball method with step sizes computed from this value minimizes the distance to the solution on every
instance without spectral bounds~\cite{GTD2024}. Minimal
residual methods, Anderson acceleration, and reduced rank extrapolation
choose their coefficients from computed iterates and
residuals~\cite{WN2011,Sidi2017}. For an orthogonally invariant class of
systems, the minimal residual algorithm needs at most one more product than any
other algorithm using Krylov information, even if that algorithm knows all
eigenvalues, and in the number of products needed for a given tolerance this is
best possible~\cite[Theorem~3.1 and Examples~3.1, 3.2 and~3.4]{TW1984}.
Without orthogonal invariance the gap is unbounded~\cite[Example~3.5]{TW1984}.
This result leaves open how much accuracy is lost at a
fixed budget when that additional product is not available. Our benchmark, the
informed value of each class at a fixed budget, also differs from the
number of matrix--vector products needed to reach a prescribed
tolerance~\cite{Nem1992,MM1996}.

Some of the output points selected by the rules below have appeared before. The degree-two rule in
Proposition~\ref{prop:twoends} is the two-subspace line search
of~\cite{B2016,BC2026}; \cite{BC2026} also gives the sharp linear rate of the
circumcentered method on subspaces. For composition access, Collard and
Lindstrom~\cite[Theorems~10 and~16]{CollardLindstrom2026} obtain finite
recovery from DR iterates once the differences of the iterates span the
invariant subspace that they generate, and their Lemma~15 identifies the point closest to the solution in the
affine hull of the iterates before recovery, provided the differences are
linearly independent. Our question is what these selections guarantee
relative to each interval's informed value. Section~\ref{sec:twoends} gives the correspondence.

Losses from an unknown class also occur in statistics, where the cost of adapting to an
unknown parameter space can be measured on pairs of parameter values or
spaces~\cite{BL1996,CL2005}. Our criterion in Section~\ref{sec:criterion} also
reduces to pairs. This adaptation to an unknown class differs from the
adaptive choice of information studied in information-based
complexity~\cite{Novak1996}. Section~\ref{sec:hidden} discusses related
trade-offs in statistics, online algorithms, and stochastic optimization.

\paragraph{Organization}
Section~\ref{sec:model} fixes the oracle model, and
Section~\ref{sec:principal-angles} determines the benchmark. Sections~\ref{sec:criterion}--\ref{sec:hidden} answer the
main question. They contain the criterion for simultaneous guarantees, the positive
answer for intervals, and the negative answer for finite sets together with its removal by one additional call.
Section~\ref{sec:further} contains the extensions. Technical proofs are in the
appendices.

%% file: sections/model.tex
\section{Oracle model and minimax loss}\label{sec:model}

Let $U_A,U_B$ be closed affine subspaces of a nonzero real Hilbert
space $\HH$ with $C=U_A\cap U_B\ne\varnothing$. Write $L_i$ for their
direction spaces, $J_i=P_{U_i}$ for the affine projections and $P_i=P_{L_i}$
for their linear parts. Put $R_i=2J_i-I$, $F_i=2P_i-I$ and
$\SDR=R_AR_B$. The map and residual are
\begin{equation}\label{eq:DR}
 T_{\DR}=\tfrac12(I+\SDR),\qquad
 r_{\DR}(z)=\norm{z-T_{\DR}z}
           =\norm{J_Bz-J_AR_Bz}.
\end{equation}
The reflections are affine isometric involutions. Reversing their order
preserves the fixed points and the residual at every point, since
\begin{equation}\label{eq:projection-swap}
 R_BR_A=\SDR^{-1},\qquad
 \norm{z-\SDR^{-1}z}=\norm{\SDR z-z}.
\end{equation}
In particular, for $z$ in one of the two subspaces the residual is its
distance to the other. Also
$\Fix T_{\DR}=C+(L_A^\perp\cap L_B^\perp)$.
Indeed, at a fixed point the two projections in~\eqref{eq:DR} coincide
at some $c\in C$, with $z-c$ normal to both subspaces. The converse
follows by substitution.

\begin{definition}[Separate access]\label{def:oracle}
A deterministic method receives $z_0\in\HH$. A separate call specifies
a label $i\in\{A,B\}$ and a point $w\in\HH$ and returns $J_iw$.
The label, point, stopping decision, and output may be arbitrary functions
of the input and all preceding queries and replies, which we call the history. The output need not
be queried. Computation on the available data is unrestricted and the
only information about the particular pair comes from the oracle and
the stated prior data.
\end{definition}

\begin{definition}[Paired calls]\label{def:interfaces}
A composition call at $w$ returns $T_{\DR}w$. A transparent call returns
$(b,a)=(J_Bw,J_A(2b-w))$ in this fixed order. In either case the
method chooses $w$ freely from the history, and the call is charged as
two projections.
A transparent reply determines $T_{\DR}w=w+a-b$.
\end{definition}

An instance consists of a pair $(U_A,U_B)$ and a starting point $z_0$. For any
given class of pairs and interface $\mathsf I$, write
\begin{equation}\label{eq:minimax}
 V^{\mathsf I}_m=\inf_{M}\ \sup_{U_A,U_B,z_0:\,R>0}
 \frac{r_{\DR}(\widehat z_M)}{R},\qquad
 R=\dist(z_0,\Fix T_{\DR}),
\end{equation}
where $M$ ranges over the deterministic methods with at most $m$ calls to that
interface and $\widehat z_M$ is the output of $M$. The three interfaces are
indicated by the superscripts $\mathrm{sep}$, $\mathrm{comp}$, and
$\mathrm{tr}$. A supremum over
an empty instance class is taken as zero. Unless specified, the method
is not given $R$; since $\Fix T_{\DR}$ is closed and convex, the ratio
in~\eqref{eq:minimax} equals $\sup_{z^*\in\Fix T_{\DR}} r_{\DR}(\widehat z_M)/\norm{z_0-z^*}$.
Both the starting point $z_0$ and the ambient space $\HH$ are known to
the method. Every oracle call made by the method counts toward the budget.
Computation on the available data is free. The method need not evaluate
the residual at its output. For every class,
\begin{equation}\label{eq:interface-order}
 \Vsep_{2k}\le\Vtr_k\le\Vcomp_k .
\end{equation}
The first inequality follows by simulating the two prescribed queries
and the second by discarding the intermediate replies.

The two projections may have different costs or separate limits. To cover such cases we also allow any finite nonempty set $\mathcal K\subset\mathbb Z_{\ge0}^2$
of separate call counts, closed under coordinatewise decrease. At every stage
of a run, the numbers $(n_A,n_B)$ of calls made so far with the labels $A$ and $B$ must
belong to $\mathcal K$. Write
\begin{equation}\label{eq:word}
 q_{\mathcal K}=\max_{(n_A,n_B)\in\mathcal K}(n_A+n_B),\quad
 \bell=\max_{(n_A,n_B)\in\mathcal K}
 \min\{n_A+n_B,\,2\min(n_A,n_B)+1\}.
\end{equation}
We regard a sequence of labels as a word in the letters $A$ and $B$. Then
$\bell$ is the length of the longest alternating word allowed by $\mathcal K$.
Indeed, adjacent letters can alternate until one label is exhausted,
after which at most one more letter is possible. For a total budget
$q$ both numbers equal $q$. If at most $k_A$ and $k_B$ calls are allowed with the two labels, the maximum
in the second expression is attained at $(k_A,k_B)$.

%% file: sections/principal_angles.tex
\section{The exchange law}\label{sec:principal-angles}

This section determines the benchmark, that is, what each interface can achieve when a closed set of allowed angles is known. The proof will also identify the information
available when that set is withheld.

\subsection{The known-angle problem in polynomial form}\label{sec:angle-classes}

For closed subspaces $L_A,L_B$ with orthogonal projectors $P_A,P_B$, let $G_B$
be the restriction of $P_BP_AP_B$ to $L_B\ominus(L_A\cap L_B)$, define $G_A$
symmetrically, and put
\begin{equation}\label{eq:angle-set}
 \Theta(L_A,L_B)=\bigl\{\arccos\sqrt t:\ t\in\sigma(G_A)\cup\sigma(G_B)\bigr\}
 \subseteq[0,\pi/2].
\end{equation}
Here $\sigma(\cdot)$ denotes the spectrum. We omit common directions and take the spectrum on a zero space to be empty. If $\HH$ is finite-dimensional, this is
the set of positive principal angles, where a direction of one subspace that is orthogonal to the other counts as the angle $\pi/2$, and $\pi/2$ belongs to it exactly when $L_A\cap L_B^\perp=\ker G_A$ or $L_A^\perp\cap L_B=\ker G_B$ is nontrivial.
For a nonempty spectrum the least angle is the Friedrichs angle, since
its cosine is $\norm{P_AP_B-P_{L_A\cap L_B}}$.

\begin{remark}[Infinite dimension]\label{rem:angle-set-infinite}
In infinite dimension, a nontrivial $L_A\cap L_B^\perp$ or $L_A^\perp\cap L_B$
still places $\pi/2$ in the set~\eqref{eq:angle-set}, and $\pi/2$ can also belong to the set as a limit of smaller spectral angles while both
intersections are trivial. Similarly, $0$ can belong to the set as a limit of
positive spectral angles. We use the spectrum in~\eqref{eq:angle-set} throughout.
\end{remark}

\begin{definition}[Angle class]\label{def:angle-class}
Let $\Theta\subseteq[0,\pi/2]$ be nonempty and closed. The class $\Ptheta$
consists of all pairs $(U_A,U_B)$ of intersecting closed affine subspaces
whose direction spaces satisfy $\Theta(L_A,L_B)\subseteq\Theta$. In the model
of Definitions~\ref{def:oracle} and~\ref{def:interfaces}, the minimax values
over $\Ptheta$ are written $\Vsep(\mathcal K;\Theta)$ for a budget set
$\mathcal K$, $\Vsep_q(\Theta)$ for a total budget of $q$ calls, and
$\Vcomp_k(\Theta)$, $\Vtr_k(\Theta)$. Methods may depend on $\Theta$. A class
without any instance of positive initial distance has value zero.
\end{definition}

For $n\ge0$, let $\mathcal A_n$ be the set of real polynomials $P$ of degree at
most $n$ with $P(1)=1$, and define
\begin{equation}\label{eq:En-def}
 \En{n}=\min_{P\in\mathcal A_n}\ \max_{\theta\in\Theta}\
 \sin\theta\,\bigl\lvert P(e^{2i\theta})\bigr\rvert .
\end{equation}
On a principal-angle plane of angle $\theta$, the linear part of $\SDR$ rotates by
$2\theta$ and a unit error has DR residual $\sin\theta$,
so~\eqref{eq:En-def} is the polynomial acceleration problem for $T_{\DR}$ on
the class.

\begin{lemma}[Real form and full-class value]\label{lem:En-props}
The minimum in~\eqref{eq:En-def} is attained. For $n=2d+\sigma$,
$\sigma\in\{0,1\}$, writing $x=\sin^2\theta$, we have
\begin{equation}\label{eq:En-reduced}
 \En{n}=\min_{\deg\varpi\le d,\ \varpi(0)=1}
 \max_{\theta\in\Theta}\sqrt{x(1-x)^\sigma}\,
 |\varpi(x)|.
\end{equation}
Moreover $\En{n}\le1/(n+1)$, with equality if and only if
$\Theta$ contains all the angles
\begin{equation}\label{eq:full-nodes}
 \theta_j=\frac{(2j-1)\pi}{2(n+1)},\qquad 1\le j\le d+1 .
\end{equation}
The value is zero precisely when the distinct points
$e^{\pm2i\theta}$ for $\theta\in\Theta\setminus\{0\}$ number at most $n$.
\end{lemma}
\begin{proof}
Averaging $P$ with $\zeta^nP(1/\zeta)$ reduces the problem to the
real form. The polynomial $(1+\zeta+\cdots+\zeta^n)/(n+1)$ gives the
bound, since its weighted modulus is $|\sin((n+1)\theta)|/(n+1)$.
The attainment, reduction, equality criterion, and zero criterion are
proved in Appendix~\ref{sec:sm-exchange}.
\end{proof}

The lower bounds use a finite-dimensional instance, the \emph{model}, with one block for
each atom of a measure on the angles. An acute angle needs a plane, on which
$2T_{\DR}-I$ acts as a rotation, whereas the right angle needs only a line. For a finite
atomic probability measure $\mu$ on $\Theta\setminus\{0\}$ let
\[
 \Phi(P,\mu)=\sum_i\mu_i\sin^2\theta_i\,|P(e^{2i\theta_i})|^2,\qquad
 D(\mu)=2|\operatorname{supp}\mu|-\mathbf1\{\pi/2\in\operatorname{supp}\mu\}.
\]
Then $D(\mu)$ is the dimension of the model, and $\Phi(P,\mu)$ will be the squared residual
of the output with polynomial $P$ on it.

\begin{lemma}[Extremal measures]\label{lem:dual-measure}
If $\En{n}>0$, there is a measure of the above kind with $d+1$ atoms
such that
\begin{equation}\label{eq:dual-measure}
 \min_{P\in\mathcal A_n}\Phi(P,\mu)=\En{n}^2 .
\end{equation}
We call such a measure extremal. The least $D(\mu)$ among these extremal measures is
\begin{equation}\label{eq:Nn-bounds}
 D_n(\Theta)=n+1+\mathbf1\{n\text{ even and }\pi/2\notin\Theta\}.
\end{equation}
Set $D_n(\Theta)=0$ if $\En{n}=0$.
\end{lemma}
\begin{proof}
See Lemma~\ref{lem:app-extremal-measure}. For the angles
in~\eqref{eq:full-nodes}, Lemma~\ref{lem:app-full-class} gives
weights proportional to $\varrho_j/\sin^2\theta_j$, with $\varrho_j=2$ at acute
angles and $\varrho_j=1$ at a right angle.
\end{proof}

\subsection{From calls to polynomial degrees}\label{sec:exchange-law}

\begin{theorem}[Exchange law]\label{thm:exchange}
For each nonempty closed $\Theta\subseteq[0,\pi/2]$ the minimax values
on $\Ptheta$ are as follows. Each row holds under the indicated
sufficient dimension, where $q_{\mathcal K}$ and $\bell$ are defined in~\eqref{eq:word},
$D_j=D_j(\Theta)$ and $\tau_k=\max\{k,2k-2\}$.
\begin{equation}\label{eq:exchange-dim}
 \begin{array}{lll}
  \text{Access and budget} &\text{Value} & \dim\HH\text{ at least}\\ \hline
  \text{Separate},\ \bell\ge1&
  \Vsep(\mathcal K;\Theta)=\En{\bell-1}&q_{\mathcal K}+D_{\bell-1}\\
  \text{Composition},\ k\ge0&\Vcomp_k(\Theta)=\En{k}&k+D_k\\
  \text{Transparent},\ k\ge1&\Vtr_k(\Theta)=\En{\tau_k}&k+D_{\tau_k}
 \end{array}
\end{equation}
All upper bounds hold in every dimension. All equalities hold also
when the method is given $R$. In particular, for $q\ge1$ and
$\dim\HH\ge q+D_{q-1}$,
\[
 \Vsep_q(\Theta)=\Vcomp_{q-1}(\Theta)=\En{q-1}.
\]
For composition methods restricted to queries and outputs in the affine
hull of $z_0$ and earlier replies, $D_k$ dimensions suffice.
\end{theorem}

The proof occupies the next two subsections. For the upper bounds a method first generates a trajectory, that is, a sequence of points computed from the replies, independently of $\Theta$. It uses
$\Theta$ only to choose the final coefficients. For the lower bounds
we choose a pair of subspaces on which every query can be answered
using a controlled range of powers of a single isometry. The width
of that range gives the degree in~\eqref{eq:exchange-dim}.

%% file: sections/moments.tex
\subsection{Information available after the calls}\label{sec:observable}

For the upper bounds, we use a trajectory that does not depend on the
angle set. The replies determine a family of attainable outputs, and they
determine the squared residuals of these outputs up to one unknown scalar. This information is the common
starting point for the adaptive guarantees below. We use the following
correspondence between the number $m$ of calls and the degree $n$ in
Theorem~\ref{thm:exchange}.
\begin{equation}\label{eq:adapt-budgets}
\begin{array}{c|ccc}
 & \text{separate} & \text{composition} & \text{transparent}\\ \hline
 m & q\ge1 & k\ge0 & k\ge1\\
 n & q-1 & k & \max\{k,2k-2\}
\end{array}
\end{equation}
For general separate budgets we use $q=\bell\ge1$ and choose a feasible
alternating word of that length.
Write $n=2d+\sigma$ with $\sigma\in\{0,1\}$. Since alternating
projections evolve in powers of $G_i$, we pass from $x=\sin^2\theta$
to $t=1-x=\cos^2\theta$ and put
\[
 K(\Theta)=\{\cos^2\theta:\theta\in\Theta\},
 \qquad W(t)=\sqrt{(1-t)t^\sigma}.
\]
Setting $p(t)=\varpi(1-t)$, the reduced problem~\eqref{eq:En-reduced} reads
\begin{equation}\label{eq:adapt-weight}
 \En{n}=\min_{p\in\mathcal A_d}\ \max_{t\in K(\Theta)} W(t)|p(t)|,
 \qquad \mathcal A_d=\{p\in\mathbb R[t]:\deg p\le d,\ p(1)=1\}.
\end{equation}
We use the convention $t^0=1$ also at $t=0$.

\begin{lemma}[Observable moments]\label{lem:moments}
For each interface in~\eqref{eq:adapt-budgets} there is a sequence of
$m$ calls independent of $\Theta$ and $R$ with the following properties.
On any instance in $\Ptheta$, the replies give the moments
$m_j=\int t^j\,d\eta(t)$ for $0\le j<n$ of a finite nonnegative measure
$\eta$ with
\begin{equation}\label{eq:adapt-radius}
 \operatorname{supp}\eta\subseteq K(\Theta),\qquad
 \eta(\{1\})=0,\qquad
 \int_{[0,1)}\frac{d\eta(t)}{1-t}\le R^2.
\end{equation}
After the calls, for any choice of $p\in\mathcal A_d$ the method can
return a point $\widehat z_p$ satisfying
\begin{equation}\label{eq:adapt-loss}
 r_{\DR}(\widehat z_p)^2=\int t^\sigma p(t)^2\,d\eta(t).
\end{equation}
One further call to the same interface gives $m_n$. For separate access
this last call continues the alternating word.
\end{lemma}

\begin{proof}
The proof has two parts. First we construct, for each interface, a trajectory
of points that does not depend on $\Theta$ or $R$. For separate and transparent access, the squared distances
between consecutive points are the moments $m_0,\ldots,m_{n-1}$ of a measure
$\eta$ with the properties stated in the lemma; for composition access they
follow from inner products of the differences of consecutive points by a
triangular change of basis. We then show that the method
can return outputs with squared residual~\eqref{eq:adapt-loss}. The last
moment $m_n$ requires one further call.

Let $z^*$ be the nearest fixed point to $z_0$. We use $z^*$ only in the
analysis. In each construction we specify a spectral measure $\mu$ of
mass at most $R^2$ and set $d\eta(t)=(1-t)\,d\mu(t)$.

\emph{Separate and transparent calls.}
For separate access let $u_0=J_i z_0$ for the first letter $i$ of the
word, and apply $n$ further alternating projections to get
$u_1,\ldots,u_n$. For transparent access with $k\ge2$, take
$u_0=J_A R_B z_0$ from the first reply, so $i=A$. For $0\le s\le k-2$
query at $u_{2s}$ and use the reply $(b_s,a_s)$ to set
\[
 u_{2s+1}=b_s=J_Bu_{2s},\qquad
 u_{2s+2}=(u_{2s}+a_s)/2=J_A b_s.
\]
The last equality holds because $J_A$ is affine and $u_{2s}\in U_A$. This gives the
same alternating trajectory from $u_0$ through $u_n$ with $n=2k-2$.

Put $C=U_A\cap U_B$ and $c=P_Cu_0$, where $P_C$ is the projection onto $C$. By the fixed-point equation,
$c^*=J_B z^*=J_A R_B z^*$ belongs to $C$. The projection identities
give $z^*-c^*\perp L_B$ and $c^*-z^*\perp L_A$, hence $J_A z^*=c^*$.
Both initializations therefore give
$\norm{u_0-c}\le\norm{u_0-c^*}\le R$ by nonexpansiveness.
Let $j$ denote the other letter and take $\mu$ to be the spectral
measure of $e=u_0-c$ for $G_i=P_iP_jP_i$ on
$L_i\ominus(L_A\cap L_B)$. Its support lies in $K(\Theta)$
by~\eqref{eq:angle-set}. Centering the projections at $c$ gives
\[
 u_{2s}-c=G_i^s e,\qquad u_{2s+1}-c=P_jG_i^s e.
\]
Thus $\norm{u_l-c}^2=\int t^l\,d\mu(t)$, and Pythagoras gives
$m_l=\norm{u_l-u_{l+1}}^2$ whenever $u_{l+1}$ is available.

For $p(t)=\sum_{s=0}^d\beta_s t^s$, return
$\widehat z_p=\sum_{s=0}^d\beta_s u_{2s+\sigma}$. These points lie in
one affine subspace. On either subspace the DR residual equals the distance
to the other, since the reflection fixing that subspace is an isometry
and $r_{\DR}(z)=\norm{z-\SDR z}/2$. In particular the squared residual is
the squared norm of $\sum_s\beta_s g_s$, where
$g_s=u_{2s+\sigma}-u_{2s+\sigma+1}$ on the continued trajectory.
Orthogonality of each projection gives
$\ip{g_s}{g_a}=m_{s+a+\sigma}$, by the two power identities for $u_{2s}-c$ and
$u_{2s+1}-c$.
This proves~\eqref{eq:adapt-loss}. Only $u_{n+1}$ requires another
call, which in the transparent case gives $u_{n+1}=J_Bu_n$ as its
first component.

\emph{Composition calls.}
Set $y_0=z_0$ and for $0\le j<n$ compute
$y_{j+1}=\SDR y_j=2T_{\DR}y_j-y_j$ and $c_j=(y_j-y_{j+1})/2$.
The case of one transparent call uses this construction with $n=1$.
Let $S_0$ be the orthogonal linear part of $\SDR$ and put
\[
 X=(2I+S_0+S_0^{-1})/4,\qquad e=z_0-z^*.
\]
Take $\mu$ to be the spectral measure of $e$ for $X$.
The support condition and the absence of an atom at $1$ follow from
Lemma~\ref{lem:app-calculus-product} and $e\perp\ker(I-S_0)$.

Since $c_j=S_0^jc_0$ and $(I-S_0)^*(I-S_0)/4=I-X$,
\[
 \ip{c_0}{c_j}=\int \mathsf T_j(2t-1)\,d\eta(t),
 \qquad
 \mathsf T_j(2X-I)=(S_0^j+S_0^{-j})/2,
\]
where $\mathsf T_j$ is the Chebyshev polynomial of the first kind.
The triangular change of basis gives the moments through $n-1$.
One further call at $y_n$ gives $c_n$ and hence $m_n$.
When $n=0$ the initial moment list is empty.

Finally form the ordinary polynomial
\[
 P(\zeta)=\zeta^d\bigl((1+\zeta)/2\bigr)^\sigma
 p\bigl((2+\zeta+\zeta^{-1})/4\bigr)
 =\sum_{j=0}^{n}\alpha_j\zeta^j.
\]
It satisfies $P(1)=1$ and $P(S_0)^*P(S_0)=X^\sigma p(X)^2$.
The output $\widehat z_p=\sum_j\alpha_j y_j$ has error $P(S_0)e$
relative to $z^*$, which proves~\eqref{eq:adapt-loss}.
\end{proof}

For known $\Theta$, choosing a minimizer of~\eqref{eq:adapt-weight}
in Lemma~\ref{lem:moments} gives $r_{\DR}(\widehat z_p)\le\En{n}R$
in every dimension. This proves the upper bounds in
Theorem~\ref{thm:exchange}.

%% file: sections/lower.tex
\subsection{A common lower bound for the three interfaces}\label{sec:exchange-proof}

The lower bounds must cover free query points and terminal post-processing,
not merely iterates formed from earlier replies. For each interface
we construct an instance from an extremal measure on the prescribed angle set.
Its points of interest form one orbit of the isometry $\SDR$, and we control which powers of
$\SDR$ the replies can reveal. We first explain how to embed such an
instance consistently along an arbitrary query history. As in the resisting-oracle arguments
of~\cite{NY1983,Nem1991,ParkRyu2022}, the position of the instance in $\HH$ is fixed
only gradually, in response to the queries. On the remaining directions we extend the
projections by the identity. A final reflection handles the output without reserving
another dimension. A Householder reflection plays the same role in the analysis of the minimal residual algorithm by Traub and Wo\'zniakowski~\cite[proof of Theorem~3.1]{TW1984}.

\begin{lemma}[Two completions]\label{lem:completion}
Consider a model: two affine maps on an $N$-dimensional real space with
starting point zero (here, the two projections). For an isometric
copy of this space in $\HH$, extend the two maps by the identity on the
orthogonal complement. Suppose that during a run
one can choose nested linear spaces $\mathcal X_0=\{0\}\subseteq \mathcal X_1\subseteq
\cdots$ in the model so that the replies to the model component
$x\in \mathcal X_t$ of the next query lie in $\mathcal X_{t+1}$. The extension of $\mathcal X_t$
may depend on the query. With at most $m$ calls and
$\dim\HH\ge N+m$, one can return consistent replies such that at
termination, with final space $\mathcal X$, the following holds. If $x$ is the
coordinate of the orthogonal projection of the output onto the embedded
$\mathcal X$, then some completion, that is, some isometric copy of the whole model that
reproduces all replies, has residual at least the model residual at $x$.
\end{lemma}

\begin{proof}
Maintain an isometry on $\mathcal X_t$ and a space of reserved directions
orthogonal to its image. Decompose the next query as the image of
$x\in \mathcal X_t$ plus a remainder. Reserve the remainder and extend the
isometry to $\mathcal X_{t+1}$ orthogonally to all reserved directions.
Return the image of each model reply plus the same remainder.
Both parts of a transparent reply have this form, since on the
complement the intermediate reflection also acts as the identity.
At most one dimension is reserved per call. At every prefix
there is room for the entire model, so these replies and the resulting
stopping decisions are consistent with one fixed pair of subspaces.

At termination complete the isometry to $\Psi$. Both $\Psi$ and $\Psi(2P_{\mathcal X}-I)$ reproduce all queries and replies, since they agree on $\mathcal X$ and have the same range. The coordinates of
the common output in the two copies are $x+v$ and $x-v$ for some
$v\perp\mathcal X$. Let $\mathcal D=I-T_{\DR}$ be the affine map that gives the residual vector in the model, and let $\mathcal D_{\rm lin}$ be its linear part. Then
\[
 \tfrac12\bigl(\norm{\mathcal D(x+v)}^2+\norm{\mathcal D(x-v)}^2\bigr)
 =\norm{\mathcal D(x)}^2+\norm{\mathcal D_{\rm lin}v}^2 .
\]
The complement contributes zero to the residual. Both completions
preserve the distance from zero to the fixed-point set.
\end{proof}

\paragraph{The orbit}
Take a measure from Lemma~\ref{lem:dual-measure} with $D(\mu)=D_n$,
assuming $E_n(\Theta)>0$. For each atom at an acute angle use a complex plane
regarded as a real space, and for an atom at $\pi/2$ use a real line. Set
$\zeta_i=e^{2i\theta_i}$ and $e_i=\sqrt{\mu_i}$, let $e$ be the vector with components $e_i$, and define
\[
 (F_Bv)_i=\overline{v_i},\qquad (F_Av)_i=\zeta_i\overline{v_i},
 \qquad S_0=F_AF_B .
\]
The affine reflections $A_0v=F_A(v+e)-e$ and
$B_0v=F_B(v+e)-e=F_Bv$ fix $-e$. Their reflecting subspaces have
the prescribed angles, and $\SDR=A_0B_0$ has unique fixed point $-e$
on the model space. Thus $R=1$. We may rescale $e$ for any prescribed
positive initial distance. For integers $j$, the orbit obeys
\begin{equation}\label{eq:orbit}
 p_j=\SDR^j0=S_0^je-e,\qquad
 B_0p_j=p_{-j},\qquad A_0p_j=p_{1-j},\qquad
 \SDR p_j=p_{j+1}.
\end{equation}
For a set $\Lambda$ of consecutive integers containing zero, put
$\mathcal X(\Lambda)=\operatorname{aff}\{p_j:j\in\Lambda\}$. This is a linear space since
$p_0=0$. For $x=\sum_{j\in\Lambda}\alpha_jp_j$ with
$\sum_j\alpha_j=1$, set $P(\zeta)=\sum_j\alpha_j\zeta^{j-\min\Lambda}$.
Then $x+e=\sum_j\alpha_jS_0^je$ and
\begin{equation}\label{eq:window-residual}
 \tfrac14\norm{(I-S_0)(x+e)}^2=\Phi(P,\mu)\ge \En{n}^2
 \quad\text{if }\max\Lambda-\min\Lambda\le n,
\end{equation}
since the shift of exponents
preserves the modulus on the unit circle. The equality also applies
to any positive finite measure when $e_i=\sqrt{\mu_i}$, with no
extremality or normalization assumption.

\paragraph{Powers revealed by each interface}
Let $\mathcal X_t=\mathcal X(\Lambda_t)$ be the space exposed after $t$ calls,
starting with $\Lambda_0=\{0\}$.
A reflection at an arbitrary point of $\mathcal X_t$ is an affine combination
of its images in~\eqref{eq:orbit}. For composition calls we take $(R_B,R_A)=(B_0,A_0)$, and for separate calls
the same pair up to a swap of the labels. The transparent row uses a different pair of
reflections with the same product, described below. We can then use the
updates
\begin{equation}\label{eq:windows}
 \Lambda_{t+1}=\Lambda_t\cup
 \begin{cases}
    -\Lambda_t & \text{separate, reflection }B_0,\\
    1-\Lambda_t & \text{separate, reflection }A_0,\\
    1+\Lambda_t & \text{composition},\\
    (1-\Lambda_t)\cup(1+\Lambda_t)&\text{transparent}.
 \end{cases}
\end{equation}
Here the signs act on every integer in the indicated set.
Projection and reflection replies determine one another at the same
query point.

\emph{Separate calls.}
Assign the reflection $B_0$ to the first label queried, which is
determined before any replies are seen. If this swaps the labels,~\eqref{eq:projection-swap} preserves the loss. The first call leaves
$\Lambda_0$ unchanged. Since each update is idempotent, deleting consecutive
repetitions of a label does not affect the resulting set. After the first
letter and $l$ changes of letter, induction gives
$[-\lfloor l/2\rfloor,\lceil l/2\rceil]\cap\mathbb Z$.
The word without these repetitions is feasible by downward closure. Hence its width
$l$ is at most $\bell-1$. This also bounds the width at any earlier
stop, including a stop without calls.

\emph{Composition calls.}
A query at $x$ returns $(x+\SDR x)/2$, so $\Lambda_t=[0,t]\cap\mathbb Z$.
If the method stays in the affine hull of past replies and zero, all
query remainders in Lemma~\ref{lem:completion} vanish. No dimensions
beyond the model are then needed.

\emph{Transparent calls.}
Each call projects first with label $B$ and then with label $A$. Choose the reflections of
the instance to be
\[
 R_B=A_0,\qquad R_A=A_0B_0A_0 .
\]
This is a swap followed by an isometry applied to both subspaces.
It preserves the angles and gives $R_AR_B=\SDR$.
The transparent reply at $x$ is now
\[
 (b,a)=\bigl((x+A_0x)/2,\ (A_0x+\SDR x)/2\bigr).
\]
Thus it suffices to expose $A_0x$ and $\SDR x$ together. The last line
of~\eqref{eq:windows} gives $\Lambda_1=\{0,1\}$ and
$\Lambda_t=[2-t,t]\cap\mathbb Z$ for $t\ge2$. In particular the second call
reveals only one additional power, whereas every later call can reveal
two. Table~\ref{tab:windows} lists the intervals for up to six projections.

\begin{table}[pos=t]
\centering
\caption{Index intervals $\Lambda_t$ sufficient to answer up to six projections
on the model. The width, rather than the number of replies, controls
the residual in~\eqref{eq:window-residual}. The separate row uses
alternating labels. On the full class a width $w$ gives the value
$1/(w+1)$, so the widths $3$, $4$, and $5$ at six projections give the values
$1/4$, $1/5$, and $1/6$ of the introduction.}\label{tab:windows}
\renewcommand{\arraystretch}{1.35}
\begin{tabular}{lcccc}
\toprule
Projections & 0 & 2 & 4 & 6\\ \midrule
Composition & $\{0\}$ & $[0,1]$ & $[0,2]$ & $[0,3]$\\
Transparent & $\{0\}$ & $[0,1]$ & $[0,2]$ & $[-1,3]$\\
Separate    & $\{0\}$ & $[0,1]$ & $[-1,2]$ & $[-2,3]$\\
\bottomrule
\end{tabular}
\end{table}

\begin{proof}[Completion of the proof of Theorem~\ref{thm:exchange}]
For each row use the extremal model at the indicated degree $n$.
The preceding updates ensure that the final projected output
satisfies~\eqref{eq:window-residual}. Lemma~\ref{lem:completion} applies
with $N=D_n$, reserving at most $q_{\mathcal K}$ directions for separate calls
or $k$ for paired calls. Hence some admissible instance attains
the lower bound. If $E_n=0$, Lemma~\ref{lem:moments} already gives
zero residual. For a total budget $q$, use $\bell=q_{\mathcal K}=q$.
\end{proof}

%% file: sections/consequences.tex
\subsection{Consequences for equal-cost methods}\label{sec:exchange-consequences}

\begin{corollary}[Equal projection cost]\label{thm:contrast}
Let $k\ge1$ and $\dim\HH\ge4k$. At the cost of $2k$ projections,
the exact worst-case values over all intersecting affine subspaces are
\[
 \Vcomp_k=\frac1{k+1},\qquad
 \Vtr_k=\frac1{\max\{k+1,2k-1\}},\qquad
 \Vsep_{2k}=\frac1{2k}.
\]
For a general separate budget set with $\bell\ge1$ the full-class
value is $1/\bell$ when $\dim\HH\ge q_{\mathcal K}+\bell$.
\end{corollary}

\begin{proof}
Use Lemmas~\ref{lem:En-props} and~\ref{lem:dual-measure} in
Theorem~\ref{thm:exchange}. In fact $4k$ suffices for the three
equal-cost entries on every closed angle class. The separate degree
$2k-1$ is odd, so $D_{2k-1}\le2k$. The dimension bounds for composition and transparent access are at most $2k+2$ and $\max\{2k+2,3k\}$, respectively.
\end{proof}

In particular, separate caps of $k_A$ and $k_B$ give
$1/(2\min(k_A,k_B)+1)$ when they differ, and $1/(2k_A)$ when
they coincide and are positive. With zero calls or just one separate
call the full-class value is one in every nonzero space. Indeed, consider
instances in which the subspace with the first label queried is the whole space and the other subspace is one of
two points at opposite unit displacements from $z_0$.
Returning $z_0$ gives the matching upper bound.

\paragraph{Explicit optimal methods}
For the full class no polynomial optimization is required. With composition
access, the reflected Halpern iteration
\begin{equation}\label{eq:algorithm}
 z_{j+1}=\frac{z_0+(j+1)\SDR z_j}{j+2}
\end{equation}
is optimal. Each step costs one composition call because $\SDR z=2T_{\DR}z-z$, and
the sharp estimate of Lieder~\cite[Theorem~2.1]{Lieder2021} gives
$r_{\DR}(z_k)\le R/(k+1)$. For affine isometries this also follows
by writing $z_k$ as the mean of $\SDR^jz_0$ for $0\le j\le k$.
The residual then telescopes to
$\norm{z_0-\SDR^{k+1}z_0}/(2k+2)$. With separate access, take alternating
labels $i_1,i_2,\ldots$ and
\begin{equation}\label{eq:projection-recurrence}
 x_0=z_0,\quad x_1=J_{i_1}z_0,\qquad
 x_{j+1}=\frac{2j}{j+1}J_{i_{j+1}}x_j-\frac{j-1}{j+1}x_{j-1}.
\end{equation}
It attains the guarantee $R/q$ at every $x_q$, using constant storage.
Appendix~\ref{sec:recurrence} proves this and gives a corresponding
transparent implementation.

\paragraph{Where the transparent degree is lost}
Let $k\ge2$. On the full class the transparent and separate values differ by
the factor $2k/(2k-1)$, but on a subclass the ratio can be infinite even at a small
budget. For $\Theta_*=\{\pi/6,\pi/2\}$, we have $E_2=1/3$ and $E_3=0$ by
Lemma~\ref{lem:En-props}. Four separate projections suffice for exact
recovery, while two transparent calls still have value $1/3$ in
sufficient dimension.

The degree is lost at the first call. The transparent trajectory in the proof
of Lemma~\ref{lem:moments} starts at $u_0=J_AR_Bz_0$, so both projections of the first call are spent on producing $u_0$. Replace the first transparent
call by the two projections $u_0=J_Bz_0$ and $u_1=J_Au_0$, and make the
remaining $k-1$ transparent calls at $u_1,u_3,\ldots,u_{2k-3}$. If
$u_{2s-1}\in U_A$ and $(b,a)$ is the reply at this point, then $u_{2s}=b$ and
$u_{2s+1}=(u_{2s-1}+a)/2=J_Ab$, since $J_A$ is affine. The replies thus
give the alternating trajectory $u_0,\ldots,u_{2k-1}$ of separate access, and
this method attains $E_{2k-1}(\Theta)R$ with $2k$ projections. Separate
access simulates it, so in the dimension of Theorem~\ref{thm:exchange} its
value is exactly $\Vsep_{2k}(\Theta)$. For $\Theta_*$ it recovers
$P_Cz_0=4u_3-3u_1$ from four projections. Since $u_1$ has no component at the
right angle, this is the circumcentered step
of~\cite[Theorem~3.2 and Corollary~4.10]{BC2026}, which selects the
multiplier four without knowing $\Theta_*$. Section~\ref{sec:firstpair}
uses the recovered degree when $\Theta$ is unknown.

\begin{corollary}[Critical budget and geometric decay]\label{cor:critical-budget}
Let $\Theta_F=[\theta_F,\pi/2]$. In any row of
Theorem~\ref{thm:exchange} write $V$ for the value and $n$ for its
degree. Under the stated dimension condition,
\begin{equation}\label{eq:plateau}
 V=\frac1{n+1}\quad\Longleftrightarrow\quad
 (n+1)\theta_F\le\frac{\pi}{2}.
\end{equation}
For $0<\theta_F<\pi/2$, let $s=\sin\theta_F$ and
$\rho=\sqrt{(1-s)/(1+s)}$. Then $s\rho^{n+1}\le V\le2\rho^{n-1}$.
In infinite dimension the limiting factors per projection are
\[
 \lim_{q\to\infty}\Vsep_q(\Theta_F)^{1/q}
 =\lim_{k\to\infty}\Vtr_k(\Theta_F)^{1/(2k)}=\rho,\qquad
 \lim_{k\to\infty}\Vcomp_k(\Theta_F)^{1/(2k)}=\sqrt{\rho}.
\]
\end{corollary}
\begin{proof}
The interval contains the nodes of~\eqref{eq:full-nodes} precisely
under the displayed condition. Apply Lemmas~\ref{lem:En-props}
and~\ref{lem:app-decay} and substitute the three degrees.
\end{proof}

The ordinary alternating projection and DR iterations have respective
worst-case factors $\cos\theta_F$ per projection and
$\sqrt{\cos\theta_F}$ per projection~\cite{KW1988,BBCNPW2014}. The factors in Corollary~\ref{cor:critical-budget} refer instead to a sequence of finite-budget optima. For small positive $\theta_F$ the separate
factor is $1-\theta_F+O(\theta_F^2)$, whereas
$\cos\theta_F=1-\theta_F^2/2+O(\theta_F^4)$. The gap between the interfaces
is already large at moderate budgets. For $\theta_F=0.6$ and $24$ projections, numerical minimization in~\eqref{eq:En-reduced} gives the composition, transparent, and separate values $6.70\cdot10^{-4}$,
$1.12\cdot10^{-6}$, and $5.89\cdot10^{-7}$. By Theorem~\ref{thm:nested} they are
attained without knowledge of $\theta_F$.

%% file: sections/earlier.tex
\subsection{Relation to earlier exact results}\label{sec:earlier}

The following comparisons show which parts of the exchange law were known. They are
not used in the proofs.

\paragraph{The scalar problem}
At an odd separate budget $2d+1$, the full-class
extremum is exactly the problem with weight $\sqrt x$, $x=\sin^2\theta$, studied by
Nemirovsky~\cite[Section~2.3.B]{Nem1992}. The full-circle extremal measure of
Jia, Shehu, and Yao~\cite{JSY2026} gives the measure in
Lemma~\ref{lem:app-full-class} after conjugate roots are identified, and its uniqueness on the full circle
also implies the node criterion in Lemma~\ref{lem:En-props} by
extending a measure on a smaller set to the full circle;
we give a direct proof. The max-min interpretation of polynomial
approximation on the spectrum of a normal matrix is also classical~\cite[Theorem~1.1]{LiesenTichy2014}. The factor per projection in
Corollary~\ref{cor:critical-budget} also occurs in the analysis of optimally
relaxed alternating projections~\cite{FG2017}. For the scalar asymptotics,
rotating the spectral arc by $-1$ gives
the weight $|1+z|/2$ and normalization at $-1$ in~\cite[Theorem~4.1]{CERZArc2026}. Our proof uses the spectral measure
to control arbitrary queries to the two factors as well as to their product.

\paragraph{Comparison with matrix--vector products}
For $d\ge2$, the scalar
problem for $E_{2d}(\Theta)$ with an arbitrary closed $\Theta$ already
occurs in Nemirovsky~\cite[Sections~2--3, (7)]{Nem1991}: for self-adjoint
$A$ with spectrum in $\{\sin^2\theta:\theta\in\Theta\}$ and $Ax=b$ with $b$
given and least-norm solution $x^\dagger$ satisfying
$\norm{x^\dagger}\le\rho$, the minimax error in
$\norm{A^{1/2}(x-x^\dagger)}$ after $d-1$ matrix--vector products is
$\rho E_{2d}(\Theta)$ in dimension at least $2d+1$. The information in~\cite{Nem1991,Nem1992} consists of matrix--vector products. On $L_B$,
a product with $I-P_BP_A$ can be computed with two projections, but
it discards the intermediate vector. For example, take $L_B$ to be
the first coordinate axis in a plane and $L_A$ to be a line at
either $\theta$ or $-\theta$; the product on $L_B$ is the same in
both cases, whereas the intermediate projection of the first unit
vector distinguishes the lines for $0<\theta<\pi/2$. A lower bound for
matrix--vector products therefore does not by itself give one for projection
queries. In~\cite[Section~1.3]{Nem1992} one query returns the products of a
vector with an operator and with its adjoint. This differs from separate access, where
each call uses one projection at a new point, and from transparent access,
where the second input is determined by the first reply. A lower bound for
projection queries must keep all intermediate replies consistent with one pair of
subspaces. Section~\ref{sec:exchange-proof} does this for all three interfaces.

\paragraph{The operator of Park and Ryu}
For composition access on the full class with $k\ge1$, the
distinct points $e^{\pm2i\theta_j}$ obtained from
Lemma~\ref{lem:app-full-class} with $n=k$ are precisely the
roots of $\zeta^{k+1}=-1$. For their parameters $\gamma=1$ and $N=k$, the
operator $-\mathbb N$ of Park and Ryu~\cite[Lemma~4.4]{ParkRyu2022} has the
same spectrum, and its initial error has the same spectral measure, so for
this entry our extremal instance coincides with theirs up to an orthogonal
change of coordinates.

%% file: sections/criterion.tex
\section{A criterion for simultaneous guarantees}\label{sec:criterion}

We turn to the main question. Suppose the method knows a family $\mathfrak F$ of nonempty closed
angle sets and a target $\tau(\Theta)\ge0$ for each member, but is not told
the applicable member. The requirement is
\begin{equation}\label{eq:simultaneous}
 r_{\DR}(\widehat z)\le \tau(\Theta)R
 \quad\text{for every }\Theta\in\mathfrak F
 \text{ and every instance in }\Ptheta .
\end{equation}
An instance in several classes must meet each bound. Taking
$\tau(\Theta)=E_n(\Theta)$ asks whether withholding the angle set costs
any accuracy at the given budget. We show that two measures suffice to
test feasibility, even for an infinite family.

Fix a total budget $m$ from~\eqref{eq:adapt-budgets}, with
$n=2d+\sigma\ge2$. We return to the variable $x=\sin^2\theta=1-t$ of
Lemma~\ref{lem:En-props}. In this variable the observations
determine the moments $M_1,\ldots,M_n$ of positive order defined below, but need
not determine the total mass $M_0$. For a nonzero finite positive measure $\mu$ carried by $(0,1]$ put
\[
 M_j(\mu)=\int x^j\,d\mu,\qquad
 F_\mu(\varpi)=\int x(1-x)^\sigma\varpi(x)^2\,d\mu .
\]
We call $F_\mu(\varpi)$ the loss of $\varpi$ for $\mu$. It is the squared residual
of the corresponding output. Write $\Pi_d=\{\varpi\in\mathbb R[x]:\deg\varpi\le d,\ \varpi(0)=1\}$.
An atomic measure has model dimension $D(\mu)$ as before, with $x=1$
counting once. We use the same symbol for an angle measure and its
image under $\theta\mapsto\sin^2\theta$.

The first step is to show that a method cannot distinguish two measures with the same observed moments, so that one output polynomial must serve both.

\begin{lemma}[A common output polynomial]\label{lem:common-poly}
Suppose two nonzero positive atomic measures of finite support $\mu_1,\mu_2$ on $(0,1]$
satisfy
\begin{equation}\label{eq:paired-mom}
 M_j(\mu_1)=M_j(\mu_2)\qquad (1\le j\le n).
\end{equation}
If $\dim\HH\ge m+\max_i D(\mu_i)$, every deterministic method using
at most $m$ calls, given neither the angle set nor the initial distance, admits
two instances with the same history and output. Their initial point
is zero, their squared initial distances are $M_0(\mu_i)$, and the squared sines of
their principal angles are the respective supports. For some common $\varpi\in\Pi_d$ their
squared residuals satisfy $r_i^2\ge F_{\mu_i}(\varpi)$, $i=1,2$.
If the masses agree, the initial distance may be disclosed.
\end{lemma}

\begin{proof}
Use the two models of~\eqref{eq:orbit} with $e_x=\sqrt{\mu_i(\{x\})}$,
without dividing the coordinates by the initial distance. For either measure,
\[
 \ip{p_a}{p_b}=\int
 \bigl(\mathsf T_{|a-b|}-\mathsf T_{|a|}-\mathsf T_{|b|}+1\bigr)
 (1-2x)\,d\mu(x),
\]
where $1$ denotes the constant polynomial. For $a,b$ in any one of
the intervals in~\eqref{eq:windows}, the integrand has degree at most
$n$ and vanishes at zero. Thus the two Gram matrices agree even
when the masses differ.

Identify the orbit points with equal indices at each step. Equal Gram
matrices give an isometry of their spans, also in case of linear
dependence. These isometries agree on all earlier spans. Starting with
the same input, reserve the same query remainder in both models as in
Lemma~\ref{lem:completion}. The affine rules in~\eqref{eq:orbit}
use identical coefficients on both sides, so the extended spans can
be embedded with identical replies. This inductively gives the same
labels, query points, and stopping time. The common projected output has an
affine representation with the same coefficients in both models.
By~\eqref{eq:window-residual} it gives a common $P\in\mathcal A_n$.
Choose the terminal sign in Lemma~\ref{lem:completion} separately in
each model. This bounds both actual residuals below by their respective
projected residuals. Finally the reciprocal symmetrization in
Lemma~\ref{lem:app-reduction} does not increase the modulus on the unit circle and
yields a single $\varpi\in\Pi_d$, proving the claim.
\end{proof}

\begin{theorem}[Two-measure criterion]\label{thm:criterion}
Let $R$ be undisclosed and $\dim\HH\ge m+2(n+2)$.
A single method attains~\eqref{eq:simultaneous} if and only if the
following test holds for all $\Theta_1,\Theta_2\in\mathfrak F$, including
$\Theta_1=\Theta_2$. Whenever $\mu_1,\mu_2$ are nonzero finite positive measures such that $\mu_i$ is supported on at most $n+2$
points of $\sin^2\Theta_i\setminus\{0\}$ and~\eqref{eq:paired-mom} holds, there is one $\varpi\in\Pi_d$
with
\begin{equation}\label{eq:pair-test}
 F_{\mu_i}(\varpi)\le \tau(\Theta_i)^2 M_0(\mu_i),\qquad i=1,2 .
\end{equation}
Sufficiency holds in every dimension.
For composition access with $R$ disclosed, the same equivalence
holds with the test restricted to probability measures.
\end{theorem}

\begin{proof}
Necessity follows from Lemma~\ref{lem:common-poly}. For sufficiency we argue
in four steps. The observations determine the positive moments of a measure
carrying the losses. Only measures with at most $n+2$ atoms need to be
considered. All coefficients of $\varpi$ except the leading one can be chosen
to make the loss small for every compatible measure at once. The leading
coefficient can then be chosen to meet all constraints at once.

Lemma~\ref{lem:moments} supplies $m_0$, \ldots, $m_{n-1}$.
Transport $d\eta(t)/(1-t)$ by $x=1-t$ to obtain a measure $\mu$.
Then $M_0\le R^2$ and
$m_j=\int x(1-x)^j\,d\mu$. Hence these data determine the
positive moments needed in~\eqref{eq:paired-mom} by a triangular
change of basis. The output associated with $p(t)=\varpi(1-t)$ has
squared residual $F_\mu(\varpi)$. If $M_1=0$, every such output is exact.

For each set compatible with these positive moments we may restrict
attention to atomic measures as in the test. Indeed, the normalized
barycenter of $(x,\ldots,x^{n+1})$ belongs to the convex hull of the
image of $\sin^2\Theta\setminus\{0\}$. To see this when the image is
not closed, a barycenter in the relative interior of the closed
convex hull already belongs to the convex hull. At a relative
boundary point, a supporting hyperplane carries the entire measure,
and induction on the affine dimension applies. Carath\'eodory's
theorem now gives at most $n+2$ atoms. Restoring the mass preserves
all moments through $n+1$, hence the entire loss and threshold.

Write $a=[x^d]\varpi$ for the coefficient of $x^d$ in $\varpi$. For measures with the same observed moments,
\[
 F_\mu(\varpi)-F_\nu(\varpi)=
 (-1)^\sigma a^2\bigl(M_{n+1}(\mu)-M_{n+1}(\nu)\bigr).
\]
All remaining coefficients can therefore be chosen to minimize
every such loss at once. This is linear least squares even when the
quadratic form is singular. Its minimum as a function of $a$ is the
squared norm of the projection of an affine vector, hence a
nonnegative convex quadratic. Each constraint in~\eqref{eq:pair-test}
allows a compact interval of $a$ or the entire line. Self-pairing
excludes the empty set, and the pair test implies pairwise intersection.
For any finite subfamily the largest left endpoint does not exceed
the smallest right endpoint. If at least one of these intervals is compact, compactness gives
a common $a$ for the whole family. If all constraints allow
the line, take $a=0$. Otherwise choose the common point closest to
zero and use the minimum-norm minimizing coefficients. The resulting
output satisfies~\eqref{eq:simultaneous}.

For composition access the mass equals $R^2$, since the initial error
orthogonal to the fixed directions has no spectral atom at $x=0$.
For known $R>0$, divide the data by $R^2$ and use the same proof on
probability measures. For $R=0$, return $z_0$.
\end{proof}

In particular, two members of a family always suffice to detect a conflict.
Under the dimension bound of the theorem, a single method
attains~\eqref{eq:simultaneous} if and only if for any two members of
$\mathfrak F$, possibly equal, some method attains the two corresponding
targets. Indeed, necessity in the theorem for each pair gives the test for
the whole family, and sufficiency then gives one method.

Theorem~\ref{thm:criterion} extends the exchange law from single classes
to families, because the test depends on the budget only through its degree
$n$. With $R$ undisclosed and in sufficiently large dimension for both
budgets, a family of targets can be met under one interface if and only if
it can be met under any other interface at a budget of the same degree
$n\ge2$. For example, four composition calls, three transparent calls, and
five separate calls all have degree four. They cost eight, six, and five
projections, and in dimension at least $17$ they admit exactly the same
simultaneous guarantees. The methods may observe different vectors, but each of them selects one scalar, the leading coefficient of its output polynomial.

The next lemma shows how this scalar can be chosen without increasing the
loss of any measure compatible with the observations. It also bounds the
loss when the angles lie outside every set the method was designed for.
Put $w(x)=(1-x)^\sigma$, with $w=1$ if $\sigma=0$, and
\[
 G_\mu(\varpi)=\int w\varpi^2\,d\mu .
\]

\begin{lemma}[Truncating the leading coefficient]\label{lem:onecoef}
Let $n=2d+\sigma\ge2$ and let $\mu$ be a nonzero finite positive measure on
$(0,1]$. Let $u$ minimize $F_\mu$ over $\Pi_{d-1}$ and let $q$ minimize
$G_\mu$ over $\Pi_d$, each with the least Euclidean coefficient norm in
case of a tie. Then $u$ and $q$ are determined by
$M_1(\mu),\ldots,M_n(\mu)$. For every $\varpi\in\Pi_d$ there is
$\widehat\varpi\in\Pi_d$, determined by $\varpi$ and these moments alone,
such that
\begin{equation}\label{eq:onecoef}
 F_\mu(\widehat\varpi)\le F_\mu(\varpi),\qquad
 F_\mu(\widehat\varpi)\le\tfrac14M_0(\mu).
\end{equation}
\end{lemma}

\begin{proof}
On $\Pi_{d-1}$ the functional $F_\mu$ involves only
$M_1,\ldots,M_{n-1}$. On $\Pi_d$ the polynomial $w\varpi^2$ has degree at
most $n$ and constant term one, so $M_0$ enters $G_\mu$ only as an additive
constant. This proves the first assertion. Varying $q$ along $xg$ gives
\begin{equation}\label{eq:q-orth}
 \int xwqg\,d\mu=0\qquad(\deg g\le d-1).
\end{equation}
If $\deg q<d$, take $g=q$ to obtain $F_\mu(q)=0$, and put
$\widehat\varpi=q$. Otherwise let $\alpha=[x^d]\varpi/[x^d]q$ and
\[
 \varpi=(1-\alpha)u+\alpha q+v .
\]
Then $v(0)=0$ and $\deg v<d$. The cross terms of $q$ with $u$ and $v$
vanish by~\eqref{eq:q-orth}, and that of $u$ with $v$ vanishes by the
optimality of $u$. Hence
\begin{equation}\label{eq:segment}
 F_\mu(\varpi)=(1-\alpha)^2F_\mu(u)+\alpha^2F_\mu(q)+F_\mu(v).
\end{equation}
Let $\widehat\alpha$ be the point of $[0,1]$ nearest to $\alpha$ and put
$\widehat\varpi=(1-\widehat\alpha)u+\widehat\alpha q$. Dropping $v$ and
replacing $\alpha$ by $\widehat\alpha$ do not increase the right-hand side.

For the second bound, take $g=1$ in~\eqref{eq:q-orth} and
use that $G_\mu(q+\varepsilon(1-q))$ is least at $\varepsilon=0$. This gives $\int xwq\,d\mu=0$ and
$\int wq\,d\mu=\int wq^2\,d\mu$, so
\[
 F_\mu(q)+\tfrac14\int xw\,d\mu=\int xw\bigl(q-\tfrac12\bigr)^2d\mu
 \le\int w\bigl(q-\tfrac12\bigr)^2d\mu=\tfrac14\int w\,d\mu
 \le\tfrac14M_0(\mu).
\]
If $n\ge3$, Lemma~\ref{lem:En-props} in degree $n-2$ gives
$F_\mu(u)\le M_0(\mu)/(n-1)^2\le M_0(\mu)/4$, and
$(1-\widehat\alpha)^2+\widehat\alpha^2\le1$ proves the claim. If $n=2$, then
$u=1$ and $q(x)=1-(M_1/M_2)x$, so $\widehat\varpi(x)=1-\beta x$ with
$0\le\beta\le M_1/M_2$, where $M_1/M_2\ge1$. If $\beta<1$, replace it by
$1$. This does not increase the loss, since its derivative
$2(\beta M_3-M_2)$ is nonpositive for $\beta\le1$. The loss is convex in
$\beta$ and is at most $\tfrac4{27}M_0$ at $\beta=1$ and at most
$\tfrac14M_0$ at $\beta=M_1/M_2$.
\end{proof}

For a fixed measure, \eqref{eq:segment} is the known relation between
minimal and orthogonal residuals of Krylov methods. Minimal residuals have least norm,
and orthogonal residuals are orthogonal to the Krylov space. With $D=\operatorname{diag}(x_i)$ and
$(r_0)_i=(x_iw(x_i)\mu(\{x_i\}))^{1/2}$ the vectors $q(D)r_0$ and $u(D)r_0$ are the
orthogonal residual of step $d$ and the minimal residual of step $d-1$,
and the best point on the line through them is the next minimal residual;
see Gutknecht and Rozlo\v{z}n\'{\i}k~\cite[Section~4,
(57)--(62)]{GR2002}, who attribute this to Weiss. That best point depends on
the instance, whereas the truncation works for every compatible measure at once.

Truncation therefore adds a guarantee over all instances to any attainable family of targets, at no loss for the targets themselves.

\begin{corollary}[Adding a full-class guarantee]\label{cor:floor}
Fix a total budget from~\eqref{eq:adapt-budgets} with $n\ge2$ and let $R$
be undisclosed.
\begin{enumerate}
\item For every nonempty closed $\Theta$ there is a method, depending on $\Theta$,
that satisfies $r_{\DR}(\widehat z)\le E_n(\Theta)R$ on $\Ptheta$ and
$r_{\DR}(\widehat z)\le R/2$ on every instance, in every dimension.
\item Under the dimension bound of Theorem~\ref{thm:criterion}, any
targets~\eqref{eq:simultaneous} that a single method can attain can also be
attained by a single method satisfying $r_{\DR}(\widehat z)\le R/2$ on
every instance.
\end{enumerate}
\end{corollary}
\begin{proof}
As in the proof of Theorem~\ref{thm:criterion}, the trajectory of
Lemma~\ref{lem:moments} supplies $M_1,\ldots,M_n$ for a measure $\mu$ on
$(0,1]$ with $M_0\le R^2$, and the output for $p(t)=\varpi(1-t)$ has
squared residual $F_\mu(\varpi)$. If $M_1=0$ every such output is exact.
Otherwise apply Lemma~\ref{lem:onecoef} to a minimizer
of~\eqref{eq:En-reduced} for (1). For (2) apply it to the common
polynomial selected from the observed moments in the sufficiency proof of
Theorem~\ref{thm:criterion}, or to any fixed element of $\Pi_d$ if no
member of the family is compatible with these moments.
\end{proof}

Part (1) gives the upper bound in Theorem~\ref{thm:reliance}.

%% file: sections/adaptation.tex
\section{Intervals: adaptation without loss}\label{sec:adapt}

We now require a single method to attain the informed value of each admissible
set $\Theta$ without being told which set contains the angles. This section gives the
positive answer for intervals.
The degree $n$ always refers to the original budget $m$
in~\eqref{eq:adapt-budgets}. By Lemma~\ref{lem:moments}, only one
moment in the squared residual can remain unknown. In~\eqref{eq:adapt-loss} the coefficient of the missing moment $m_n$ is $([t^d]p)^2$, where $[t^d]p$ is the coefficient of $t^d$ in $p$. Recall that $n=2d+\sigma$ with $\sigma\in\{0,1\}$, that
$x=\sin^2\theta$ and $t=1-x=\cos^2\theta$, and that $m_j$ and $M_j$ denote moments in $t$ and in $x$, respectively.

\subsection{The missing moment and instance optimality}

If $m_n$ were also available, one could minimize the
residual~\eqref{eq:adapt-loss} over $p\in\mathcal A_d$ on each instance. One
additional call makes this possible (Theorem~\ref{thm:extra}). At the original budget this stronger property can fail. Two composition calls with queries and outputs in the affine hull of $z_0$ and the replies do not suffice for the degree-two minimum on every instance. Take
two instances, each with a unit initial vector on two planes, and let the squared components of this
vector be distributed over $x=\sin^2\theta$ according to
\begin{equation}\label{eq:two-laws}
 \tfrac12\delta_{1/4}+\tfrac12\delta_{3/4},\qquad
 \tfrac4{13}\delta_{1/8}+\tfrac9{13}\delta_{2/3}.
\end{equation}
Both give $M_1=1/2$ and $M_2=5/16$. Thus the Gram matrices of
$z_0,S_0z_0,S_0^2z_0$ agree by Lemma~\ref{lem:app-calculus-product},
where $S_0$ rotates through twice each angle.
Apply an orthogonal change of coordinates to make the triples
coincide. Every two-call method restricted to the affine hull sees
the same replies, so its output has a common polynomial.
Symmetrization reduces this polynomial to $1-\beta x$ without
increasing either loss. Yet the unique minimizers of
$M_1-2\beta M_2+\beta^2 M_3$ are $10/7$ and $120/79$, respectively.
A third call supplies the missing moment. The two maps $(I+S_0)/2$ are the
resolvents of the skew-symmetric operators $(I-S_0)(I+S_0)^{-1}$, so the example also
applies to linear resolvents.
The next theorem achieves the interval guarantee without
requiring the instance minimum.

\subsection{Exact adaptation on intervals}\label{sec:exact-adaptation}

\begin{theorem}[Adaptation on intervals]\label{thm:nested}
Fix a known $\theta_{\max}\in(0,\pi/2]$. For each budget
in~\eqref{eq:adapt-budgets} there is a single deterministic method
using at most $m$ calls, independent of $\theta_F$ and $R$, such that
\begin{equation}\label{eq:adapt-nested}
 r_{\DR}(\widehat z)\le E_n([\theta_F,\theta_{\max}])R
 \quad\text{on }\mathcal P([\theta_F,\theta_{\max}])
 \quad(0\le\theta_F\le\theta_{\max}).
\end{equation}
If $n$ is odd, the method can also be chosen independently of
$\theta_{\max}$, giving~\eqref{eq:adapt-nested} simultaneously for
all closed angle intervals. Both guarantees hold in every dimension
and include general separate budgets with $q=\bell\ge1$. For each
fixed $\theta_{\max}>0$ the factor one is best possible whenever
the lower bound in Theorem~\ref{thm:exchange} applies to
$[0,\theta_{\max}]$.
\end{theorem}

Taking $\theta_{\max}=\pi/2$ gives the informed value for every
lower bound on the Friedrichs angle. The remaining interval $\{0\}$ is harmless:
direction spaces whose angle set is contained in $\{0\}$ coincide, so no instance
with $\Theta=\{0\}$ has positive initial distance, and the class has value zero
by Definition~\ref{def:angle-class}.

We prove the theorem by choosing
a coefficient that works for every feasible value of the missing moment.
Two monotonicity properties make this possible.

Put $\ell=\cos^2\theta_{\max}$ and $b=\cos^2\theta_F$. For
$0\le\ell\le b\le1$ with $\ell<1$, write
\[
 E(\ell,b)=\min_{p\in\mathcal A_d}\max_{\ell\le t\le b} W(t)|p(t)|.
\]
In what follows $d\ge1$. For $b=\ell$ choose
$p_{\ell,\ell}(t)=((t-\ell)/(1-\ell))^d$. For $b>\ell$ denote a minimizer by
$p_{\ell,b}$, and write $\kappa(\ell,b)=[t^d]p_{\ell,b}$.

\begin{lemma}[Comparison of leading coefficients]\label{lem:adapt-leading}
For $b>\ell$ the minimizer $p_{\ell,b}$ is unique and has $d$ simple roots
in $(\ell,b)$. The function $\kappa$ is positive and nondecreasing in each
endpoint separately.
\end{lemma}

Weighted alternation with an exterior normalization point is treated
in~\cite[Theorem~2.1 and Corollary~2.2]{CSZ2025}. For comparison of
the individual zeros under changes of weight on a fixed interval,
see~\cite[Corollary~1]{KP1987}. We give a direct argument for the
leading coefficient as either endpoint moves, including $b=1$.

\begin{proof}
For $b>\ell$ the weighted maximum is a norm on polynomials of degree
at most $d$, so a minimizer exists and $E(\ell,b)>0$. Its weighted values
alternate between $\pm E(\ell,b)$ at $d+1$ ordered points
$y_0<\cdots<y_d$. Indeed, the positive and negative extremal sets are
disjoint compact sets, all at points of positive weight below $1$.
If they gave fewer than $d$ changes of sign, placing a simple zero in
each gap between successive opposite signs would give a polynomial
$q$ of degree less than $d$ with the sign of $p_{\ell,b}$ on both sets.
Subtracting a small positive multiple of $(1-t)q(t)$ would then
strictly reduce the norm, by compactness. Alternation for the average
of any two minimizers forces both to agree at its $d+1$ extremal
points, proving uniqueness. The $d$ intervening roots and $p_{\ell,b}(1)=1$
give $\kappa(\ell,b)>0$ and $p_{\ell,b}(y_d)>0$.

Shorten $[\ell,b]$ slightly at one end, retaining the first $d$
alternation points if moving $b$ and the last $d$ if moving $\ell$.
Write $\widetilde p$ for the new minimizer. If the optimal value
is unchanged, uniqueness gives $\widetilde p=p_{\ell,b}$. Otherwise
$(p_{\ell,b}-\widetilde p)/(t-1)$ alternates strictly in sign at
the retained points. It has degree at most $d-1$, so the sign at the
last retained point is the sign of its coefficient of $t^{d-1}$.
That sign is positive when moving $b$ to the left and negative when
moving $\ell$ to the right. Thus shortening at the right can only
decrease $\kappa$, and shortening at the left can only increase $\kappa$.

The minimizer varies continuously for $b>\ell$. Indeed, a fixed
nondegenerate subinterval common to nearby intervals bounds the
coefficients, and every subsequential limit minimizes on $[\ell,b]$
by continuity of the maximum in the coefficients and endpoint.
When the endpoints coalesce at $t_0<1$, all roots tend to $t_0$ and
$\kappa$ tends to $(1-t_0)^{-d}$. For fixed $\ell$, a decrease of $\kappa$ between
two values of $b$ would contradict the local comparison at the
leftmost minimum between them. For fixed $b$, use the rightmost
maximum between two values of $\ell$.
\end{proof}

The second monotonicity property concerns the support of a measure with prescribed moments. Let $\ell_0=\ell$ for even $n$ and $\ell_0=0$ for odd $n$. Thus
$\ell_0$ is always available to the method.
We call $h$ feasible if $m_0,\ldots,m_{n-1},h$ are the moments through
degree $n$ of a nonnegative measure $\nu$ on $[\ell_0,1)$ with
$\int (1-t)^{-1}\,d\nu(t)<\infty$. Such a measure is a representation
of these moments. Feasibility uses neither a bound on this integral
nor the unknown endpoint $b$.

\begin{lemma}[Lower principal representation]\label{lem:adapt-principal}
From the observed moments one can either find a single $p\in\mathcal A_d$
giving zero loss for all representations, or construct for each feasible
$h$ a representation $\eta_h$ on at most $d+1$ points such that
\begin{equation}\label{eq:adapt-principal}
 B(h):=\max\operatorname{supp}\eta_h\le\sup\operatorname{supp}\nu,
 \qquad
 \int\frac{d\eta_h(t)}{1-t}\le\int\frac{d\nu(t)}{1-t}
\end{equation}
for every representation $\nu$ of the same moments. Moreover $B(h)$
is nondecreasing in $h$. For odd $n$, the smallest node
$A(h)=\min\operatorname{supp}\eta_h$ is also nondecreasing in $h$
and satisfies $A(h)\ge\inf\operatorname{supp}\nu$.
\end{lemma}

This is the lower principal representation of a polynomial moment
system, realized by Gauss or left Gauss--Radau quadrature.
See~\cite[Lemma~2.1]{DS2013} for the general extremal property.
We include the construction to track dependence on $h$ and handle
the singular integrand at $1$.

\begin{proof}
Let $a=d+\sigma$ and $\rho(t)=(t-\ell_0)^{1-\sigma}$. The Gram form
$\int \rho f^2\,d\nu$ on polynomials of degree less than $a$ uses only
moments through degree $n-1$. If it is singular, take a nonzero null
polynomial $f$. Every representation is concentrated on its zeros
in $[\ell_0,1)$, together with $\ell_0$ when $\sigma=0$. There are at
most $d$ such points. The polynomial with these distinct roots,
normalized at $1$, gives zero loss. This includes the zero measure.

Otherwise fix $h$ and compress multiplication by $t$ to this polynomial
space in $L^2(\rho\,d\nu)$. The resulting self-adjoint map $M$ is
determined by the moments through $n$. The constant $1$ is cyclic
since $M^s1=t^s$ for $0\le s<a$. Hence there are $a$ distinct
eigenvalues $t_i$ with positive spectral weights $\omega_i$ for $1$.
The corresponding rule integrates $\rho\,d\nu$ exactly through degree
$2a-1$. Indeed, write each exponent as $s+r+\delta$ with $s,r<a$
nonnegative and $\delta\in\{0,1\}$, and use
$\ip{M^s1}{M^\delta M^r1}=\int t^{s+r+\delta}\rho\,d\nu$.
All nodes lie in $[\ell_0,1)$, strictly above $\ell_0$ if $\sigma=0$,
by the Rayleigh quotient. Its maximum is
\[
 B(h)=\max_{\substack{f\ne0\\\deg f<a}}
 \frac{\int t \rho(t) f(t)^2\,d\nu(t)}{\int \rho(t) f(t)^2\,d\nu(t)}
 \le\sup\operatorname{supp}\nu.
\]
The denominator is known and the coefficient of $h$ in the numerator
is $([t^{a-1}]f)^2$. This proves monotonicity.

For $\sigma=1$ use the rule itself as $\eta_h$. The minimum of the
same quotient is $A(h)$, which is therefore nondecreasing and at least
$\inf\operatorname{supp}\nu$. For $\sigma=0$
assign weights $\omega_i/(t_i-\ell_0)$ at $t_i$ and add a weight at
$\ell_0$ to match the total mass. Writing $g(t)=g(\ell_0)+(t-\ell_0)q(t)$
proves exactness through degree $n=2d$. The added weight is nonnegative
by applying exactness to the square of the degree-$d$ polynomial
that equals $1$ at $\ell_0$ and vanishes at the $t_i$.
In both cases the largest node has positive mass. Finally, put
\[
 v(t)=\rho(t)\prod_{i=1}^a(t-t_i)^2,\qquad
 H(t)=\frac{1-v(t)/v(1)}{1-t}.
\]
This polynomial $H$ has degree at most $n$, is bounded above by
$(1-t)^{-1}$ on $[\ell_0,1)$, and equals it on the support of $\eta_h$.
Integrating proves the second inequality in~\eqref{eq:adapt-principal}.
\end{proof}

\begin{proof}[Proof of Theorem~\ref{thm:nested}]
We first describe the plan. For each feasible value $h$ of the missing moment
$m_n$, the smallest loss among the outputs with leading coefficient $u$ has
the form $G_h(u)=F(u)+hu^2$, where $F$ depends only on the observed moments
and~\eqref{eq:adapt-leading}. The coefficient $u_h$ minimizing $G_h$ is
nonincreasing in $h$. Lemma~\ref{lem:adapt-principal} gives for the same $h$ a
representation of the observed moments whose support lies in an interval with
endpoints $A(h)$ and $B(h)$, both nondecreasing in $h$, and by
Lemma~\ref{lem:adapt-leading}, the best leading coefficient on this interval,
$v_h=\kappa(A(h),B(h))$, is nondecreasing in $h$. The interval $I_h$ with
endpoints $u_h$ and $v_h$ therefore meets $I_{h'}$ whenever $h<h'$, since its
two endpoints move in opposite directions. Closed intervals on the line with
this property have a common point $u_*$. The output with leading
coefficient $u_*$ is then compared with the best polynomial on the interval
for the true value of $m_n$.

If $d=0$, use $p=1$ in Lemma~\ref{lem:moments}. For $d\ge1$ the
singular case of Lemma~\ref{lem:adapt-principal} already gives an exact
solution. Suppose then that the Gram form there is positive definite.
For each feasible $h$, take any representation $\nu$ and define
\begin{equation}\label{eq:adapt-leading}
 G_h(u)=
 \min_{\substack{p\in\mathcal A_d\\ [t^d]p=u}}
 \int t^\sigma p(t)^2\,d\nu(t)
 =F(u)+hu^2 .
\end{equation}
Both $F$ and the minimizing polynomial for fixed $u$ depend only on
the observed moments. Indeed, the only term involving $h$ is $hu^2$.
Moreover $t^\sigma\,d\nu$ has at least $d$ distinct support points
below $1$. For even $n$ this follows from positive definiteness for
$(t-\ell_0)\,d\nu$, and for odd $n$ multiplication by $t$ removes
at most one of the required $d+1$ points. Differences of normalized
polynomials vanish at $1$, so the objective is strictly convex on
$\mathcal A_d$. In particular $G_h$ is a strictly convex quadratic.

Let $u_h$ minimize $G_h$. The corresponding polynomial is orthogonal
to all polynomials of degree less than $d$ for the measure
$(1-t)t^\sigma\,d\nu$, by variations of the form $(1-t)q$.
It has $d$ real roots below $1$. For exactly $d$ support points one
can annihilate them all. With more points, fewer than $d$ sign changes
in the interior of the convex hull of the support would contradict
orthogonality by testing with the product of the factors at the sign
changes. Thus normalization at $1$ gives $u_h>0$. For $h_1<h_2$,
adding the two optimality inequalities in~\eqref{eq:adapt-leading}
gives
\[
 (h_2-h_1)(u_{h_2}^2-u_{h_1}^2)\le0.
\]
Consequently $u_h$ is nonincreasing in $h$.

For even $n$ put $A(h)=\ell_0$, and for odd $n$ take $A(h)$ from
Lemma~\ref{lem:adapt-principal}. Both endpoints of $[A(h),B(h)]$
are nondecreasing, so $v_h=\kappa(A(h),B(h))$ is nondecreasing by
Lemma~\ref{lem:adapt-leading}. For each $h$ form the closed interval
$I_h$ with endpoints $u_h$ and $v_h$. Any two intersect, since for
$h_1<h_2$ we have $u_{h_1}\ge u_{h_2}$ and $v_{h_1}\le v_{h_2}$.
Thus
\[
 u_*=\sup_{h\ \mathrm{feasible}}\min\{u_h,v_h\}
 \quad\text{belongs to every }I_h.
\]
This choice uses only the observed moments and $\ell_0$.

Return the point of Lemma~\ref{lem:moments} for the inner minimizer
in~\eqref{eq:adapt-leading} at $u_*$. For the true $h=m_n$ the
measure $\eta$ is a representation, so $[A(h),B(h)]\subseteq[\ell,b]$.
Since $W(t)^2=(1-t)t^\sigma$, the polynomial $p=p_{A(h),B(h)}$ satisfies $t^\sigma p(t)^2\le E(A(h),B(h))^2/(1-t)$ on $\operatorname{supp}\eta_h$. Convexity of $G_h$, comparison with this polynomial, and \eqref{eq:adapt-principal} yield
\begin{align*}
 r_{\DR}(\widehat z)^2
 &=G_h(u_*)\le G_h(v_h)\\
 &\le E(A(h),B(h))^2\int\frac{d\eta_h(t)}{1-t}
 \le E(\ell,b)^2 R^2.
\end{align*}
This proves~\eqref{eq:adapt-nested}, including singleton intervals.
For every $\theta_{\max}>0$, the class with $\theta_F=0$ has
$E_n([0,\theta_{\max}])>0$, so Theorem~\ref{thm:exchange} proves
sharpness.
\end{proof}

\paragraph{The rule in steps}
For $d\ge1$ the method of Theorem~\ref{thm:nested} is the following.
\begin{enumerate}
\item Make the $m$ calls of Lemma~\ref{lem:moments} and compute $m_0,\ldots,m_{n-1}$. If the Gram form in the proof of
Lemma~\ref{lem:adapt-principal} is singular, return the exact solution found there.
\item For a feasible $h$, compute the extreme nodes $A(h)$ and $B(h)$ of $\eta_h$, with $A(h)=\ell_0$ for even $n$. Let $v_h$ be the leading
coefficient of the minimizer of $\max_{A(h)\le t\le B(h)}W(t)|p(t)|$ over $\mathcal A_d$, and let $u_h$ minimize $F(u)+hu^2$.
\item As $h$ increases, $u_h$ does not increase and $v_h$ does not decrease. Find $u_*=\sup_h\min\{u_h,v_h\}$ by bisection.
\item Return $\widehat z_p$ for the minimizer $p$ in~\eqref{eq:adapt-leading} with leading coefficient $u_*$.
\end{enumerate}
By Lemma~\ref{lem:adapt-principal}, $h$ is feasible exactly when the moments $m_0,\ldots,m_{n-1},h$ are represented by at most $d+1$ nodes in
$[\ell_0,1)$ with nonnegative weights.

\begin{example}[An explicit rule for $n=2$]\label{ex:adapt-two}
Take $\ell=0$. If $m_0=0$ use $p=1$. Otherwise put
$r=m_1/m_0$ and $y=\min\{r,1/2\}$. The rule is
\[
 p(t)=1-\frac{1-t}{1-y+y^2}.
\]
For $r=0$ this annihilates the support. For $0<r<1$, writing
$H=h/m_0$ gives $B(h)=H/r$ and $u_h=(1-r)/(1-2r+H)$.
For $s=\max\{1/2,\sqrt{1-B(h)}\}$ we have
$v_h=1/(1-s+s^2)$. Indeed, in the variable $\xi=\sqrt{1-t}$ the
weighted polynomial $\xi(1-v_h\xi^2)$ has opposite extrema of equal
magnitude at $s$ and $1$ on $[\sqrt{1-B(h)},1]$.
The coefficients $u_h$ and $v_h$ coincide at
\[
 H=\begin{cases}
 r(2r-r^2), & r\le 1/2,\\
 (5r-1)/4, & r\ge 1/2.
 \end{cases}
\]
Each value lies in $[r^2,r)$ and is realized by a measure on
$\{0,H/r\}$ of mass $m_0$ and mean $r$. This singleton $I_h$ fixes
$u_*$ and gives the formula.

For example, both measures in~\eqref{eq:two-laws} give $m_0=1/2$ and
$m_1=3/16$, so the rule selects $1-\tfrac{64}{49}(1-t)$ for both, whereas the instance minimizers have the coefficients $10/7$ and $120/79$. The squared residuals are $39/686$ and $499/14406$, with $R=1$.
Both are below $1/9$, the squared informed value of the smallest interval with
upper endpoint $\pi/2$ that contains the respective angles. These intervals
have $\sin^2\theta_F=1/4$ and $1/8$, and so contain the nodes $\pi/6$ and
$\pi/2$ of~\eqref{eq:full-nodes}.
\end{example}

\paragraph{Relation to residual smoothing}
The rule combines two known Krylov points in a known form. What is new is the choice of the coefficient. In the notation of Lemma~\ref{lem:onecoef} and in the variable $x=1-t$, the minimizer in~\eqref{eq:adapt-leading} for a prescribed leading coefficient is
$\varpi_\alpha=(1-\alpha)u+\alpha q$ whenever $\deg q=d$, and~\eqref{eq:segment}
gives
\begin{equation}\label{eq:smoothing}
 F_\mu(\varpi_\alpha)=(1-\alpha)^2F_\mu(u)+\alpha^2F_\mu(q).
\end{equation}
Minimal residual smoothing combines a minimal residual point with the next
orthogonal residual point in this way~\cite[Section~2]{GR2001}. Its
coefficient $\alpha=F_\mu(u)/(F_\mu(u)+F_\mu(q))$ is optimal on the
instance, but it depends on $F_\mu(q)$ and hence on the missing moment.
Theorem~\ref{thm:nested} chooses $\alpha$ from the observed moments alone.
The resulting point need not be optimal on the instance, yet it meets the
informed guarantee of every interval at once.

\paragraph{Beyond the full-class value}
Let $\theta_{\max}=\pi/2$. If $(n+1)\theta_F\le\pi/2$, the informed value is
$1/(n+1)$ by Corollary~\ref{cor:critical-budget}, and the fixed polynomial with
weighted modulus $|\sin((n+1)\theta)|/(n+1)$ already attains it. In even
degree this is the scaled fourth-kind Chebyshev polynomial used in multigrid
smoothing~\cite[Section~2]{Lottes2023}. For larger $\theta_F$ the informed
value is smaller, while in even degree this polynomial still has weighted modulus
$1/(n+1)$ at $\pi/2$. A method that is exact for every $\theta_F$ must
therefore choose its coefficients from the replies.

\paragraph{Gain over residual minimization at the same budget}
The observed moments $m_0,\ldots,m_{n-1}$ do not suffice to minimize the residual over degree
$n$, but they suffice for degree $n-1$. At the original budget this minimization guarantees
$E_{n-1}(\Theta)R$ for every closed $\Theta$, since its residual is at most that of a
minimizer for $E_{n-1}(\Theta)$. The guarantee is sharp if $\dim\HH\ge D_{n-1}(\Theta)$. To see
this, choose an instance on which the measure $\mu$ in the proof of
Lemma~\ref{lem:moments} is $R^2$ times an extremal measure of degree $n-1$, and
use~\eqref{eq:dual-measure}. Such an instance exists for each interface. For separate access take $z_0\in U_i$, and for transparent access take
$z_0=R_Bu_0$ with $u_0\in U_A$.

Theorem~\ref{thm:nested} therefore improves the worst case at the same budget by the factor
$E_{n-1}(\Theta_F)/E_n(\Theta_F)$ on $\Theta_F=[\theta_F,\pi/2]$. If
$(n+1)\theta_F\le\pi/2$, this factor is $(n+1)/n$ by
Corollary~\ref{cor:critical-budget}, which is at most $3/2$ and close to one in high degree. For larger angles, numerical
minimization in~\eqref{eq:En-reduced} gives the factors $1.53$, $1.80$, and $1.90$ at $\theta_F=0.6$ and $2.95$, $3.40$,
and $3.41$ at $\theta_F=1$, for $n=2$, $4$, and $16$, respectively.

\paragraph{Comparison with step counts}
Earlier optimality results for methods that do not use spectral information count products at a prescribed tolerance. For the matrix classes of Manzini and Margara~\cite[Theorem~3]{MM1996}, fix a possibly adaptive matrix--vector information operator. With the right-hand side given, the minimal residual algorithm then uses at each instance the fewest products needed to meet a prescribed tolerance for every matrix consistent with the observations. Nemirovsky~\cite[Theorem~3]{Nem1992} bounds the worst-case product counts of conjugate gradients, which do not use the spectral class, in terms of the complexity of each class at a prescribed tolerance. Theorem~\ref{thm:nested} instead fixes the budget and compares residuals.

%% file: sections/numerics.tex
\subsection{Numerical illustration}\label{sec:numerics}

We test Theorem~\ref{thm:nested} beyond the explicit case of
Example~\ref{ex:adapt-two}. The implementation receives only the projection
replies. It computes the observed moments, the interval of feasible values of $m_n$,
and the coefficient $u_*$, by bisection for the point where $u_h$ and $v_h$ cross. The angles are used only afterwards, to
evaluate the residual and the informed value. Moment problems are ill-conditioned, so all quantities derived from moments are computed with $50$ digits.

\begin{figure}[pos=tb]
\centering
\input{sections/rule_figure}
\caption{Residuals on $[\theta_F,\pi/2]$ with separate access, for five calls
($n=4$) and six calls ($n=5$), on a logarithmic scale. Solid lines show the
informed value $E_n([\theta_F,\pi/2])$. Filled circles show the largest residual
found for the rule of Theorem~\ref{thm:nested} (interval rule), and open squares that for the
polynomial $q$ of Lemma~\ref{lem:onecoef} (orthogonal rule), which for $n=4$ is the rule of
Proposition~\ref{prop:twoends}. Dash-dotted lines show the exact worst case
$E_{n-1}([\theta_F,\pi/2])$ of residual minimization at the same budget (Section~\ref{sec:exact-adaptation}). Dashed lines show the worst case of
the fixed polynomial with weighted modulus $|\sin((n+1)\theta)|/(n+1)$. The dotted
vertical line marks $(n+1)\theta_F=\pi/2$.}
\label{fig:rule}
\end{figure}
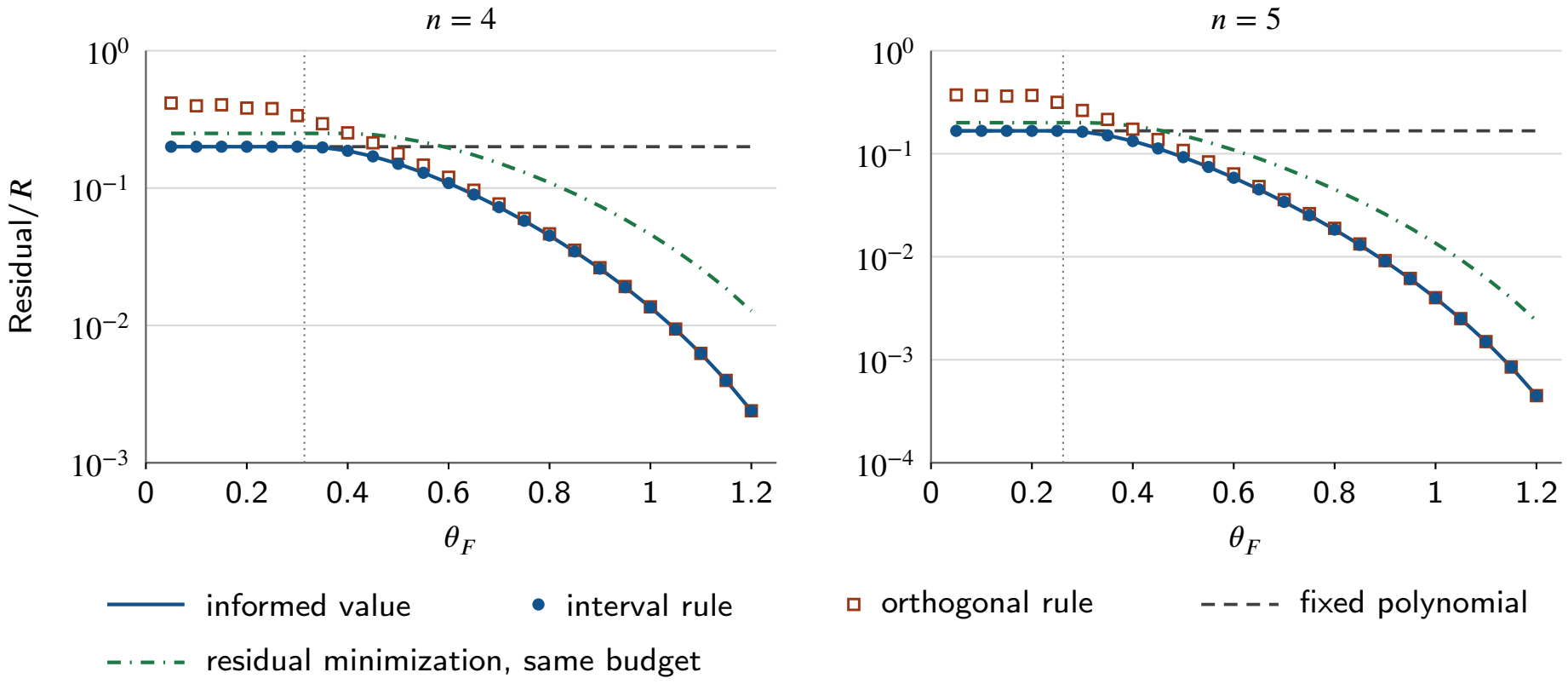

Figure~\ref{fig:rule} uses $24$ values of $\theta_F$ from $0.05$ to $1.2$. For
each we apply the two rules to the extremal instance of
Lemma~\ref{lem:dual-measure} and then search for larger residuals over the
atoms and weights of the spectral measure. On the extremal instance no output of the two rules can have a residual
below the informed value, by~\eqref{eq:dual-measure}. The interval rule
attains it there to within a relative error of $10^{-6}$, also for
$(n+1)\theta_F>\pi/2$, and the search finds no larger residual. The orthogonal rule
uses the same observations but reaches $2.1$ times the informed
value for $n=4$ and $2.2$ times for $n=5$. The fixed polynomial does not improve
with $\theta_F$ in the range shown. In a further test of $155$ random instances in degrees two to six, covering
all three interfaces and both $\theta_{\max}=\pi/2$ and smaller upper
endpoints, the residual of the interval rule never exceeded the informed value.
\FloatBarrier

%% file: sections/rule_figure.tex
\begin{tikzpicture}[every node/.style={font=\scriptsize},x=1cm,y=1cm]
\definecolor{known}{RGB}{18,83,139}
\definecolor{orth}{RGB}{154,55,20}
\definecolor{resmin}{RGB}{30,120,70}
\begin{scope}[xshift=0.00cm]
\node at (2.45,3.45) {$n=4$};
\draw[black!15] (0,3.2000)--(4.9,3.2000); \node[left] at (0,3.2000) {$10^{0}$};
\draw[black!15] (0,2.1333)--(4.9,2.1333); \node[left] at (0,2.1333) {$10^{-1}$};
\draw[black!15] (0,1.0667)--(4.9,1.0667); \node[left] at (0,1.0667) {$10^{-2}$};
\draw[black!15] (0,0.0000)--(4.9,0.0000); \node[left] at (0,0.0000) {$10^{-3}$};
\draw[black!65] (0,3.2)--(0,0)--(4.9,0);
\draw (0.0000,0)--++(0,-.05); \node[below] at (0.0000,-.03) {0};
\draw (0.7840,0)--++(0,-.05); \node[below] at (0.7840,-.03) {0.2};
\draw (1.5680,0)--++(0,-.05); \node[below] at (1.5680,-.03) {0.4};
\draw (2.3520,0)--++(0,-.05); \node[below] at (2.3520,-.03) {0.6};
\draw (3.1360,0)--++(0,-.05); \node[below] at (3.1360,-.03) {0.8};
\draw (3.9200,0)--++(0,-.05); \node[below] at (3.9200,-.03) {1};
\draw (4.7040,0)--++(0,-.05); \node[below] at (4.7040,-.03) {1.2};
\draw[black!55,densely dotted] (1.2315,0)--(1.2315,3.2);
\draw[black!75,densely dashed,line width=.7pt] (0.1960,2.4544)--(0.3920,2.4544)--(0.5880,2.4544)--(0.7840,2.4544)--(0.9800,2.4544)--(1.1760,2.4544)--(1.3720,2.4544)--(1.5680,2.4544)--(1.7640,2.4544)--(1.9600,2.4544)--(2.1560,2.4544)--(2.3520,2.4544)--(2.5480,2.4544)--(2.7440,2.4544)--(2.9400,2.4544)--(3.1360,2.4544)--(3.3320,2.4544)--(3.5280,2.4544)--(3.7240,2.4544)--(3.9200,2.4544)--(4.1160,2.4544)--(4.3120,2.4544)--(4.5080,2.4544)--(4.7040,2.4544);
\draw[resmin,dash dot,line width=.8pt] (0.1960,2.5578)--(0.3920,2.5578)--(0.5880,2.5578)--(0.7840,2.5578)--(0.9800,2.5578)--(1.1760,2.5578)--(1.3720,2.5578)--(1.5680,2.5576)--(1.7640,2.5480)--(1.9600,2.5249)--(2.1560,2.4900)--(2.3520,2.4447)--(2.5480,2.3900)--(2.7440,2.3267)--(2.9400,2.2553)--(3.1360,2.1760)--(3.3320,2.0887)--(3.5280,1.9931)--(3.7240,1.8886)--(3.9200,1.7741)--(4.1160,1.6483)--(4.3120,1.5091)--(4.5080,1.3538)--(4.7040,1.1784);
\draw[known,line width=.8pt] (0.1960,2.4544)--(0.3920,2.4544)--(0.5880,2.4544)--(0.7840,2.4544)--(0.9800,2.4544)--(1.1760,2.4544)--(1.3720,2.4485)--(1.5680,2.4225)--(1.7640,2.3792)--(1.9600,2.3216)--(2.1560,2.2520)--(2.3520,2.1721)--(2.5480,2.0829)--(2.7440,1.9851)--(2.9400,1.8790)--(3.1360,1.7644)--(3.3320,1.6409)--(3.5280,1.5077)--(3.7240,1.3636)--(3.9200,1.2072)--(4.1160,1.0362)--(4.3120,0.8480)--(4.5080,0.6387)--(4.7040,0.4032);
\draw[orth,line width=.55pt,fill=white] (0.1960,2.7932) ++(-1.2pt,-1.2pt) rectangle ++(2.4pt,2.4pt);
\fill[known] (0.1960,2.4544) circle[radius=1.35pt];
\draw[orth,line width=.55pt,fill=white] (0.3920,2.7716) ++(-1.2pt,-1.2pt) rectangle ++(2.4pt,2.4pt);
\fill[known] (0.3920,2.4544) circle[radius=1.35pt];
\draw[orth,line width=.55pt,fill=white] (0.5880,2.7798) ++(-1.2pt,-1.2pt) rectangle ++(2.4pt,2.4pt);
\fill[known] (0.5880,2.4544) circle[radius=1.35pt];
\draw[orth,line width=.55pt,fill=white] (0.7840,2.7545) ++(-1.2pt,-1.2pt) rectangle ++(2.4pt,2.4pt);
\fill[known] (0.7840,2.4544) circle[radius=1.35pt];
\draw[orth,line width=.55pt,fill=white] (0.9800,2.7506) ++(-1.2pt,-1.2pt) rectangle ++(2.4pt,2.4pt);
\fill[known] (0.9800,2.4544) circle[radius=1.35pt];
\draw[orth,line width=.55pt,fill=white] (1.1760,2.6957) ++(-1.2pt,-1.2pt) rectangle ++(2.4pt,2.4pt);
\fill[known] (1.1760,2.4544) circle[radius=1.35pt];
\draw[orth,line width=.55pt,fill=white] (1.3720,2.6327) ++(-1.2pt,-1.2pt) rectangle ++(2.4pt,2.4pt);
\fill[known] (1.3720,2.4485) circle[radius=1.35pt];
\draw[orth,line width=.55pt,fill=white] (1.5680,2.5621) ++(-1.2pt,-1.2pt) rectangle ++(2.4pt,2.4pt);
\fill[known] (1.5680,2.4225) circle[radius=1.35pt];
\draw[orth,line width=.55pt,fill=white] (1.7640,2.4847) ++(-1.2pt,-1.2pt) rectangle ++(2.4pt,2.4pt);
\fill[known] (1.7640,2.3792) circle[radius=1.35pt];
\draw[orth,line width=.55pt,fill=white] (1.9600,2.4012) ++(-1.2pt,-1.2pt) rectangle ++(2.4pt,2.4pt);
\fill[known] (1.9600,2.3216) circle[radius=1.35pt];
\draw[orth,line width=.55pt,fill=white] (2.1560,2.3119) ++(-1.2pt,-1.2pt) rectangle ++(2.4pt,2.4pt);
\fill[known] (2.1560,2.2520) circle[radius=1.35pt];
\draw[orth,line width=.55pt,fill=white] (2.3520,2.2170) ++(-1.2pt,-1.2pt) rectangle ++(2.4pt,2.4pt);
\fill[known] (2.3520,2.1721) circle[radius=1.35pt];
\draw[orth,line width=.55pt,fill=white] (2.5480,2.1165) ++(-1.2pt,-1.2pt) rectangle ++(2.4pt,2.4pt);
\fill[known] (2.5480,2.0829) circle[radius=1.35pt];
\draw[orth,line width=.55pt,fill=white] (2.7440,2.0102) ++(-1.2pt,-1.2pt) rectangle ++(2.4pt,2.4pt);
\fill[known] (2.7440,1.9851) circle[radius=1.35pt];
\draw[orth,line width=.55pt,fill=white] (2.9400,1.8976) ++(-1.2pt,-1.2pt) rectangle ++(2.4pt,2.4pt);
\fill[known] (2.9400,1.8790) circle[radius=1.35pt];
\draw[orth,line width=.55pt,fill=white] (3.1360,1.7781) ++(-1.2pt,-1.2pt) rectangle ++(2.4pt,2.4pt);
\fill[known] (3.1360,1.7644) circle[radius=1.35pt];
\draw[orth,line width=.55pt,fill=white] (3.3320,1.6509) ++(-1.2pt,-1.2pt) rectangle ++(2.4pt,2.4pt);
\fill[known] (3.3320,1.6409) circle[radius=1.35pt];
\draw[orth,line width=.55pt,fill=white] (3.5280,1.5149) ++(-1.2pt,-1.2pt) rectangle ++(2.4pt,2.4pt);
\fill[known] (3.5280,1.5077) circle[radius=1.35pt];
\draw[orth,line width=.55pt,fill=white] (3.7240,1.3687) ++(-1.2pt,-1.2pt) rectangle ++(2.4pt,2.4pt);
\fill[known] (3.7240,1.3636) circle[radius=1.35pt];
\draw[orth,line width=.55pt,fill=white] (3.9200,1.2107) ++(-1.2pt,-1.2pt) rectangle ++(2.4pt,2.4pt);
\fill[known] (3.9200,1.2072) circle[radius=1.35pt];
\draw[orth,line width=.55pt,fill=white] (4.1160,1.0386) ++(-1.2pt,-1.2pt) rectangle ++(2.4pt,2.4pt);
\fill[known] (4.1160,1.0362) circle[radius=1.35pt];
\draw[orth,line width=.55pt,fill=white] (4.3120,0.8495) ++(-1.2pt,-1.2pt) rectangle ++(2.4pt,2.4pt);
\fill[known] (4.3120,0.8480) circle[radius=1.35pt];
\draw[orth,line width=.55pt,fill=white] (4.5080,0.6397) ++(-1.2pt,-1.2pt) rectangle ++(2.4pt,2.4pt);
\fill[known] (4.5080,0.6387) circle[radius=1.35pt];
\draw[orth,line width=.55pt,fill=white] (4.7040,0.4037) ++(-1.2pt,-1.2pt) rectangle ++(2.4pt,2.4pt);
\fill[known] (4.7040,0.4032) circle[radius=1.35pt];
\node[rotate=90] at (-.95,1.6) {Residual$/R$};
\node at (2.45,-.6) {$\theta_F$};
\end{scope}
\begin{scope}[xshift=6.10cm]
\node at (2.45,3.45) {$n=5$};
\draw[black!15] (0,3.2000)--(4.9,3.2000); \node[left] at (0,3.2000) {$10^{0}$};
\draw[black!15] (0,2.4000)--(4.9,2.4000); \node[left] at (0,2.4000) {$10^{-1}$};
\draw[black!15] (0,1.6000)--(4.9,1.6000); \node[left] at (0,1.6000) {$10^{-2}$};
\draw[black!15] (0,0.8000)--(4.9,0.8000); \node[left] at (0,0.8000) {$10^{-3}$};
\draw[black!15] (0,0.0000)--(4.9,0.0000); \node[left] at (0,0.0000) {$10^{-4}$};
\draw[black!65] (0,3.2)--(0,0)--(4.9,0);
\draw (0.0000,0)--++(0,-.05); \node[below] at (0.0000,-.03) {0};
\draw (0.7840,0)--++(0,-.05); \node[below] at (0.7840,-.03) {0.2};
\draw (1.5680,0)--++(0,-.05); \node[below] at (1.5680,-.03) {0.4};
\draw (2.3520,0)--++(0,-.05); \node[below] at (2.3520,-.03) {0.6};
\draw (3.1360,0)--++(0,-.05); \node[below] at (3.1360,-.03) {0.8};
\draw (3.9200,0)--++(0,-.05); \node[below] at (3.9200,-.03) {1};
\draw (4.7040,0)--++(0,-.05); \node[below] at (4.7040,-.03) {1.2};
\draw[black!55,densely dotted] (1.0263,0)--(1.0263,3.2);
\draw[black!75,densely dashed,line width=.7pt] (0.1960,2.5775)--(0.3920,2.5775)--(0.5880,2.5775)--(0.7840,2.5775)--(0.9800,2.5775)--(1.1760,2.5775)--(1.3720,2.5775)--(1.5680,2.5775)--(1.7640,2.5775)--(1.9600,2.5775)--(2.1560,2.5775)--(2.3520,2.5775)--(2.5480,2.5775)--(2.7440,2.5775)--(2.9400,2.5775)--(3.1360,2.5775)--(3.3320,2.5775)--(3.5280,2.5775)--(3.7240,2.5775)--(3.9200,2.5775)--(4.1160,2.5775)--(4.3120,2.5775)--(4.5080,2.5775)--(4.7040,2.5775);
\draw[resmin,dash dot,line width=.8pt] (0.1960,2.6408)--(0.3920,2.6408)--(0.5880,2.6408)--(0.7840,2.6408)--(0.9800,2.6408)--(1.1760,2.6408)--(1.3720,2.6364)--(1.5680,2.6169)--(1.7640,2.5844)--(1.9600,2.5412)--(2.1560,2.4890)--(2.3520,2.4290)--(2.5480,2.3622)--(2.7440,2.2888)--(2.9400,2.2093)--(3.1360,2.1233)--(3.3320,2.0307)--(3.5280,1.9308)--(3.7240,1.8227)--(3.9200,1.7054)--(4.1160,1.5772)--(4.3120,1.4360)--(4.5080,1.2791)--(4.7040,1.1024);
\draw[known,line width=.8pt] (0.1960,2.5775)--(0.3920,2.5775)--(0.5880,2.5775)--(0.7840,2.5775)--(0.9800,2.5775)--(1.1760,2.5704)--(1.3720,2.5426)--(1.5680,2.4982)--(1.7640,2.4408)--(1.9600,2.3731)--(2.1560,2.2969)--(2.3520,2.2132)--(2.5480,2.1227)--(2.7440,2.0256)--(2.9400,1.9218)--(3.1360,1.8109)--(3.3320,1.6922)--(3.5280,1.5649)--(3.7240,1.4278)--(3.9200,1.2794)--(4.1160,1.1177)--(4.3120,0.9400)--(4.5080,0.7427)--(4.7040,0.5209);
\draw[orth,line width=.55pt,fill=white] (0.1960,2.8561) ++(-1.2pt,-1.2pt) rectangle ++(2.4pt,2.4pt);
\fill[known] (0.1960,2.5775) circle[radius=1.35pt];
\draw[orth,line width=.55pt,fill=white] (0.3920,2.8508) ++(-1.2pt,-1.2pt) rectangle ++(2.4pt,2.4pt);
\fill[known] (0.3920,2.5775) circle[radius=1.35pt];
\draw[orth,line width=.55pt,fill=white] (0.5880,2.8471) ++(-1.2pt,-1.2pt) rectangle ++(2.4pt,2.4pt);
\fill[known] (0.5880,2.5775) circle[radius=1.35pt];
\draw[orth,line width=.55pt,fill=white] (0.7840,2.8528) ++(-1.2pt,-1.2pt) rectangle ++(2.4pt,2.4pt);
\fill[known] (0.7840,2.5775) circle[radius=1.35pt];
\draw[orth,line width=.55pt,fill=white] (0.9800,2.7989) ++(-1.2pt,-1.2pt) rectangle ++(2.4pt,2.4pt);
\fill[known] (0.9800,2.5775) circle[radius=1.35pt];
\draw[orth,line width=.55pt,fill=white] (1.1760,2.7359) ++(-1.2pt,-1.2pt) rectangle ++(2.4pt,2.4pt);
\fill[known] (1.1760,2.5704) circle[radius=1.35pt];
\draw[orth,line width=.55pt,fill=white] (1.3720,2.6661) ++(-1.2pt,-1.2pt) rectangle ++(2.4pt,2.4pt);
\fill[known] (1.3720,2.5426) circle[radius=1.35pt];
\draw[orth,line width=.55pt,fill=white] (1.5680,2.5906) ++(-1.2pt,-1.2pt) rectangle ++(2.4pt,2.4pt);
\fill[known] (1.5680,2.4982) circle[radius=1.35pt];
\draw[orth,line width=.55pt,fill=white] (1.7640,2.5102) ++(-1.2pt,-1.2pt) rectangle ++(2.4pt,2.4pt);
\fill[known] (1.7640,2.4408) circle[radius=1.35pt];
\draw[orth,line width=.55pt,fill=white] (1.9600,2.4255) ++(-1.2pt,-1.2pt) rectangle ++(2.4pt,2.4pt);
\fill[known] (1.9600,2.3731) circle[radius=1.35pt];
\draw[orth,line width=.55pt,fill=white] (2.1560,2.3365) ++(-1.2pt,-1.2pt) rectangle ++(2.4pt,2.4pt);
\fill[known] (2.1560,2.2969) circle[radius=1.35pt];
\draw[orth,line width=.55pt,fill=white] (2.3520,2.2433) ++(-1.2pt,-1.2pt) rectangle ++(2.4pt,2.4pt);
\fill[known] (2.3520,2.2132) circle[radius=1.35pt];
\draw[orth,line width=.55pt,fill=white] (2.5480,2.1455) ++(-1.2pt,-1.2pt) rectangle ++(2.4pt,2.4pt);
\fill[known] (2.5480,2.1227) circle[radius=1.35pt];
\draw[orth,line width=.55pt,fill=white] (2.7440,2.0429) ++(-1.2pt,-1.2pt) rectangle ++(2.4pt,2.4pt);
\fill[known] (2.7440,2.0256) circle[radius=1.35pt];
\draw[orth,line width=.55pt,fill=white] (2.9400,1.9348) ++(-1.2pt,-1.2pt) rectangle ++(2.4pt,2.4pt);
\fill[known] (2.9400,1.9218) circle[radius=1.35pt];
\draw[orth,line width=.55pt,fill=white] (3.1360,1.8206) ++(-1.2pt,-1.2pt) rectangle ++(2.4pt,2.4pt);
\fill[known] (3.1360,1.8109) circle[radius=1.35pt];
\draw[orth,line width=.55pt,fill=white] (3.3320,1.6993) ++(-1.2pt,-1.2pt) rectangle ++(2.4pt,2.4pt);
\fill[known] (3.3320,1.6922) circle[radius=1.35pt];
\draw[orth,line width=.55pt,fill=white] (3.5280,1.5701) ++(-1.2pt,-1.2pt) rectangle ++(2.4pt,2.4pt);
\fill[known] (3.5280,1.5649) circle[radius=1.35pt];
\draw[orth,line width=.55pt,fill=white] (3.7240,1.4315) ++(-1.2pt,-1.2pt) rectangle ++(2.4pt,2.4pt);
\fill[known] (3.7240,1.4278) circle[radius=1.35pt];
\draw[orth,line width=.55pt,fill=white] (3.9200,1.2820) ++(-1.2pt,-1.2pt) rectangle ++(2.4pt,2.4pt);
\fill[known] (3.9200,1.2794) circle[radius=1.35pt];
\draw[orth,line width=.55pt,fill=white] (4.1160,1.1194) ++(-1.2pt,-1.2pt) rectangle ++(2.4pt,2.4pt);
\fill[known] (4.1160,1.1177) circle[radius=1.35pt];
\draw[orth,line width=.55pt,fill=white] (4.3120,0.9411) ++(-1.2pt,-1.2pt) rectangle ++(2.4pt,2.4pt);
\fill[known] (4.3120,0.9400) circle[radius=1.35pt];
\draw[orth,line width=.55pt,fill=white] (4.5080,0.7434) ++(-1.2pt,-1.2pt) rectangle ++(2.4pt,2.4pt);
\fill[known] (4.5080,0.7427) circle[radius=1.35pt];
\draw[orth,line width=.55pt,fill=white] (4.7040,0.5213) ++(-1.2pt,-1.2pt) rectangle ++(2.4pt,2.4pt);
\fill[known] (4.7040,0.5209) circle[radius=1.35pt];
\node at (2.45,-.6) {$\theta_F$};
\end{scope}
\begin{scope}[yshift=-1.1cm]
\draw[known,line width=.8pt] (-.3,0)--++(.6,0); \node[right] at (.35,0) {informed value};
\fill[known] (3.05,0) circle[radius=1.35pt]; \node[right] at (3.15,0) {interval rule};
\draw[orth,line width=.55pt] (5.5,0) ++(-1.2pt,-1.2pt) rectangle ++(2.4pt,2.4pt); \node[right] at (5.6,0) {orthogonal rule};
\draw[black!75,densely dashed,line width=.7pt] (8.2,0)--++(.6,0); \node[right] at (8.85,0) {fixed polynomial};
\draw[resmin,dash dot,line width=.8pt] (-.3,-.45)--++(.6,0); \node[right] at (.35,-.45) {residual minimization, same budget};
\end{scope}
\end{tikzpicture}

%% file: sections/hidden.tex
\section{Finite sets: the cost of relying on a candidate}\label{sec:hidden}

For finite sets the answer is negative. The proof of Theorem~\ref{thm:nested} replaces the unknown measure by one whose atoms
may lie anywhere in the interval. For a finite set such atoms may lie outside
the set. We determine what this can cost. Suppose a method is given a
candidate angle set $\Theta_X$, with no assurance that it contains the
angles of the instance. If the candidate is correct, the method should stay
within a fixed factor of the informed value. How good can its guarantee over
all subspace pairs then remain?

For a deterministic method $M$ write
\[
 \err_\Theta(M)=\sup_{(U_A,U_B)\in\Ptheta,\ z_0:\,R>0}
 \frac{r_{\DR}(\widehat z_M)}{R},\qquad
 \err_*(M)=\err_{[0,\pi/2]}(M).
\]

\subsection{A sharp cost for one candidate}

\begin{theorem}[The cost of relying on a candidate set]\label{thm:reliance}
Fix a total budget in~\eqref{eq:adapt-budgets} with
$n=2d+\sigma\ge2$, $\sigma\in\{0,1\}$, and suppose $\dim\HH\ge m+n+2$. For
every $1\le L<\infty$,
\begin{equation}\label{eq:reliance}
 \sup_{\substack{\Theta_X\ \mathrm{finite}\\ E_n(\Theta_X)>0}}\
 \inf_{M:\ \err_{\Theta_X}(M)\le L E_n(\Theta_X)}\ \err_*(M)=\frac12,
\end{equation}
where $M$ ranges over the deterministic methods with at most $m$ calls and
may depend on $\Theta_X$. The value is the same whether or not $R$ is given
to the method. More precisely, the following hold.
\begin{enumerate}
\item For every nonempty closed $\Theta_X$ there is a method, not given $R$,
with $\err_{\Theta_X}(M)\le E_n(\Theta_X)$ and $\err_*(M)\le1/2$, in every
dimension.
\item For all $0<c<1/2$ and $\delta>0$ there are two finite sets
$\Theta_X,\Theta_Y\subset(0,\pi/2]$ with
$0<E_n(\Theta_X),E_n(\Theta_Y)<\delta$ such that every deterministic method
with at most $m$ calls has two instances with $z_0=0$ and $R=1$, whose actual angle sets~\eqref{eq:angle-set} are $\Theta_X$ and $\Theta_Y$ and whose residuals $r_X$ and $r_Y$ satisfy
\begin{equation}\label{eq:reliance-implication}
 r_X\le L E_n(\Theta_X)\quad\Longrightarrow\quad r_Y>c .
\end{equation}
The method may know $R$ and both sets in advance. Each set consists of
$d+1$ acute angles and, precisely when $\sigma=1$, a right angle.
\end{enumerate}
\end{theorem}

Without a requirement on $\Theta_X$ the best full-class value is
$1/(n+1)$, which tends to zero with the budget. The value $1/2$ is what a single composition or transparent call guarantees (Corollary~\ref{thm:contrast} with $k=1$). Thus one additional promise, on a set known in advance, can cost the benefit of all further
calls. The supremum is over candidate sets, which may depend on $n$, $L$, and $c$. The sets constructed in the proof contain nearly coincident angles. By
Theorem~\ref{thm:extra} below, one additional call to the same interface attains
$E_n(\Theta)$ for all closed $\Theta$ simultaneously, including $1/(n+1)$ on
the full class.

\begin{corollary}[Two possible angle sets]\label{thm:hidden}
Under the assumptions of Theorem~\ref{thm:reliance}, for every
$0<L<\infty$ there exist two finite angle sets
$\Theta_X,\Theta_Y\subset(0,\pi/2]$ with
$E_n(\Theta_X),E_n(\Theta_Y)>0$ such that every deterministic method using
at most $m$ calls has an instance with actual angle set
$\Theta\in\{\Theta_X,\Theta_Y\}$ for which
\[
 z_0=0,\qquad R=\dist(0,\Fix T_{\DR})=1,\qquad
 r_{\DR}(\widehat z)> L E_n(\Theta)R .
\]
The method may know $R$ and the two candidate sets in advance. It may choose
arbitrary query points, stopping rules, and outputs.
\end{corollary}
\begin{proof}
Apply part (2) of Theorem~\ref{thm:reliance} with $L'=\max\{1,L\}$,
$c=1/4$ and $\delta=c/L'$. If $r_X>L'E_n(\Theta_X)$, use the first instance.
Otherwise $r_Y>c=L'\delta>L'E_n(\Theta_Y)$.
\end{proof}

It follows that the additional call of Theorem~\ref{thm:extra} is necessary even
to obtain a finite uniform factor over all finite angle sets. Both informed
values are positive, so the loss does not come from a class on which exact
recovery is possible.

\begin{proof}[Proof of Theorem~\ref{thm:reliance}]
Part (1) is Corollary~\ref{cor:floor}(1). It shows that the infimum
in~\eqref{eq:reliance} is over a nonempty set and is at most $1/2$. By
part (2) the supremum is at least every $c<1/2$, since a method with
$\err_{\Theta_X}(M)\le LE_n(\Theta_X)$ satisfies the premise
of~\eqref{eq:reliance-implication}. The method in part (1) does not use $R$, and part (2) allows $R$ to be known, so
the value is the same in both cases. It remains to prove part (2).

Write $x=\sin^2\theta$ and $w(x)=(1-x)^\sigma$. Fix $4c^2<b<1$ and
$0<c_1<\cdots<c_{d-1}<b$, with no $c_j$ if $d=1$. Put $\lambda=0$ if
$\sigma=0$, and if $\sigma=1$ fix $0<\lambda<1$ with $(1-\lambda)b>4c^2$. All
constants $K$ below depend only on $n$, $b$, $\lambda$ and the $c_j$, and may
change from line to line.

\emph{The two node sets.}
For small $h>0$ take
\[
 X=\{h^2,\,2h,\,c_1+h,\ldots,c_{d-1}+h\},\qquad
 Y=\{h,\,c_1,\ldots,c_{d-1},\,b\},
\]
and adjoin $1$ to both sets if $\sigma=1$. Let
$\Theta_D=\{\arcsin\sqrt x:x\in D\}$ for $D=X,Y$. Put
$N=\{2h,c_1+h,\ldots,c_{d-1}+h\}$ and
\[
 Q(x)=\prod_{g\in N}\Bigl(1-\frac xg\Bigr),\qquad
 Q_Y(x)=\Bigl(1-\frac xb\Bigr)\prod_{j=1}^{d-1}\Bigl(1-\frac x{c_j}\Bigr).
\]
Each set has $d+1$ nodes in $(0,1)$, where the weight $xw(x)$ is positive,
so $E_n(\Theta_D)=0$ would require a polynomial in $\Pi_d$ with $d+1$
roots. On $X$ the trial polynomial $Q$ vanishes at every node of $(0,1)$
except $h^2$, and on $Y$ the polynomial $Q_Y$ vanishes at every such node
except $h$. At these exceptions both have values in $(0,1)$, and $w(1)=0$ if
$\sigma=1$. Hence
\begin{equation}\label{eq:hidden-upper}
 0<E_n(\Theta_X)\le h,\qquad 0<E_n(\Theta_Y)\le\sqrt h .
\end{equation}

\emph{Matching the moments.}
Consider the $n+2$ distinct nodes
\[
 h^2<h<2h<c_1<c_1+h<\cdots<c_{d-1}<c_{d-1}+h<b,
\]
followed by $1$ if $\sigma=1$, and assign them alternately to $X$ and to
$Y$, starting with $X$. A possible last node $1$ is thus assigned to $X$. We
use the interpolation weights in the feasibility argument of Wu and
Yang~\cite[arXiv version, proof of Theorem~2.2.1]{WuYangPoly2020}. Let $V$
be the monic polynomial with these $n+2$ roots and give each node $s$ the
weight $a_s=1/|V'(s)|$ in its assigned group. For $0\le j\le n$,
interpolation of $z^j$ gives
\[
 z^j=\sum_s\frac{s^jV(z)}{(z-s)V'(s)},\qquad
 \sum_s\frac{s^j}{V'(s)}=0,
\]
where the second identity compares the coefficients of $z^{n+1}$. The signs
of $V'(s)$ alternate, so the two groups have equal moments of all orders
$0\le j\le n$. Divide by their common mass to obtain probability measures
$\nu_X,\nu_Y$, and put
\[
 \mu_D=(1-\lambda)\nu_D+\lambda\delta_1\qquad(D=X,Y).
\]
The support of $\mu_D$ is exactly $D$, the moments of $\mu_X$ and $\mu_Y$
agree up to order $n$, and $F_{\mu_D}=(1-\lambda)F_{\nu_D}$, since the weight
in $F$ vanishes at $1$ if $\sigma=1$.

\emph{A common polynomial.}
Both model dimensions are $2(d+1)+\sigma=n+2$. By
Lemma~\ref{lem:common-poly} there are two instances with the same history
and output, with $z_0=0$, $R=1$, and actual angle sets $\Theta_X$ and
$\Theta_Y$, and one polynomial $\varpi\in\Pi_d$ such that
\begin{equation}\label{eq:hidden-common}
 r_D^2\ge F_{\mu_D}(\varpi)\qquad(D=X,Y).
\end{equation}
The equal unit masses allow $R$ to be disclosed. The nodes and masses do not
depend on the method.

\emph{A small loss on $X$ determines the polynomial.}
As $h\downarrow0$, with $\Gamma=\prod_jc_j$ and empty products equal to one,
\begin{equation}\label{eq:hidden-weights}
 a_{h^2}\sim a_{2h}\sim\frac1{2h^2b\Gamma^2},\qquad
 a_h\sim\frac1{h^2b\Gamma^2},\qquad
 a_b\to\frac1{b^3(1-b)^\sigma\prod_j(b-c_j)^2},
\end{equation}
while $a_{c_j}$ and $a_{c_j+h}$ are bounded above and below by positive
multiples of $1/h$. Indeed, each fixed $c_j$ has the node $c_j+h$ at distance $h$
and all other nodes at distances bounded away from zero. A possible weight at $1$
stays bounded. Thus the common mass of the two groups is asymptotic to
$1/(h^2b\Gamma^2)$, and
\[
 \nu_X(\{2h\})\to\tfrac12,\qquad \nu_X(\{c_j+h\})\ge h/K,\qquad
 \nu_Y(\{b\})\le Kh^2 .
\]
Every $g\in N$ therefore satisfies
$F_{\mu_X}(\varpi)\ge (h/K)\,\varpi(g)^2$. For $g=2h$ the factor $h$ comes
from the weight $xw(x)$, and for the other nodes from the mass.
Interpolation at $\{0\}\cup N$ gives
\[
 \varpi(b)-Q(b)=\sum_{g\in N}\varpi(g)\ell_g(b),\qquad
 \ell_g(b)=\frac bg\prod_{\substack{g'\in N\\g'\ne g}}\frac{b-g'}{g-g'},
\]
since $\varpi-Q$ vanishes at zero and $Q$ vanishes on $N$. Here
$|\ell_{2h}(b)|\le K/h$ and the other $\ell_g(b)$ are bounded. Hence
$|\varpi(b)-Q(b)|\le Kh^{-3/2}F_{\mu_X}(\varpi)^{1/2}$.

\emph{The loss on $Y$.}
Keep only the node $b$ in $F_{\mu_Y}(\varpi)$. Since
$\nu_Y(\{b\})\le Kh^2$,
\begin{equation}\label{eq:hidden-tradeoff}
 F_{\mu_Y}(\varpi)^{1/2}\ge \kappa_h-Kh^{-1/2}F_{\mu_X}(\varpi)^{1/2},
 \qquad
 \kappa_h^2=(1-\lambda)\,\nu_Y(\{b\})\,bw(b)\,Q(b)^2 .
\end{equation}
Since $Q(b)^2\sim b^2\prod_j(b-c_j)^2/(4h^2\Gamma^2)$,~\eqref{eq:hidden-weights} gives
\begin{equation}\label{eq:hidden-limit}
 \kappa_h^2\longrightarrow(1-\lambda)\,b\Gamma^2\cdot
 \frac{b(1-b)^\sigma}{b^3(1-b)^\sigma\prod_j(b-c_j)^2}
 \cdot\frac{b^2\prod_j(b-c_j)^2}{4\Gamma^2}
 =(1-\lambda)\frac b4>c^2 .
\end{equation}
If $r_X\le LE_n(\Theta_X)\le Lh$, then \eqref{eq:hidden-common}
and~\eqref{eq:hidden-tradeoff} give $r_Y\ge\kappa_h-KL\sqrt h$. This exceeds
$c$ for all sufficiently small $h$. We fix such an $h$ with $\sqrt h<\delta$
before the method is run.
\end{proof}

The construction also shows how fast the uniform factor in
Corollary~\ref{thm:hidden} grows. The two informed values are at most $h$ and
$\sqrt h$. If $\chi_h$ denotes the larger of the ratios $r_D/E_n(\Theta_D)$, then
$\kappa_h\le r_Y+Kh^{-1/2}r_X\le(1+K)\chi_h\sqrt h$, so $\chi_h$ is at least of
order $h^{-1/2}$.

\paragraph{An example with six projections}
Take three transparent calls, so $n=4$, and $\dim\HH\ge9$. The same
construction with $h=10^{-3}$, and with smallest node $10^{-10}$ in place of
$h^2$, gives in the variable $\sin^2\theta$
\[
 X=\{10^{-10},\,0.002,\,0.401\},\qquad Y=\{0.001,\,0.4,\,0.99\},
\]
with $E_4(\Theta_X)\le10^{-5}$. Allowing the method ten times the informed
value on $\Theta_X$ still forces $r_Y>0.492$ on an instance with $R=1$. This
follows from the explicit form
\[
 r_Y\ge\sqrt{b\,\nu_Y(\{b\})}\,\Bigl(|Q(b)|-r_X\sum_{g\in N}
 \frac{|\ell_g(b)|}{\sqrt{g\,\nu_X(\{g\})}}\Bigr)
\]
of~\eqref{eq:hidden-tradeoff}, evaluated in rational arithmetic with outward rounding.

\paragraph{Related trade-offs}
In statistics, the constrained risk inequality of Brown and
Low~\cite{BL1996} shows that a small risk at one parameter value forces a
large risk at another. For online algorithms with untrusted predictions, the
requirements on $\Theta_X$ and on the full class correspond to consistency
and robustness, and lower bounds and optimal trade-offs are known for
problems such as ski rental~\cite{WZ2020}. The price of adaptivity in
stochastic convex optimization~\cite{CH2024} is, like the uniform factor
used here, a ratio to the value attainable when the class is known. Here the replies are exact, and the obstruction in our construction is the single moment of positive order
that the calls leave undetermined. The sharp constant $1/2$ is the same for every degree $n\ge2$ and every fixed
$L$.

\subsection{Nested candidates}\label{sec:hidden-scale}

The intervals in Theorem~\ref{thm:nested} are nested, and one method serves
all of them. This is not a consequence of nesting alone.

\begin{corollary}[Two nested sets]\label{cor:nested-sets}
Under the assumptions of Theorem~\ref{thm:reliance}, for every
$1\le L<\infty$ there are finite sets
$\Theta_X\subset\Theta_Z\subset(0,\pi/2]$ with positive informed values such
that no deterministic method with at most $m$ calls, even if given both sets
and $R$, satisfies $r_{\DR}(\widehat z)\le LE_n(\Theta)R$ on $\Ptheta$ for both
$\Theta=\Theta_X$ and $\Theta=\Theta_Z$.
\end{corollary}
\begin{proof}
Use the sets in the proof of Theorem~\ref{thm:reliance} with $c=1/4$, and put
$Z=X\cup Y$ and $\Theta_Z=\{\arcsin\sqrt x:x\in Z\}$. The polynomial $Q_Y$
vanishes at $b$ and at every $c_j$, and $|Q_Y(c_j+h)|=O(h)$. It has values in
$(0,1)$ at $h^2$, $h$, and $2h$, and the weight vanishes at a possible node
$1$. Hence $0<E_n(\Theta_Z)\le\sqrt{2h}$ for small $h$. Choose $h$ so small
that also $L\sqrt{2h}\le1/4$. If the bound holds on $\Theta_X$,
then~\eqref{eq:reliance-implication} gives $r_Y>1/4\ge LE_n(\Theta_Z)$ on an
instance with $R=1$ and angle set $\Theta_Y\subset\Theta_Z$. The bound fails on
$\Theta_Z$.
\end{proof}

\subsection{Recovery with one additional call}\label{sec:recovery}

The conflict disappears once the missing moment is observed. The method is
then the classical residual minimization over the trajectory.

\begin{theorem}[One additional call]\label{thm:extra}
For each total budget in~\eqref{eq:adapt-budgets}, a deterministic
method using at most $m+1$ calls to that interface and given neither
$\Theta$ nor $R$ satisfies
\[
 r_{\DR}(\widehat z)\le E_n(\Theta)R
\]
simultaneously on $\mathcal P(\Theta)$ for every nonempty closed
$\Theta\subseteq[0,\pi/2]$, in every dimension. For $n\le1$ the
original budget suffices.
\end{theorem}

\begin{proof}
With $m_n$ available, minimize~\eqref{eq:adapt-loss} over
$\mathcal A_d$. This is finite-dimensional least squares, with ties
resolved by the minimum Euclidean norm of the coefficient vector.
The minimum is bounded by the cost of a minimizer
of~\eqref{eq:adapt-weight} for every admissible $\Theta$, giving the
claim by~\eqref{eq:adapt-radius}. For $n\le1$ the only candidate is
$p=1$.
\end{proof}

For separate access, and for transparent access when $k\ge2$, the
least-squares problem is energy minimization on a Krylov space. The points $u_{2s+\sigma}$
lie in $U_i$ if $\sigma=0$ and in $U_j$ if $\sigma=1$, where $j$ is the letter other than $i$,
and the energy operator is $I-G_i$ in the first case and $I-G_j$ in the second. This is the conjugate-gradient comparison
in~\cite[Section~6]{KJA2010} and~\cite[Theorem~7.1 and (119d)]{Thao2026}.
The same factor-one comparison with a polynomial of the prescribed
degree occurs in~\cite[(24)--(26) and (32)]{Nem1992} for linear
systems with the right-hand side given. Here the last diagonal entry of the
Gram matrix of the $g_s$ requires projecting $u_n$.
For composition access the equivalent minimization over all affine
combinations of $y_0,\ldots,y_n$ is reduced rank extrapolation~\cite[(2.3), (2.6), and (2.15)]{Sidi2017}, since the successive
differences are $-2c_j$. Indeed, averaging a real polynomial with its
degree-$n$ reversal can only decrease its modulus on the unit circle,
so restriction to the symmetric polynomials in Lemma~\ref{lem:moments}
preserves the minimum.

Full-memory Anderson acceleration is essentially equivalent to the generalized minimal residual method (GMRES) in
the sense of~\cite[Theorem~2.2]{WN2011}. It forms an affine combination of the evaluated
iterates whose weights minimize the norm of the same combination of their residuals~\cite[Definition~2.1 and Lemma~2.4]{JSY2026}, and the
residual of the output is the resolvent applied to that combination. The output need not attain the instance minimum of the same degree, as the example before Theorem~\ref{thm:nested} shows for linear resolvents. Its degree-$n$ coefficients are
selected from the residuals of $n+1$ evaluated iterates; the proof of~\cite[Theorem~8.1]{JSY2026} likewise uses
$\nu+1$ evaluations for degree~$\nu$, in the sense of~\cite[Definition~2.2]{JSY2026}.

The one-step bound of Traub and
Wo\'zniakowski~\cite[Theorem~3.1 and Example~3.2]{TW1984} for matrix--vector
information counts the steps needed for a common tolerance over
an orthogonally invariant class, whereas Theorem~\ref{thm:extra} and
Corollary~\ref{thm:hidden} compare with the informed value of each angle set at
the original budget.

%% file: sections/first_input.tex
\section{Further consequences}\label{sec:further}

The results of this section extend the main theorems in three directions. The first
changes one projection input, the second replaces projections by products with a linear
operator, and the third withholds the upper endpoint of the interval.

\subsection{Which projection input matters}\label{sec:firstpair}

For transparent access the conflict in Theorem~\ref{thm:reliance} can be
removed at no extra cost by changing a single projection input. We call the two
projections of a transparent call at the beginning of a run the standard first pair. When
$\Theta$ is known, replacing the first transparent call by the projections
$u_0=J_Bz_0$ and $u_1=J_Au_0$ gains one degree
(Section~\ref{sec:exchange-consequences}). When $\Theta$ is unknown, the additional projection supplies the missing
moment instead. The comparison below is with the informed value $E_{2k-2}(\Theta)$ of standard transparent access at the same cost, not with the value $E_{2k-1}(\Theta)$ that the modified calls attain when $\Theta$ is known.

\begin{corollary}[Changing the first pair]\label{cor:firstpair}
Let $k\ge2$ and $n=2k-2$.
\begin{enumerate}
\item At a cost of $2k$ projections, evaluate $u_0=J_Bz_0$ and
$u_1=J_Au_0$, and then make $k-1$ transparent calls at
$u_1,u_3,\ldots,u_{2k-3}$. A single output rule, given neither $\Theta$ nor
$R$, guarantees
\[
 r_{\DR}(\widehat z)\le E_{2k-2}(\Theta)R\quad\text{on }\Ptheta
 \text{ for every nonempty closed }\Theta\subseteq[0,\pi/2],
\]
in every dimension. In particular $r_{\DR}(\widehat z)\le R/(2k-1)$ on every
instance.
\item Let $\dim\HH\ge4k+1$, and consider the methods that begin with a
transparent call at an arbitrary point and then make at most $2k-2$ further
projections, whose labels and points may depend on the entire history. For every $L<\infty$ there are two finite angle sets with positive informed
values such that no method in this class, even if given both sets and $R$,
attains the factor $L$ relative to $E_{2k-2}(\Theta)R$ on both. If $k\ge3$, then \eqref{eq:reliance} with $n=2k-2$ also holds for
this class of methods, for every $1\le L<\infty$.
\end{enumerate}
\end{corollary}
\begin{proof}
By Section~\ref{sec:exchange-consequences}, the calls in (1) give
the alternating trajectory $u_0,\ldots,u_{2k-1}$. This is the trajectory of
Lemma~\ref{lem:moments} for $2k-1$ separate calls, of degree $n=2k-2$,
together with the one further call that supplies $m_n$. The proof of
Theorem~\ref{thm:extra} applies. Explicitly, return
$\sum_{j=0}^{k-1}\beta_ju_{2j}$ with real coefficients minimizing
\[
 \Bigl\|\sum_{j=0}^{k-1}\beta_j(u_{2j}-u_{2j+1})\Bigr\|
 \quad\text{subject to}\quad\sum_{j=0}^{k-1}\beta_j=1 .
\]
Part (2) is proved in Appendix~\ref{sec:firstpair-proof}.
\end{proof}

Thus freedom in the later queries does not compensate for a standard first
pair. In the six-projection
example, let $\dim\HH\ge13$ and add the node $0.401$ to $Y$. Every method
that starts with a transparent call, then chooses four projections freely,
and stays within ten times the informed value on $\Theta_X$ has residual
greater than $0.490$ on some instance with $R=1$. The modified first pair
followed by two transparent calls attains $E_4(\Theta_X)$ and, on the full
class, $1/5$.

%% file: sections/systems.tex
\subsection{Consistent linear systems}\label{sec:systems}

In even degree with $\theta_{\max}=\pi/2$, the proof of
Theorem~\ref{thm:nested} uses only the observed moments and the form of the
loss. It therefore applies whenever these two ingredients are available. We
record one such case.

Let $\mathsf A:\mathcal X\to\mathcal Y$ be a bounded linear operator between real
Hilbert spaces with $\norm{\mathsf A}\le1$, let $0\ne g\in\operatorname{ran}\mathsf A$, and let
$x^\dagger$ be the solution of $\mathsf Ax=g$ of least norm. A deterministic method
receives $g$. In each call it chooses one of the two operators $\mathsf A$, $\mathsf A^*$ and
a vector, and it receives the product. Its output
$\widehat x\in\mathcal X$ is measured by
$\norm{g-\mathsf A\widehat x}/\norm{x^\dagger}$. For $0\le a\le1$ let $\mathcal L(a)$ be
the class of these problems for which the spectrum of $\mathsf A^*\mathsf A$ on
$(\ker\mathsf A)^\perp$ is contained in $[a,1]$, and put
$\Theta_a=[\arcsin\sqrt a,\pi/2]$.

\begin{corollary}[Unknown lower spectral bound]\label{cor:systems}
Let $d\ge1$. A single method with $2d-1$ products, given neither $a$ nor
$\norm{x^\dagger}$, satisfies
\[
 \norm{g-\mathsf A\widehat x}\le E_{2d}(\Theta_a)\,\norm{x^\dagger}
 \quad\text{on }\mathcal L(a)\quad\text{for every }0\le a\le1 .
\]
If $\dim\mathcal X,\dim\mathcal Y\ge3d+1$, then for each $a$ no method with at
most $2d$ products has a better guarantee on $\mathcal L(a)$, even if $a$ and
$\norm{x^\dagger}$ are given.
\end{corollary}
\begin{proof}
Let $\mu$ be the spectral measure of $x^\dagger$ for $\mathsf A^*\mathsf A$. It has mass
$\norm{x^\dagger}^2$ and no atom at zero, since $x^\dagger\perp\ker\mathsf A$. Put
$w_0=g$, and compute $w_{j+1}=\mathsf A^*w_j$ for even $j$ and $w_{j+1}=\mathsf Aw_j$ for odd
$j$. Then $\norm{w_j}^2=M_{j+1}(\mu)$, so $2d-1$ products give
$M_1(\mu),\ldots,M_{2d}(\mu)$. For $\varpi(x)=1+\sum_{i=1}^dc_ix^i$ the point
$\widehat x=-\sum_{i=1}^dc_iw_{2i-1}$ satisfies
$x^\dagger-\widehat x=\varpi(\mathsf A^*\mathsf A)x^\dagger$, whence
\[
 \norm{g-\mathsf A\widehat x}^2=\int x\,\varpi(x)^2\,d\mu(x).
\]
Transport $x\,d\mu(x)$ by $t=1-x$ to a measure $\eta$. Its moments
$m_0,\ldots,m_{2d-1}$ are then known, its support lies in $[0,1-a]$, it has no
atom at $1$, and $\int(1-t)^{-1}\,d\eta=\norm{x^\dagger}^2$. These are the
properties in Lemma~\ref{lem:moments} for $n=2d$, with $R$ replaced by
$\norm{x^\dagger}$. The proof of Theorem~\ref{thm:nested} with
$\theta_{\max}=\pi/2$ uses nothing else about the instance and gives the first
claim. The lower bound is proved in Appendix~\ref{sec:systems-lower}.
\end{proof}

For known $a$, the value $E_{2d}(\Theta_a)$ belongs to the setting of
Nemirovsky~\cite[Section~1.3 and Theorem~2]{Nem1992}, where one query returns
$\mathsf Av$ and $\mathsf A^*v$ together. Ouyang and Xu~\cite{OX2021} prove lower bounds for
bilinear saddle-point problems, whose first-order information also involves
both operators. The new statement is that not knowing $a$ costs nothing
already at $2d-1$ products. After $d$ steps, the algorithm LSQR minimizes $\norm{g-\mathsf Ax}$ over
the span of $w_1,w_3,\ldots,w_{2d-1}$, and Craig's method minimizes
$\norm{x-x^\dagger}$ over the same space~\cite[Section~7.2]{PS1982}. The Craig
point is determined by $M_1,\ldots,M_{2d}$. The LSQR point also depends on
$M_{2d+1}=\norm{\mathsf Aw_{2d-1}}^2$ and hence requires one more product. The rule in
Corollary~\ref{cor:systems} combines the LSQR point after $d-1$ steps with the
Craig point after $d$ steps, as in~\eqref{eq:smoothing}.

\begin{example}[One product]\label{ex:one-product}
Let $d=1$ and $\rho=\norm{\mathsf A^*g}^2/\norm g^2$. Here $r=1-\rho$ in
Example~\ref{ex:adapt-two}, so the rule returns
\[
 \widehat x=c\,\mathsf A^*g,\qquad
 c=\begin{cases}4/3,&\rho\le1/2,\\ (1-\rho+\rho^2)^{-1},&\rho\ge1/2.\end{cases}
\]
Minimizing the distance to $x^\dagger$ on the same line gives the step length $1/\rho$ instead. This is also the first step of the adaptive method of Goujaud,
Taylor, and Dieuleveut~\cite[Theorem~1]{GTD2024}, which uses the optimal value
of the objective and no spectral bounds. For $\mathsf A=\operatorname{diag}(1/2,1)$ and
$x^\dagger=(\sqrt8,1)/3$ we have $\rho=1/2$ and
$\norm{g-c\mathsf A\mathsf A^*g}^2=\tfrac19+\tfrac18(c-\tfrac43)^2$. The step length $4/3$ thus attains the informed value $1/3$ for $a=1/4$, whereas the step length $2$ gives $1/\sqrt6$.
\end{example}

%% file: sections/twoends.tex
\subsection{Intervals with both endpoints unknown}\label{sec:twoends}

In odd degree Theorem~\ref{thm:nested} needs neither endpoint. In even degree the
method uses $\theta_{\max}$. We bound the cost of withholding it, and determine this cost in degree two.

\begin{proposition}[Unknown intervals in even degree]\label{prop:twoends}
Let $n=2d\ge2$ in~\eqref{eq:adapt-budgets} and disclose neither endpoint nor $R$.
\begin{enumerate}
\item In every dimension, a single deterministic method using at most $m$ calls guarantees
\[
 r_{\DR}(\widehat z)\le\frac{n+1}2\,E_n(\Theta)R
 \quad\text{for every closed angle interval }\Theta
 \text{ and every instance in }\Ptheta .
\]
\item If $n=2$ and $\dim\HH\ge m+3$, the factor $3/2$ is the least possible. This remains true if only
intervals of positive length are considered.
\end{enumerate}
\end{proposition}
\begin{proof}
(1) Use Lemma~\ref{lem:moments} and transport $d\eta(t)/(1-t)$ to $x=1-t$
as in Theorem~\ref{thm:criterion}. The resulting measure $\mu$ on
$[a,b]=\sin^2\Theta$ has mass at most $R^2$. If $M_1=0$, the output in
Lemma~\ref{lem:moments} is already exact. Otherwise minimize
$\int\varpi^2\,d\mu$ over $\Pi_d$, breaking ties by minimum coefficient
norm. The unknown mass $M_0$ contributes only an additive constant, and
the observed $M_1,\ldots,M_{2d}$ determine all remaining terms. Return
the output for $p(t)=\varpi(1-t)$.

For the analysis only, normalize $\mu$ to a probability measure and take
expectations with respect to it. Put $N=n+1$ and
\[
 I_j=\mathbb E[x^j\varpi^2]\quad(j=-1,0,1),\qquad E=E_n(\Theta).
\]
It suffices to prove $\sqrt{I_1}\le NE/2$. First-order optimality gives
$\mathbb E[\varpi q]=I_0$ for every $q\in\Pi_d$. Thus $\mathbb E[\varpi]=I_0$ and
$\mathbb E[x\varpi]=0$, whence
\[
 I_1\le I_1+\tfrac14\mathbb E[x]=\mathbb E\bigl[x(\varpi-\tfrac12)^2\bigr]
 \le b\,\mathbb E\bigl[(\varpi-\tfrac12)^2\bigr]=\tfrac b4 .
\]
Set $s=\sqrt{a/b}$. If $s\le\sin(\pi/(2N))$, scaling $x$ by $b$
in~\eqref{eq:En-reduced} gives $E=\sqrt b/N$ by the node criterion of
Lemma~\ref{lem:En-props}, and the claim follows.

Otherwise $a>0$. Take a minimizer $q$ in~\eqref{eq:En-reduced}. By Cauchy--Schwarz,
$I_0^2=(\mathbb E[\varpi q])^2\le I_{-1}E^2$. Integrating
$(x-a)(b-x)/x\ge0$ against the normalized measure weighted by $\varpi^2$ gives
\[
 2\sqrt{abI_1I_{-1}}\le I_1+abI_{-1}\le(a+b)I_0.
\]
If $I_{-1}=0$, the loss is zero. Otherwise $\sqrt{I_1}\le(s+s^{-1})E/2$. The chord bound for sine on $[0,\pi/6]$
gives $s\ge3/(2N)$ since $N\ge3$. Hence
$s+s^{-1}\le1+2N/3\le N$, which proves the assertion.

(2) For $0<t<1$ use Lemma~\ref{lem:common-poly} with
\[
 \mu_1=\tfrac12(1+t)^2\,\delta_{2t/(1+t)},\qquad \mu_2=\delta_t+t^2\delta_1 .
\]
Both measures have $M_1=t(1+t)$ and $M_2=2t^2$, and their model dimensions are two and three.
The angle set of the first instance is a single point, whose informed value is zero. A finite factor
therefore forces zero residual on this instance. If only intervals of positive length are allowed, the same
follows by shrinking them to this point. Thus the common polynomial is
$\varpi(x)=1-(1+t)x/(2t)$. On the second instance the atom at $1$ alone gives
\[
 \frac{r_2^2}{M_0(\mu_2)}\ge\frac{t^2\varpi(1)^2}{1+t^2}=\frac{(1-t)^2}{4(1+t^2)}
 \longrightarrow\frac14\quad\text{as }t\downarrow0 .
\]
Since $E_2([0,\pi/2])=1/3$, the factor is at least $3/2$.
\end{proof}

In degree two the rule of part~(1) is $\varpi(x)=1-(M_1/M_2)x$.

\paragraph{Known methods that select the same point}
The rule minimizes the distance to the solution over the available outputs, and its output is
known in several settings. In degree two, for separate and transparent access, it is the two-subspace line search
of~\cite[Section~4]{B2016} and~\cite[Theorem~3.2]{BC2026}, started at the point $u_0$ of
Lemma~\ref{lem:moments}. In degree $2d$ it is the
minimum-error Krylov iterate of~\cite[Theorems~11 and~12]{HR2026} for a consistent finite-dimensional system with
the two blocks taken in the order $j,i$, started at the same point. For composition access it is the projection of the
nearest fixed point onto $\operatorname{aff}\{\SDR^jz_0:0\le j\le n\}$, which is the circumcenter of this orbit
segment~\cite[Theorem~3.3(ii)]{BOW2020}. In finite dimensions it is also the Lyapunov
surrogate extrapolate of~\cite[Definition~14 and Lemma~15]{CollardLindstrom2026} when the first $n$ DR differences are
linearly independent, with the subspaces ordered to give $R_AR_B$. The query locations of these methods may differ.

%% file: sections/conclusion.tex
\section{Conclusion}\label{sec:scope}

For known angles, composition, transparent, and separate access lead to one
weighted polynomial problem, which determines their exact minimax values at
every finite budget and on every closed angle class, under the dimension
bounds of Theorem~\ref{thm:exchange}. These values are the benchmark for methods
that do not know the angles. When the initial distance is unknown as well, the degree also
determines which guarantees can hold simultaneously for several angle sets.

Whether the benchmark is attainable without knowing the angles depends on the one
quantity that the calls leave undetermined. For intervals with a fixed upper endpoint
one choice of coefficients is valid for all its possible values, and one method attains the informed
value for every lower endpoint. In odd degree the same guarantee holds
without either endpoint. For finite angle sets and degrees at least two, no such choice exists. In
sufficiently large dimension, meeting any fixed multiple of the informed value
on one candidate set can force a residual arbitrarily close to
$R/2$ on another, even when the initial distance is given, and $R/2$ can
always be guaranteed. For each fixed factor, two nested finite sets already suffice to rule it out. One
additional call to the same interface determines this quantity. It is necessary and sufficient for factor
one over finite angle sets, and it suffices over arbitrary closed sets.

For implementations these results mean that the two projections already computed in a
DR step are worth keeping, and that no lower bound on the angles has to be estimated to obtain the interval guarantee.
Compared with residual minimization at the same budget, the interval rule gains most when the angles are bounded
away from zero or the budget is small. The gain is slight when many calls are made and the angles can be close to zero. A list of candidate angle sets, in
contrast, should be used only with a safeguard such as that of Corollary~\ref{cor:floor}, or with one additional call. With
at least two transparent calls, changing one projection input in the first call has the same effect as the
additional call, at the original cost. For consistent linear systems with a known upper bound on the operator norm, the interval rule attains
the best guarantee for a known spectral interval without a lower spectral bound.

The following question remains open. What is the optimal uniform factor at even degrees
above two when both interval endpoints are hidden? Proposition~\ref{prop:twoends} shows that it
is at most $(n+1)/2$.

%% file: sections/appendix_proofs.tex
\section{Scalar minimization and extremal measures}\label{sec:sm-exchange}

This appendix proves Lemmas~\ref{lem:En-props} and~\ref{lem:dual-measure} and the
decay estimate in Corollary~\ref{cor:critical-budget}.

\subsection{Reduction to a real interval}\label{sec:app-scalar}

Let $\Theta\subseteq[0,\pi/2]$ be nonempty and closed, and let $n\ge0$.
For real polynomials of degree at most $n$, write
\[
 M_\Theta(P)=\max_{\theta\in\Theta}\sin\theta\,|P(e^{2i\theta})|,
 \qquad \mathcal A_n=\{P\in\mathbb R[\zeta]:\deg P\le n,\ P(1)=1\}.
\]

\begin{lemma}[Attainment and monotonicity]\label{lem:app-wellposed}
The seminorm $M_\Theta$ attains its minimum $E_n(\Theta)$ on $\mathcal A_n$.
Moreover $E_0(\Theta)=\max_{\theta\in\Theta}\sin\theta$, and $E_n(\Theta)$
is nonincreasing in $n$ and nondecreasing under inclusion of angle sets.
\end{lemma}
\begin{proof}
The map $P\mapsto(\theta\mapsto\sin\theta\,P(e^{2i\theta}))$ is real linear
into $C(\Theta,\mathbb C)$, and $M_\Theta$ is the uniform norm of its image.
The image of $\mathcal A_n$ is a nonempty finite-dimensional affine space.
Intersecting it with the closed ball of radius $M_\Theta(1)$ gives a compact
set containing a point of minimum norm. The remaining claims follow from
$\mathcal A_0=\{1\}$, $\mathcal A_n\subseteq\mathcal A_{n+1}$ and the
definition of the maximum.
\end{proof}

\begin{lemma}[Reciprocal symmetrization]\label{lem:app-reduction}
Write $n=2d+\sigma$, $\sigma\in\{0,1\}$, let $x=\sin^2\theta$, and put
$w_n(\theta)=\sin\theta\,(\cos\theta)^\sigma$, with the zeroth power
understood as $1$. Then
\[
 E_n(\Theta)=
 \min_{\deg\varpi\le d,\ \varpi(0)=1}
 \max_{\theta\in\Theta} w_n(\theta)|\varpi(x)|.
\]
A minimizer on the right gives a self-reciprocal minimizer on the left by
\[
 P(\zeta)=\zeta^d\left(\frac{1+\zeta}{2}\right)^\sigma
 \varpi\!\left(\frac{2-\zeta-\zeta^{-1}}4\right).
\]
\end{lemma}
\begin{proof}
The reversal $P^\#(\zeta)=\zeta^nP(1/\zeta)$ preserves $P(1)$ and has
the same modulus as $P$ on the unit circle. Thus $(P+P^\#)/2$ is
self-reciprocal and cannot increase the modulus at any point of that circle.
In the displayed construction the factor $\zeta^d$ clears all negative
powers, and the result has degree at most $n$ and equals its reversal.
On the unit circle,
\[
 e^{-in\theta}P(e^{2i\theta})=(\cos\theta)^\sigma\varpi(\sin^2\theta).
\]
This identity gives injectivity on all real polynomials of degree at most
$d$. Since the space of self-reciprocal polynomials with reversal index $n$
has $d+1$ free coefficients, the construction is onto. The normalization
is $P(1)=\varpi(0)$. Now apply Lemma~\ref{lem:app-wellposed}.
\end{proof}

\subsection{Extremal measures and their dimension}

For a finitely supported probability measure
$\mu=\sum_j\mu_j\delta_{\theta_j}$ on $[0,\pi/2]$ write
$\Phi(P,\mu)=\sum_j\mu_j\sin^2\theta_j\,|P(e^{2i\theta_j})|^2$.
The following form of the uniform approximation
criterion~\cite{Cheney1966} includes the squared-error consequence we need.

\begin{lemma}[Active points]\label{lem:app-best-approx}
Let $g_0,\ldots,g_d$ be real continuous functions on $\Theta$.
Suppose $f_*=g_0+\sum_{\ell=1}^d c_\ell^*g_\ell$ has least uniform norm
$E>0$ among all $f=g_0+\sum_{\ell=1}^d c_\ell g_\ell$.
There are $1\le r\le d+1$ distinct points with $|f_*(\theta_j)|=E$ and
positive weights summing to one such that
\[
 \sum_{j=1}^r\mu_j f_*(\theta_j)g_\ell(\theta_j)=0
 \quad(1\le\ell\le d),\qquad
 \sum_{j=1}^r\mu_j f(\theta_j)^2\ge E^2 .
\]
\end{lemma}
\begin{proof}
Write $g=(g_1,\ldots,g_d)$. The convex hull of the vectors
$f_*(\theta)g(\theta)$ at active points is compact and contains zero.
Indeed, strict separation otherwise gives a vector $v$ with
$f_*\,v^\top g$ uniformly positive on a neighborhood of the active set.
Subtracting $\varepsilon v^\top g$ from $f_*$ strictly reduces its squared
modulus there for small $\varepsilon>0$, while the compact complement
has uniform slack. Carath\'eodory's theorem gives the stated points and
weights, taking any active point if $d=0$. Expanding
$f^2=(f_*+(f-f_*))^2$ makes the weighted cross term vanish.
\end{proof}

\begin{lemma}[The full-class extremal measure]\label{lem:app-full-class}
Let $N=n+1$, $\theta_j=(2j-1)\pi/(2N)$ for $1\le j\le\lceil N/2\rceil$,
and $\varrho_j=2$ except that $\varrho_j=1$ when $\theta_j=\pi/2$. Then
\[
 P_n(\zeta)=\frac1N\sum_{\ell=0}^{N-1}\zeta^\ell,\qquad
 \mu_j=\frac{\varrho_j}{N^2\sin^2\theta_j}
\]
satisfy $\sin\theta\,|P_n(e^{2i\theta})|=|\sin(N\theta)|/N$,
$\sum_j\mu_j=1$, and $\Phi(P,\mu)\ge N^{-2}$ for every $P\in\mathcal A_n$.
Thus $E_n(\Theta)\le1/N$, with equality whenever $\Theta$ contains all
these nodes.
\end{lemma}
\begin{proof}
We group pairs of conjugate nodes in the circle construction of
Jia, Shehu, and Yao~\cite[Theorems~4.4 and~4.7]{JSY2026}.
The geometric sum gives the formula for $P_n$, including $\theta=0$
by continuity. For $\Omega=\{\omega:\omega^N=-1\}$, orthogonality of
the powers $0,\ldots,N-1$ on $\Omega$ gives
\[
 \Phi(P,\mu)=\frac1{N^2}\sum_{\omega\in\Omega}|P(\omega)|^2
 =\frac1N\sum_{\ell=0}^{N-1}\alpha_\ell^2\ge\frac1{N^2},
 \qquad P(\zeta)=\sum_\ell\alpha_\ell\zeta^\ell\in\mathcal A_n .
\]
Here $\varrho_j$ counts the roots represented by $\theta_j$ and the inequality
uses $\sum_\ell\alpha_\ell=1$. Equality holds for $P_n$. Since its weighted
modulus equals $1/N$ at every node, the weights sum to one. If the nodes
belong to $\Theta$, the weighted mean square is at most $M_\Theta(P)^2$.
\end{proof}

\begin{lemma}[Existence and least dimension of extremal measures]\label{lem:app-extremal-measure}
Let $n=2d+\sigma$ as above.
\begin{enumerate}
\item For every finitely supported probability measure on $\Theta$,
$\min_{P\in\mathcal A_n}\Phi(P,\mu)\le E_n(\Theta)^2$.
\item If $E_n(\Theta)>0$, equality holds for some measure with exactly
$d+1$ atoms in $\Theta\setminus\{0\}$. Its atoms are strictly below $\pi/2$
when $n$ is odd.
\item For $E_n(\Theta)>0$, the least value of
$D(\mu)=2|\operatorname{supp}\mu|-\mathbf1\{\pi/2\in\operatorname{supp}\mu\}$
among measures as in Lemma~\ref{lem:dual-measure} is
\[
 D_n(\Theta)=
 \begin{cases}
 n+1,& n\ \text{odd or }\pi/2\in\Theta,\\
 n+2,& n\ \text{even and }\pi/2\notin\Theta .
 \end{cases}
\]
As before, $D_n(\Theta)=0$ when $E_n(\Theta)=0$.
\end{enumerate}
\end{lemma}
\begin{proof}
For (1), the minimum exists by finite-dimensional least squares, and
$\Phi(P,\mu)\le M_\Theta(P)^2$.

For (2), take any minimizer $\varpi_*$ from Lemma~\ref{lem:app-reduction}.
Apply Lemma~\ref{lem:app-best-approx} to
$f_*=w_n\varpi_*(x)$ with $g_\ell=w_nx^\ell$ for $0\le\ell\le d$.
Its active points have positive weight $w_n$, so $0$ is excluded and
$\pi/2$ is excluded in odd degree. The squared-error bound gives
$\Phi(P,\mu)\ge E_n(\Theta)^2$ for every self-reciprocal $P\in\mathcal A_n$.
Pointwise symmetrization gives the same inequality for all of $\mathcal A_n$.

Every extremal measure supported in $\Theta\setminus\{0\}$ must have
$D(\mu)\ge n+1$. Otherwise the monic polynomial with distinct roots
$e^{\pm2i\theta_j}$ has degree at most $n$, has real coefficients and can
be normalized at $1$, giving $\Phi=0$. Thus the measure just constructed
has exactly $d+1$ atoms. This proves (3) in odd degree and also in even
degree when $\pi/2\notin\Theta$, since then $D(\mu)$ is even.

For even degree order the selected points by
$0<x_1<\cdots<x_{d+1}$, where $x_j=\sin^2\theta_j$.
The vector with entries $\mu_j f_*(\theta_j)w_n(\theta_j)x_j$
annihilates the rows $(x_j^a)_j$ for $0\le a<d$.
By the Vandermonde rank and Lagrange interpolation, this vector is a
nonzero multiple of
\[
 \left(\frac1{\prod_{h\ne j}(x_j-x_h)}\right)_{j=1}^{d+1}.
\]
Indeed these entries extract the leading coefficient in degree $d$.
Their signs alternate, so $\varpi_*$ has one root in each intervening
interval and no others. Consequently $\sqrt x\,|\varpi_*(x)|$
is strictly increasing for $x\ge x_{d+1}$, by factoring into
its linear terms. This also holds for $d=0$ with $\varpi_*=1$.
The last active point must be $\max\Theta$, and hence is $\pi/2$ if
$\pi/2\in\Theta$. In that case $D(\mu)=2(d+1)-1=n+1$.
\end{proof}

\subsection{Critical angle, decay, and termination}

\begin{lemma}[Critical angle]\label{lem:app-critical-angle}
We have $E_n(\Theta)=1/(n+1)$ exactly when $\Theta$ contains all the
nodes of Lemma~\ref{lem:app-full-class}. In particular, for
$\Theta_F=[\theta_F,\pi/2]$, equality holds exactly when
$\theta_F\le\pi/(2(n+1))$.
\end{lemma}
\begin{proof}
Sufficiency follows from Lemma~\ref{lem:app-full-class}. Under equality
the self-reciprocal polynomial $P_n$ there is optimal. The construction
in Lemma~\ref{lem:app-extremal-measure} applied to this minimizer requires
$d+1$ distinct active points in $\Theta$. On $[0,\pi/2]$ the function
$|\sin((n+1)\theta)|$ reaches $1$ at precisely the $d+1$ listed nodes.
\end{proof}

\begin{lemma}[Decay on an interval]\label{lem:app-decay}
For $0<\theta_F<\pi/2$, set $s=\sin\theta_F$ and
$\rho=\sqrt{(1-s)/(1+s)}$. Then
\[
 s\rho^{n+1}\le E_n(\Theta_F)\le 2\rho^{n-1},
 \qquad \lim_{n\to\infty} E_n(\Theta_F)^{1/n}=\rho .
\]
The limit holds at both endpoints as well.
\end{lemma}
\begin{proof}
Set $a=s^2$ and $\phi(x)=(1+a-2x)/(1-a)$, which maps
$[a,1]$ onto $[-1,1]$. Let $y_0=\phi(0)>1$. Among polynomials of degree
at most $d$ normalized at zero, $\mathsf T_d(\phi(x))/\mathsf T_d(y_0)$
has least uniform norm $1/\mathsf T_d(y_0)$ on $[a,1]$, where
$\mathsf T_d(\cos t)=\cos(dt)$. For $d>0$, subtracting any candidate of
smaller norm gives $d$ sign changes at successive extrema and a further
zero at $0$. For $d=0$ the only candidate is constant.
Since $y_0+\sqrt{y_0^2-1}=\rho^{-2}$,
$2\mathsf T_d(y_0)=\rho^{-2d}+\rho^{2d}$. In even degree the weight
$\sqrt x$ lies between $s$ and $1$, hence
\[
 s\rho^{2d}\le \frac{s}{\mathsf T_d(y_0)}
 \le E_{2d}(\Theta_F)\le \frac1{\mathsf T_d(y_0)}\le 2\rho^{2d}.
\]
By monotonicity $E_{2d+2}\le E_{2d+1}\le E_{2d}$.
Taking $n$th roots proves the limit. At $\theta_F=0$ use the full-class
value, and at $\theta_F=\pi/2$ use $P(\zeta)=(1+\zeta)/2$ for $n\ge1$.
\end{proof}

\begin{lemma}[Finite termination]\label{lem:app-zeros}
We have $E_1(\Theta)=\max_{\theta\in\Theta}\tfrac12\sin(2\theta)$.
Furthermore $E_n(\Theta)=0$ exactly when
$\{e^{\pm2i\theta}:\theta\in\Theta\setminus\{0\}\}$ has at most $n$ elements.
\end{lemma}
\begin{proof}
The first identity is Lemma~\ref{lem:app-reduction} with $d=0$, $\sigma=1$.
For the second, an attaining real polynomial must vanish on the indicated
set if the minimum is zero. Conversely, if there are at most $n$ points,
take the monic polynomial with precisely those simple roots, using $1$ for
the empty set. The set is closed under conjugation and avoids $1$, so the
polynomial is real and can be normalized at $1$.
\end{proof}

%% file: sections/exchange_lemmas.tex
\section{Spectral identities for two projections}\label{sec:exchange-upper}

We give the needed part of the two-projections
calculus~\cite{Halmos1969,BS2010} directly on a real Hilbert space. Let $P_i$ project
onto $L_i$ for $i=A,B$. With $j$ the other index, put
\[
 D=L_A\cap L_B,\qquad M_i=L_i\ominus D,\qquad
 G_i=(P_iP_jP_i)|_{M_i},\qquad F_i=2P_i-I .
\]
Define $S_0=F_AF_B$, $Y=(S_0+S_0^*)/2$, $H=(I+Y)/2$ and
$\mathcal M=\ker(I-S_0)^\perp$.

\begin{lemma}[Angle spectrum]\label{lem:app-calculus-product}
The operators $Y,H$ commute with both reflections, and
\[
 \ker(I-S_0)=D\oplus(L_A^\perp\cap L_B^\perp),\qquad
 H|_{\mathcal M}\ \text{is orthogonally equivalent to}\ G_A\oplus G_B .
\]
For $e\in\mathcal M$ let $\mu_e$ be its spectral measure for $H$.
It has mass $\norm e^2$ and is supported on
$\{\cos^2\theta:\theta\in\Theta(L_A,L_B)\}$.
For any real polynomial $Q$ and integer $a\ge0$, with
$\theta(t)=\arccos\sqrt t$ and $\mathsf T_a(\cos u)=\cos(au)$,
\[
 \norm{Q(S_0)e}^2=\int |Q(e^{2i\theta(t)})|^2\,d\mu_e(t),\qquad
 \ip{e}{S_0^ae}=\int\mathsf T_a(2t-1)\,d\mu_e(t).
\]
\end{lemma}
\begin{proof}
Since $F_iS_0F_i=S_0^*$, both $Y$ and $H$ commute with $F_i$ and $P_i$.
Also $S_0x=x$ exactly when $P_Ax=P_Bx$. Their common value is in $D$
and the remainder is perpendicular to both spaces, proving the kernel
formula. On $L_i$, expansion gives $H=P_iP_jP_i$. This positive contraction
fixes $D$ and leaves $M_i$ invariant. On $L_B^\perp$, the same expansion
gives $H=I-(I-P_B)P_A(I-P_B)$.

Set $M'_B=L_B^\perp\ominus(L_A^\perp\cap L_B^\perp)$, so
$\mathcal M=M_B\oplus M'_B$. The operator
$W=(I-P_B)|_{M_A}:M_A\to M'_B$ is injective, since its kernel is
$M_A\cap L_B=\{0\}$. Its adjoint $P_A|_{M'_B}$ is also injective, so
$W$ has dense range. Thus
\[
 W^*W=I-G_A,\qquad WW^*=I-H|_{M'_B}.
\]
The isometry $(W^*W)^{1/2}x\mapsto Wx$ extends by density to an orthogonal
isomorphism from $M_A$ onto $M'_B$. It intertwines $W^*W$ and $WW^*$,
giving the asserted equivalence even when the range of $W$ is not closed.

The spectral support follows from~\eqref{eq:angle-set}. The recurrence
for $\mathsf T_a$ yields $(S_0^a+S_0^{-a})/2=\mathsf T_a(Y)$.
The quadratic forms of $S_0^a$ and $S_0^{-a}$ agree over the reals,
so the spectral theorem gives the second integral. Expanding the squared
norm in the first integral uses the same identity for each difference of
exponents, since $S_0$ is orthogonal and $\cos(2\theta(t))=2t-1$.
\end{proof}

\begin{lemma}[Residuals for affine subspaces]\label{lem:affine-residuals}
Let $J_i=P_{U_i}$ with $C=U_A\cap U_B\ne\varnothing$, put $R_i=2J_i-I$ and $T=(I+R_AR_B)/2$, and let $z^*=P_{\Fix T}z_0$, $e=z_0-z^*$ and $z_{a+1}=(2T-I)z_a$.
For $P(\zeta)=\sum_a\alpha_a\zeta^a$ with real coefficients and $P(1)=1$,
write $\widehat z=\sum_a\alpha_a z_a$ and $c_a=(z_a-z_{a+1})/2$. Then
\[
 \begin{aligned}
 \norm{\widehat z-T\widehat z}^2
 &=\int(1-t)|P(e^{2i\theta(t)})|^2\,d\mu_e(t),\\
 \ip{c_0}{c_a}&=\int(1-t)\mathsf T_a(2t-1)\,d\mu_e(t).
 \end{aligned}
\]

Each of $J_i z_0$ and $J_A R_B z_0$ has distance at most $\norm e$ from
$C$. If $x\in U_i$ and $u=x-P_Cx$, then $u\in M_i$ and
\[
 \norm{x-Tx}^2=\norm{x-J_jx}^2=\ip{u}{(I-G_i)u},
 \qquad \norm{J_jx-TJ_jx}^2=\ip{u}{G_i(I-G_i)u}.
\]
\end{lemma}
\begin{proof}
For the affine maps, $2T-I$ has linear part $S_0$. Thus
$\Fix T=z^*+\ker(I-S_0)$, $e\in\mathcal M$ and $z_a=z^*+S_0^ae$.
The residual vector is $(I-S_0)P(S_0)e/2$. Use the first integral of
Lemma~\ref{lem:app-calculus-product} with
$Q(\zeta)=(1-\zeta)P(\zeta)/2$ and note that
$|1-e^{2i\theta(t)}|^2/4=1-t$. For the other formula use
$c_a=S_0^ac_0$ and $(I-S_0)^*(I-S_0)/4=I-H$.

Centering at any point of $C$ gives
$\Fix T=C+(L_A^\perp\cap L_B^\perp)$. Consequently $J_i$ and $J_AR_B$
send $z^*$ into $C$ and are nonexpansive. When $x\in U_i$,
$u=x-P_Cx\in L_i\cap D^\perp$, and
$2\norm{x-Tx}=\norm{R_Ax-R_Bx}=2\norm{x-J_jx}$.
Squaring gives $\norm{(I-P_j)u}^2=\norm u^2-\norm{P_ju}^2$.
At $J_jx$, the squared residual is
$\norm{P_ju}^2-\norm{P_iP_ju}^2$. The two identities follow from
$\norm{P_ju}^2=\ip{u}{G_i u}$ and $P_iP_ju=G_i u$.

\end{proof}

%% file: sections/recurrence.tex
\section{Constant-storage methods for unrestricted angles}\label{sec:recurrence}

The optimal full-class values can be attained without storing the oracle
history. We verify the constant-storage recurrences used in
Section~\ref{sec:exchange-consequences}, including the continuous-spectrum
case and the implementation through transparent calls.
At a point in either subspace the residual is the distance to the other.
Starting from any $x_1$ in the first subspace, center~\eqref{eq:projection-recurrence} at $P_Cx_1$.
On a plane of angle $\theta$ choose unit directions with inner product
$\cos\theta$. Relative to the starting coefficient, the coefficient
along the current direction is
\[
 c_1=1,\qquad c_2=\cos\theta,\qquad
 c_{j+1}=\frac{2j\cos\theta}{j+1}c_j-\frac{j-1}{j+1}c_{j-1}.
\]
Thus $jc_j=\mathsf U_{j-1}(\cos\theta)$, with $\mathsf U$ the
Chebyshev polynomials of the second kind, and
$\sin\theta\,c_j=\sin(j\theta)/j$. Equivalently the error is
a polynomial in $G_{i_1}$ applied to $x_1-P_Cx_1$ on odd steps,
and its projection onto the other side on even steps. The scalar
formula follows on substituting $t=\cos^2\theta$ since
$\mathsf U_{j-1}$ has the parity of $j-1$. This proves by the
spectral theorem and Lemma~\ref{lem:app-calculus-product} that
\begin{equation}\label{eq:recurrence-dist}
 r_{\DR}(x_j)\le\dist(x_1,C)/j,
\end{equation}
including right angles and continuous spectrum. With $x_1=J_{i_1}z_0$
the numerator is at most $R$.
At angle $\pi/(2j)$ a starting vector in the first subspace gives equality.

To implement two steps per subsequent transparent call, start from
$y_1=J_AR_Bz_0$ in the first reply. For $j=1,\ldots,k-1$, let
$\alpha=(2j-1)/j$, $\beta=(j-1)/j$. Query at
$w=\alpha y_{2j-1}-\beta y_{2j-2}$. For the reply $(b,a)$ set
\[
 \begin{aligned}
 y_{2j}&=b,\qquad
 \bar a_j=\tfrac12(a+\alpha y_{2j-1}-\beta\bar a_{j-1}),\\
 y_{2j+1}&=\frac{4j}{2j+1}\bar a_j-\frac{2j-1}{2j+1}y_{2j-1}.
 \end{aligned}
\]
Terms with factor $\beta=0$ are omitted. Inductively
$y_{2j-1}\in U_A$ and $y_{2j-2}\in U_B$ whenever needed. Since
$\alpha-\beta=1$ and $J_A,J_B$ are affine, we have $b=\alpha J_By_{2j-1}-\beta y_{2j-2}$
and $a=2J_A b-\alpha y_{2j-1}+\beta\bar a_{j-1}$. Hence
$\bar a_j=J_Ay_{2j}$ and these are the next two steps of~\eqref{eq:projection-recurrence}. Since $\dist(y_1,C)\le R$, the
bound at $y_{2k-1}$ is $R/(2k-1)$. For the first call alone, return
$T_{\DR}z_0$ from the same reply to obtain $R/2$.

The recurrence uses that the two maps are affine. The negative coefficient
in~\eqref{eq:projection-recurrence} preserves affine subspaces but not
general convex sets. For $C_A=(-\infty,1]$ and $C_B=[0,\infty)$ in
$\mathbb R$, with $z_0=10$ and the first projection onto $C_B$, the
points $x_1,\ldots,x_6$ are $10,1,-2,-7/2,6/5,4$. Here
$\Fix T_{\DR}=[0,1]$ and $R=9$, but $r_{\DR}(x_6)=3>R/6$, so the
bound~\eqref{eq:recurrence-dist} does not follow from idempotence alone.

%% file: sections/first_pair.tex
\section{Free projections after a standard first pair}\label{sec:firstpair-proof}

We prove part (2) of Corollary~\ref{cor:firstpair}. After the first pair
the labels are free, so the realization of Section~\ref{sec:exchange-proof}
cannot be fixed in advance as in Lemma~\ref{lem:completion}. We add an
auxiliary rotation block whose first replies are indistinguishable from those
of the main block, and decide which block is which only when the label of
the third projection is known.

\begin{lemma}[Deferred assignment]\label{lem:deferred}
Let $n=2d\ge2$ and let $\mu_1,\mu_2$ be finitely supported probability
measures on $(0,1]$ with $M_j(\mu_1)=M_j(\mu_2)$ for $1\le j\le n$. Put
$s=M_1(\mu_i)$, let $t\in(0,1]$ and $\gamma=s/t$, and suppose
\[
 \dim\HH\ge\max_iD(\mu_i)+D(\delta_t)+n+1 .
\]
Every deterministic method that makes a transparent call and then at most
$n$ further projections with free labels and points has two instances with
$z_0=0$, $R=1$, the same history and output, the squared sines of whose principal angles are
$\operatorname{supp}\mu_i\cup\{t\}$, and one $\varpi\in\Pi_d$ such that
\[
 r_i^2\ge\frac1{1+\gamma}F_{\mu_i}(\varpi),\qquad i=1,2 .
\]
The method may know $R$ and both sets.
\end{lemma}
\begin{proof}
\emph{Two realizations of a block.}
For a finitely supported positive measure $\mu$ use the model
of~\eqref{eq:orbit} with $e_x=\sqrt{\mu(\{x\})}$. The
relations~\eqref{eq:orbit} and the equality in~\eqref{eq:window-residual}
hold for every such measure. Consider the two choices of reflections
\begin{equation}\label{eq:two-realizations}
 \text{(i)}\ \ (R_B,R_A)=(B_0,A_0),\qquad
 \text{(ii)}\ \ (R_B,R_A)=(A_0,A_0B_0A_0).
\end{equation}
Both give $R_AR_B=\SDR$, the same angles and the same fixed point $-e$. On
the orbit they act by
\[
 \text{(i)}\ \ R_Bp_j=p_{-j},\ \ R_Ap_j=p_{1-j};\qquad
 \text{(ii)}\ \ R_Bp_j=p_{1-j},\ \ R_Ap_j=p_{2-j}.
\]
A transparent call at $p_0=0$ therefore returns
\[
 \text{(i)}\ \ (b,a)=(0,\tfrac12p_1),\qquad
 \text{(ii)}\ \ (b,a)=(\tfrac12p_1,p_1).
\]
Moreover $\norm{p_1}^2=\norm{(I-S_0)e}^2=4M_1(\mu)$.

\emph{The instances.}
The main block of instance $i$ is the model of $\mu_i/(1+\gamma)$ and the
auxiliary block is the model of $\gamma\delta_t/(1+\gamma)$. One of them is
realized by (i) and the other by (ii). They are embedded in orthogonal
subspaces of $\HH$, and the reflections are extended by the identity. The
total mass is one, so $R=1$ for $z_0=0$, and the squared sines are
$\operatorname{supp}\mu_i\cup\{t\}$. Since $s=\gamma t$, the vector $p_1$
has the same length $\ell=2\sqrt{s/(1+\gamma)}>0$ in both blocks.

\emph{The first pair.}
Let $v$ be the first query point. Choose orthonormal vectors $f,g$
orthogonal to $v$ and return
\[
 b=v+\tfrac\ell2g,\qquad a=v+\tfrac\ell2f+\ell g .
\]
If $v$ lies in the complement of both blocks, these are the correct replies
whenever the vector $p_1$ of the block realized by (i) is embedded as
$\ell f$ and that of the block realized by (ii) as $\ell g$. This leaves open
which block is the main one. If the method now stops or its next label is
$A$, let the main block be realized by (i). If its next label is $B$, let
the main block be realized by (ii). The history so far is the same in both instances, so the choice is also the
same. The method is deterministic, and the first replies do not depend on the
assignment. Hence, once the run is complete, each instance is one fixed pair of
subspaces, and rerunning the method on it reproduces the history.

\emph{The remaining projections.}
Embed the entire auxiliary block, identically in the two instances and with
the prescribed image of its vector $p_1$. In the main block the exposed
space is $\mathcal X(\Lambda)$ with $\Lambda=\{0,1\}$ after the first pair.
Decompose each further query into its component in the auxiliary block, its
component in the embedded exposed space, and an orthogonal remainder.
Reserve the remainder and answer as in the proof of
Lemma~\ref{lem:completion}. The vectors newly exposed in the main block are
embedded orthogonally to the auxiliary block, to $v$, and to all remainders.
This replaces $\Lambda$ by
$\Lambda\cup(\varkappa-\Lambda)$, where $\varkappa$ is the constant of the
reflection $p_j\mapsto p_{\varkappa-j}$ just used. The two constants of
either realization are consecutive integers. By the choice above, the third
projection has constant $1$ and leaves $\{0,1\}$ unchanged. Afterwards the
sum of the endpoints of $\Lambda$ always equals one of the two constants.
Indeed, a reflection with this constant leaves $\Lambda$ unchanged. The
reflection with the other constant maps $\Lambda$ to its translate by one
unit, so the union is longer by one and the sum of its endpoints equals that
other constant. Hence $\Lambda$ always contains $0$, and after the last call
its width is at most $1+(n-1)=n$.

As in the proof of Lemma~\ref{lem:common-poly}, the inner products
$\ip{p_a}{p_b}$ with $a,b\in\Lambda$ depend only on
$M_1(\mu_i),\ldots,M_n(\mu_i)$. The exposed main spaces of the two instances
can therefore be identified step by step, with the same replies, the same
reserved directions and the same later choices of the method. The main block
needs at most $\max_iD(\mu_i)$ dimensions and the auxiliary block
$D(\delta_t)$, and at most $n+1$ directions are reserved, namely $v$ and one
for each further projection. Thus there is always room for the unexposed
part of the main block.

\emph{The output.}
Let $\mathcal X$ be the final exposed main space of instance $i$ and let
$\Psi$ be an embedding of the main block consistent with the history. Then
$\Psi(2P_{\mathcal X}-I)$ is also consistent, and the auxiliary block is
unaffected. In the two completions the main coordinates of the common output
are $x+y$ and $x-y$ with $x\in\mathcal X$ and $y\perp\mathcal X$. By the
identity in the proof of Lemma~\ref{lem:completion}, one of the two main
residuals is at least the model residual at $x$. The squared residual of the
instance is the sum of those of the two blocks, since the complement
contributes nothing. Discarding the auxiliary part and
using~\eqref{eq:window-residual} for the measure $\mu_i/(1+\gamma)$ gives
\[
 r_i^2\ge\frac1{1+\gamma}\,\Phi(P,\mu_i),\qquad P\in\mathcal A_n .
\]
The affine coefficients of $x$ on the orbit points, and hence $P$, are the
same for $i=1,2$. The symmetrization in Lemma~\ref{lem:app-reduction} gives
the common $\varpi$.
\end{proof}

\begin{proof}[Proof of Corollary~\ref{cor:firstpair}(2)]
A method in this class can simulate $k$ transparent calls, so
Theorem~\ref{thm:reliance}(1) gives the upper bound in~\eqref{eq:reliance}.
For the lower bound let $n=2d=2k-2$ and take $X$, $Y$, $\nu_X$, $\nu_Y$ from
the proof of Theorem~\ref{thm:reliance}, where now $\sigma=\lambda=0$ and
$\mu_D=\nu_D$. By~\eqref{eq:hidden-weights} the masses of $\nu_Y$ at the $c_j$ and at $b$ are $O(h)$ and $O(h^2)$, and the
node $h$ contributes at most $h$ to the first moment, so $s=M_1(\nu_Y)=O(h)$.

First let $k\ge3$. Then $d\ge2$, and we take $t=c_1+h\in X$. The model
dimensions are $2d+2$ and $2$, so Lemma~\ref{lem:deferred} requires
$(2d+2)+2+(2d+1)=4k+1$ dimensions. The two instances have squared sines $X$ and $Y'=Y\cup\{t\}$, so $Y'$ takes the
role of the second set. The trial polynomial $Q_Y$ satisfies
$|Q_Y(t)|\le h/c_1$, because its factor for $c_1$ has modulus $h/c_1$ at $t$
and the others lie in $(0,1)$. With~\eqref{eq:hidden-upper},
$0<E_n(\Theta_{Y'})\le\max\{\sqrt h,h/c_1\}$. If
$r_X\le LE_n(\Theta_X)\le Lh$, then $F_{\nu_X}(\varpi)\le(1+\gamma)L^2h^2$,
and~\eqref{eq:hidden-tradeoff} gives
\[
 r_{Y'}\ge\frac{F_{\nu_Y}(\varpi)^{1/2}}{\sqrt{1+\gamma}}
 \ge\frac{\kappa_h}{\sqrt{1+\gamma}}-KL\sqrt h .
\]
Here $\gamma=s/t=O(h)$, and $\kappa_h^2\to b/4>c^2$
by~\eqref{eq:hidden-limit}. Thus $r_{Y'}>c$ for small $h$, which proves the lower bound
in~\eqref{eq:reliance}. Since $E_n(\Theta_{Y'})\to0$, the factor $L$ cannot hold on both sets once $h$
is small.

For $k=2$ we have $d=1$ and take $t=2h\in X$. The dimension requirement is
again $4k+1$. Now $s\sim h$ and $\gamma\to\tfrac12$, while $Q_Y(x)=1-x/b$
gives $0<E_2(\Theta_{Y'})\le\sqrt{2h}$ for $Y'=Y\cup\{2h\}$. The same
estimate shows that $r_X\le LE_2(\Theta_X)$ forces $r_{Y'}$ to exceed any
fixed number below $(b/6)^{1/2}$ once $h$ is small, uniformly in the method.
Since $E_2(\Theta_{Y'})\to0$, the factor $L$ cannot hold on both sets once $h$
is small.
\end{proof}

For the six-projection example at the end of Section~\ref{sec:firstpair}
take $d=2$, $t=0.401$ and the nodes given there. The explicit bound is
\[
 r_{Y'}\ge\sqrt{b\,\nu_Y(\{b\})}\,\Bigl(\frac{|Q(b)|}{\sqrt{1+\gamma}}
 -r_X\sum_{g\in N}\frac{|\ell_g(b)|}{\sqrt{g\,\nu_X(\{g\})}}\Bigr)>0.490 ,
\]
evaluated as before with $r_X\le10E_4(\Theta_X)\le10^{-4}$.

%% file: sections/systems_lower.tex
\section{The lower bound for consistent systems}\label{sec:systems-lower}

We prove the lower bound in Corollary~\ref{cor:systems}. The argument is that
of Lemma~\ref{lem:completion}, applied on both sides of the operator. Let $q\le2d$ be the number of
products. Then $\dim\mathcal X,\dim\mathcal Y\ge3d+1\ge d+1+q$. We may assume that
$E=E_{2d}(\Theta_a)$ is positive.

\begin{proof}
By Lemma~\ref{lem:dual-measure} in the variable $x=\sin^2\theta$ there are
points $x_1,\ldots,x_{d+1}\in[a,1]\setminus\{0\}$ and positive weights $\mu_i$
with sum one such that $\sum_i\mu_ix_i\varpi(x_i)^2\ge E^2$ for every
$\varpi\in\Pi_d$. On $\mathbb R^{d+1}$ put $D=\operatorname{diag}(\sqrt{x_i})$ and
$e=(\sqrt{\mu_i})_i$, so $\norm e=1$. For isometries
$\Psi:\mathbb R^{d+1}\to\mathcal X$ and $\Upsilon:\mathbb R^{d+1}\to\mathcal Y$ let
\[
 \mathsf A=\Upsilon D\Psi^*,\qquad g=\Upsilon De .
\]
Then $x^\dagger=\Psi e$ has norm one, and the problem belongs to $\mathcal L(a)$.

\emph{Consistent replies.}
Put $v_j=D^{j+1}e$. Let $\mathcal V_t$ be the span of the $v_j$ with odd
$j\le t$, and let $\mathcal W_t$ be the span of those with even $0\le j\le t$.
After $t$ calls the isometry $\Psi$ has been fixed on $\mathcal V_t$ and $\Upsilon$ on
$\mathcal W_t$, and at most $t$ directions orthogonal to these images have been
reserved. Initially $g$ fixes $\Upsilon$ on $\mathcal W_0$. Write a query in
$\mathcal X$ as $\Psi v+s$ with $v\in\mathcal V_t$ and $s\perp\Psi\mathcal V_t$. Reserve
$s$, so that all later extensions of $\Psi$ are orthogonal to it and $\mathsf As=0$.
Since $Dv\in\mathcal W_{t+1}$, the reply $\Upsilon Dv$ is determined after $\Upsilon$ is
extended orthogonally to the directions reserved in $\mathcal Y$. Queries in
$\mathcal Y$ are answered in the same way with the two sides exchanged. The
dimension assumption leaves room for the whole model at every step, so all
replies are consistent with one fixed problem.

\emph{The output.}
At termination complete $\Psi$ and $\Upsilon$. Let $P$ be the orthogonal projector
of $\mathbb R^{d+1}$ onto $\mathcal V_q$ and put $F=2P-I$. Replacing $\Psi$ by
$\Psi F$ gives a second problem in $\mathcal L(a)$ with operator
$\mathsf A'=\Upsilon DF\Psi^*$, the same right-hand side, and least-norm solution $\Psi Fe$
of norm one. It reproduces the history. Indeed $F$ fixes the component in
$\mathcal V_q$ of each query in $\mathcal X$. If $w$ is the component of a query in
$\mathcal Y$, then $Dw\in\mathcal V_q$ and hence
$\mathsf A'^*\Upsilon w=\Psi FDw=\Psi Dw$. The common output has model coordinates $x+v$ and
$x-v$ in the two problems, with $x\in\mathcal V_q$ and $v\perp\mathcal V_q$. Since
\[
 \tfrac12\bigl(\norm{D(e-x-v)}^2+\norm{D(e-x+v)}^2\bigr)
 =\norm{D(e-x)}^2+\norm{Dv}^2,
\]
one of the two losses is at least $\norm{D(e-x)}$. Finally $x$ is a
combination of $D^2e,D^4e,\ldots,D^{2d}e$, so $e-x=\varpi(D^2)e$ for some
$\varpi\in\Pi_d$. Therefore
$\norm{D(e-x)}^2=\sum_i\mu_ix_i\varpi(x_i)^2\ge E^2$.
\end{proof}